\documentclass[reqno,11pt]{amsart}

\usepackage{amssymb}
\usepackage[hidelinks,hypertexnames=false]{hyperref}
\usepackage{amsmath}
\usepackage{amscd}
\usepackage{enumerate}
\usepackage{amsfonts}
\usepackage{graphicx}
\usepackage{mathrsfs}
\usepackage{setspace}
\usepackage{footnote}
\usepackage{color}
\usepackage{microtype}

\newcommand{\C}{{\mathbb{C}}}
\newcommand{\R}{{\mathbb{R}}}
\newcommand{\N}{{\mathbb{N}}}
\newcommand{\p}{\partial}
\newcommand{\eps}{{\varepsilon}}
\newcommand{\utt}{\tilde{\tilde{u}}}
\newcommand{\Qct}{\widetilde{Q}_c}
\newcommand{\uct}{\tilde{u}_c}
\newcommand{\et}{\tilde{\varepsilon}}
\theoremstyle{plain}
\newtheorem{theorem}{Theorem}
\newtheorem{proposition}[theorem]{Proposition}
\newtheorem{lemma}[theorem]{Lemma}

\theoremstyle{definition}

\newtheorem{remark}[theorem]{Remark}

\DeclareMathOperator{\Mod}{Mod}
\newcommand{\dual}[2]{\left\langle #1,#2 \right\rangle}

\numberwithin{equation}{section}
\numberwithin{theorem}{section}

\newcommand{\MMM}{\mathcal{M}}
\newcommand{\HHH}{\mathcal{H}}
\newcommand{\PPP}{\mathcal{P}}
\newcommand{\JJJ}{\mathcal{J}}
\newcommand{\III}{\mathcal{I}}

\newcommand{\KKK}{\mathcal{K}}

\allowdisplaybreaks[1]
\begin{document}
	\onehalfspacing
	
	\title[Uniqueness for Double-Power NLS]
	{Uniqueness of Minimal Mass Blow-Up Solutions for a Double-Power Nonlinear Schr\"odinger Equation}
	
	\author[]{Shijie Sheng}
	\address{\hskip-1.15em Shijie Sheng
		\hfill\newline Laboratory of Mathematics and Complex Systems,
		\hfill\newline Ministry of Education,
		\hfill\newline School of Mathematical Sciences,
		\hfill\newline Beijing Normal University,
		\hfill\newline Beijing, 100875, People's Republic of China.}
	\email{shijiesheng@mail.bnu.edu.cn}
	
	\subjclass[2020]{35Q55, 35B44}
	
	\keywords{minimal mass blow-up; double power nonlinearity; uniqueness; modulation analysis; energy-Morawetz estimates; nonlinear Schr\"odinger equation}
	
	\begin{abstract}
		We consider the $L^2$-critical nonlinear Schr\"{o}dinger equation with double power nonlinearity
		\begin{equation*}
			i\p_tu+\p_x^2u+|u|^4u+|u|^2u=0,\quad (t,x)\in\R\times\R.
		\end{equation*}
		At the threshold mass $\|u_0\|_{L^2}=\|Q\|_{L^2}$, where $Q$ is the ground state, the existence of finite-time blow-up solutions was established in \cite{LeMR}. Based on this construction, we address the fundamental question of the uniqueness for such minimal mass blow-up solutions with even initial data in $H^1(\R)$.
		
		We first derive the blow-up speed for an arbitrary minimal mass blow-up solution by combining decay estimates away from the blow-up point with a localized virial argument. We then obtain refined remainder estimates based on a double Duhamel argument at high frequencies and kernel estimates for the middle frequencies. Inspired by the approach developed for inhomogeneous problems in \cite{RaS}, we establish strong convergence in $H^1(\R)$ using the estimates in \cite{LeMR}. We next introduce an energy-Morawetz functional to control the difference of two solutions. Finally, to deal with the growth induced by the null space of the linearized operator around the ground state, we perform a refined modulation analysis that exploits the structure of the generalized kernels. This allows us to treat all error terms perturbatively, thereby completing the uniqueness proof.
		
	\end{abstract}
	\maketitle
	%
	%
	%
	%
	
	\section{Introduction}
	Consider the $L^2$-critical nonlinear Schr\"{o}dinger equation with double power nonlinearity
	\begin{equation}\label{dNLS}
		\left\{
		\begin{aligned}
			&i\partial_t u+\partial_x^2 u+|u|^4u+|u|^2u=0,
			\quad (t,x)\in\R\times\R,\\
			&u(0,\cdot)=u_0\in H^1(\R).
		\end{aligned}
		\right.
	\end{equation}
	where $u$ is a complex-valued function of $(t,x)$. This equation combines the $L^{2}$-critical nonlinearity $|u|^4u$ with a subcritical focusing term $|u|^2u$. And for the standard $L^{2}$-critical nonlinear Schr\"{o}dinger equation ( $i\partial_t u + \partial_x^2 u + |u|^{4}u = 0$ in $\mathbb{R}$ ), the structure and classification of minimal mass blow-up solutions are well known (see \cite{Me}). For further results on the blow-up dynamics of $L^{2}$-critical NLS, see \cite{BW,CSZ,Ca,BD,KLVZ,KS,MeR1,MeR2,MeR3,MeR4,MeRS,PG,TVZMin}. We also refer to \cite{BCD,MMR,MeInhom,RaS} for related results on minimal mass blow-up solutions to the inhomogeneous $L^{2}$-critical NLS and the $L^{2}$-critical gKdV equation.
	
	A foundation of this theory (see \cite{BL,Kw,We}) is the existence of a unique (up to symmetries) ground state $Q$ to	\begin{equation}\label{eq:grd sol1}
		-\partial^2_x Q+Q-|Q|^{4}Q=0, \ \ Q\in H^1(\R), \ \ Q>0,\ \ Q \ \textrm{is even},
	\end{equation}
	which attains the best constant in the Gagliardo–Nirenberg inequality and determines the critical mass threshold $\|u_0\|_2 = \|Q\|_2$.  In \cite{Me}, F.~Merle established the existence and uniqueness of the minimal mass blow-up solution 
	\begin{equation}
		\label{sol:psdconf blp}
		S(t,x) = \frac{1}{|t|^{\frac 12}}Q\left(\frac {x}{|t|} \right)e^{-i\frac{|x|^2}{4|t|}}e^{\frac {i}{|t|}},
	\end{equation}
	which satisfies 
	\begin{equation}\label{psedo bu speed}
		\|S(t)\|_{L^2}= \|Q\|_{L^2} \quad\text{and}\quad \|\partial_x S(t)\|_{2}\sim \frac 1{|t|},\quad \text{as}\quad t\rightarrow 0^-.
	\end{equation}
	We now turn back to the focusing double-power equation
	\begin{equation}\label{focusing dNLS}
		i\partial_t u+\partial_x^2 u+|u|^4u+|u|^2u=0, \quad (t,x)\in\R\times\R.
	\end{equation}
	The conserved energy is defined as
	\begin{equation*}
		E(u)=\frac12\|\partial_xu\|_{L^2}^2-\frac16\|u\|_{L^6}^6-\frac14\|u\|_{L^4}^4.
	\end{equation*}
	S.~Le Coz, Y.~Martel, and P.~Rapha\"el in \cite{LeMR} established the existence of finite-time blow-up solutions with the threshold mass.
	\begin{theorem}\label{thm:thresh}
		Let $E_0\in \R$. There exist $t_0<0$ and even initial data $u(t_0)\in H^1(\R)$ with
		\begin{equation*}
			\|u(t_0)\|_2=\|Q\|_2,\quad  E(u(t_0))=E_0,
		\end{equation*}
		such that the corresponding solution $u(t)$ of \eqref{focusing dNLS} blows up at time $T^*=0$ with blow-up speed:
		\begin{equation*}
			\|\partial_x u(t)\|_2 \sim \frac{1}{|t|^{\frac{2}{3}}}, \quad \text{as}\quad t \to 0^{-}.
		\end{equation*}
	\end{theorem}
	\begin{remark} The solution constructed in \cite{LeMR} has the following blow-up profile
		\begin{equation*}
			u(t,x)=\frac{1}{\lambda^{\frac{1}{2}}(t)}
			Q\left(\frac{x}{\lambda (t)}\right)e^{-ib(t) \frac{|x|^2}{4\lambda^2(t)}}e^{i\gamma(t)}
			+u_{\epsilon}\left(t,{x}\right),
		\end{equation*}
		where 
		\begin{equation}
			\|u_{\epsilon}(t)\|_2\to 0 \quad \text{and}\quad  \frac{b(t)}{\lambda^2(t)} \sim \frac{2}{3|t|}, \quad \text{as}\quad t \to 0^-.
		\end{equation}
	\end{remark}
	However, the fundamental question of the uniqueness of such minimal mass blow-up solutions remained open. Uniqueness is a crucial step towards a complete classification of blow-up dynamics at the threshold mass. It implies that the blow-up profile is uniquely determined and strengthens our understanding of the dynamics of solutions with threshold mass.
	
	In this paper, we resolve this question using the existence result in \cite{LeMR}. The main challenges arise from the coupling of the two nonlinearities during the blow-up process and from the growth induced by the generalized kernel of the linearized flow around the ground state.
	
	Our argument proceeds in several steps. Let $u$ be an arbitrary minimal mass blow-up solution of \eqref{focusing dNLS} and $u_c$ be the corresponding solution constructed in \cite{LeMR}. To prove uniqueness, we show that $u=u_c$. We first study the blow-up behavior of $u$ and observe that $u$ has the same blow-up speed as $u_c$. To control the difference $u-u_c$, we also need estimates for the remainder $\sigma_b$ in the modulation decomposition of $u$.
	
	Starting from the a priori bounds, we first prove the $H^1$ decay of $u$ away from the blow-up point by frequency decomposition and commutator estimates (see \cite{Calderon,DMP,HR}). This decay allows us to use localized virial estimates (see \cite{Banica,OT,TVZ}) to determine the orders of $\lambda$ and $b$.
	
	To improve the estimates for $\sigma_b$, we use a double Duhamel argument for the high frequencies and kernel estimates for the middle frequencies (see \cite{KTV,TaoInOut,TaoDD}). Then based on these frequency and energy-Morawetz estimates, we obtain $\|\sigma_b\|_{H^1}^2\lesssim\lambda^2$. To further refine the estimate for $\sigma_b$, we obtain convergence along a sequence of times and derive $\|\sigma_b\|_{H^1}^2\lesssim\lambda^4$, which ensures the required smallness of the remainder for the subsequent comparison with $u_c$.
	
	With these properties of $u$, we compare $u$ with $u_c$ at the same energy and blow-up time. We establish the strong convergence $u-u_c\to0$ in $H^1(\R)$ as $t\to0^-$. This is obtained by a refined modulation analysis and a comparison of the modulation parameters $(\lambda, b, \gamma)$. The main difficulty is that the standard a priori estimates for $\lambda-\lambda_c$ and $b-b_c$ are not strong enough for our proof. To overcome this, we combine these estimates with the inequalities involving $\lambda$ and $b$ established in Proposition 2.1 of \cite{LeMR}.
	
	Inspired by the approach developed in \cite{RaS}, we further control the $H^1$-norm of the difference $\tilde{\tilde{u}} = u - u_c$ by introducing an energy functional $\mathcal{I}$. This functional combines a linearized energy functional with a localized Morawetz functional. Through careful estimates, we obtain a relation in which the time derivative of $\mathcal{I}$ can control the $H^1$-norm of $\tilde{\tilde{u}}$. This differential inequality for $\mathcal I$ yields the quantitative estimate \eqref{N:est}, which bounds a weighted norm of the difference in terms of its projections onto the generalized kernel.
	
	Finally, we control the scalar products in \eqref{N:est} through a detailed analysis of the generalized kernel near the modulated profile. For the even terms, their dynamics are governed by a perturbed system of ODEs:
	\begin{equation*}
		(\eps_2,\Lambda Q)_s\sim(\eps_1,Q),\quad (\eps_1,|y|^2 Q)_s\sim(\eps_2,\Lambda Q),\quad  (\eps_2,\rho)_s\sim(\eps_1,|y|^2 Q).
	\end{equation*}
	To obtain refined estimates for this system, we exploit the algebraic and spectral properties of the linearized operators $L_+$ and $L_-$, in particular the structure of their generalized kernels. This allows us to choose suitable corrections and close the bootstrap argument. Combining the dynamical analysis with the established estimates above, we show that all scalar products can be absorbed into the main estimates, thereby completing the proof. As a consequence, we incorporate the uniqueness result into Theorem \ref{thm:thresh}, which yields the following conclusion.
	\begin{theorem}[Existence and uniqueness of minimal mass blow-up solutions]\label{uniqueness}
		Let $E_0\in\R$. There exist $t_0<0$ and a unique solution $u$ of \eqref{focusing dNLS}, up to phase shift, with even initial data $u(t_0)$ satisfying
		\begin{equation*}
			\|u(t_0)\|_{L^2}=\|Q\|_{L^2},\quad  E(u(t_0))=E_0,
		\end{equation*}
		which blows up at time $T^*=0$ with the blow-up speed:
		\begin{equation}
			\label{blp:rate2}
			\|\partial_x u(t)\|_{L^2} \sim \frac{1}{|t|^{2/3}}, \quad \text{as}\quad t \to 0^{-}.
		\end{equation}
	\end{theorem}
	
	The rest of this paper is organized as follows. In Section \ref{notation}, we introduce notation and recall some essential preliminary results from \cite{LeMR}, including the modulation decomposition and the properties of the blow-up profile.  Then in Section \ref{property of u}, we obtain the blow-up speed and derive the refined remainder estimate. In Section \ref{step 1}, we prove the strong $H^1$ convergence of the difference between two minimal mass blow-up solutions. In Section  \ref{step 2}, we construct the energy functionals and establish the key coercivity estimate. Finally, in  Section \ref{step 3}, we  control the scalar products arising from the null space and thereby complete the proof of uniqueness.

	%
	%
	%
	%
	\section{Notation and preliminary results.}\label{notation} 
	In this section, we introduce the notation and some preliminary results proved in \cite{LeMR}. Throughout this paper, we write $X \lesssim Y$ or $Y \gtrsim X$ to indicate that $X\leq C Y$  for some constant $C$ that may vary from line to line. As $t\to0^-$, $X(t)=O(Y(t))$ means that $|X(t)/Y(t)|$ stays bounded, and $X(t)=o(Y(t))$ means that $|X(t)/Y(t)|$ converges to zero.
	
	Let $H^1_{\rm rad}(\R)$ denote the subspace of even functions in $H^1(\R)$. The $L^2$ scalar product and $L^r$ norm ($r\geq 1$) are defined as
	\begin{equation*}
		\left(u,v\right)=\int_{\R}u(x)v(x)\,dx,\quad \|u\|_{L^r} = \left(\int_{\R} |u|^r\, dx\right)^{\frac 1r}.
	\end{equation*}
	For $u\in \C$, we define
	\begin{equation*}
		f(u)=|u|^4 u;\quad
		g(u)=|u|^2 u;\quad
		F(u)=\frac{1}{6}|u|^{6};\quad
		G(u)=\frac{1}{4} |u|^{4}.
	\end{equation*}
	And we write $\mathcal N=f+g$. Identifying $\mathbb C$ with $\R^2$, we denote the Fr\'echet-derivative of functions $f, g, F, G$ by $df$, $dg$, $dF$ and $dG$.  Let  $\Lambda$ be the infinitesimal generator of the $L^2$-scaling transformation, i.e.
	\begin{equation*}
		\Lambda u(y)=\frac{1}{2}u(y)+y\partial_yu(y).
	\end{equation*}
	The linearized operators around $Qe^{it}$ are
	\begin{equation*}
		L_+:=-\partial^2_y+1-5Q^{4},\quad
		L_-:=-\partial^2_y+1-Q^{4}.
	\end{equation*}
	and the generalized kernel of 
	\begin{equation*}
		\begin{pmatrix}0 & L_-\\-L_+&0\end{pmatrix}
	\end{equation*}
	is nondegenerate and spanned by
	the symmetries of the equation (see \cite{CGKT,Kw,WeI}). In  $H^1_{\rm rad}(\R)$, it is described  by the following algebraic relations, where $\rho$ is defined as the unique even solution to $L_+\rho =|y|^2Q$:
	\begin{equation}\label{fact:algebra}
		L_-Q=0,\quad L_+\Lambda Q=-2Q,\quad L_-|y|^2Q=-4\Lambda Q,\quad L_+\rho =|y|^2Q.
	\end{equation}
	From these algebraic relations, we obtain
	\begin{equation}\label{est:basic fact2}
		\left(Q,\rho\right)=-\frac12 \left(L_+ \Lambda Q,\rho\right) =-\frac12 \left(\Lambda Q,L_+ \rho\right) =-\frac12 \left(\Lambda Q,|y|^2Q \right)= \frac12 \|yQ\|^2_{L^2}.
	\end{equation}
	For the modulation analysis in Section \ref{step 1}, we define
	\begin{equation}\label{sol:ode app}
		\lambda_{\rm app}(s)=\frac{2}{\beta s^2}, \quad b_{\rm app}(s)= \frac{2}{s},
	\end{equation}
	which satisfy
	\begin{equation}\label{eq:ode appsys}
		\frac{(\lambda_{\rm app})_s}{\lambda_{\rm app}} + b_{\rm app}=0, \quad(b_{\rm app})_s+b_{\rm app}^2-\beta\lambda_{\rm app}=0,
	\end{equation}
	where  $\beta= \|Q\|_{L^4}^4/\|yQ\|_{L^2}^2>0$. Let $t_{app}(s)<0$ and $dt_{\rm app}= \lambda_{\rm app}^2 ds$, then
	\begin{equation}\label{def:tapp}
		t_{\rm app}(s) =-C_s s^{-3}, \quad \hbox{where} \quad C_s = \frac{4}{3\beta^2}.
	\end{equation}
	As in \cite{LeMR}, we fix an integer $K\geq7$ large enough and define
	\begin{align*}
		&\Sigma_K:= \{(j,k)\in \N^2 \ | \ j+k\leq K \},\\
		\mathcal Y:= \{\psi\in \mathcal{C}^\infty(\R\backslash \{0\}) \ | \ \forall\, \alpha\in\N,\ &\exists\, C,\kappa_\alpha>0,\,\forall\, x\in\R\backslash\{0\}, \
		|\partial^\alpha\psi(x)|\leq C (1+|x|)^{\kappa_\alpha} Q(x) \}.
	\end{align*}
	From the kernel properties of $L_+$ and $L_-$ (see \cite{CoLe11:NLS:slt,MeRS:NLS:blp}), it follows that
	\begin{align}
		&\forall\, h \in \mathcal{Y} \ \text{with}\ (h,\p_yQ)=0, \ \exists  \ h_+\in \mathcal{Y}, \ L_+ h_+ = h,\label{eq:Lp}\\
		&\forall \, h \in \mathcal{Y} \ \text{with}\ (h,Q)=0, \ \exists\  h_-\in \mathcal{Y}, \ L_- h_- = h.\label{eq:Ln}
	\end{align}
	Based on Proposition 3.2 in \cite{LeMR} (see also \cite{RaS,TX}), the solution $u_c$ admits the modulation decomposition 
	\begin{equation}\label{modulation dec of u}
		u_c(t,x)=\frac{1}{\lambda_c^{\frac{1}{2}}(s)}
		\left(P_{b_c}+\sigma_{b_c}\right)\left(s,y\right) e^{i\gamma_c(s)}=:\widetilde{Q}_c(t,x)+\tilde{u}_c(t,x),
	\end{equation}
	where
	\begin{align}\label{Pb}
		&P_{b_c}(s,y):=P_c(s,y)e^{-i\frac{b_c(s)|y|^2}{4}},\quad \sigma_{b_c}(s,y)=\sigma_c(s,y)e^{-i\frac{b_c(s)|y|^2}{4}},\\\label{P}
		&P_c(s,y):=Q(y)+\sum_{(j,k)\in\Sigma_K} b_c^{2j}\lambda_c^{k+1} P_{j,k}^+(y)
		+i\sum_{(j,k)\in\Sigma_K}  b_c^{2j+1}\lambda_c^{k+1} P_{j,k}^-(y),\\ 
		&P_{j,k}^{\pm}\in H^1_{\rm rad}(\R) \cap \mathcal Y,\quad \frac{ds}{dt}=\frac{1}{\lambda_c^2},\quad y=\frac{x}{\lambda_c(s)}.
	\end{align}
	The following uniform estimates hold:
	\begin{equation}\label{est:small est:s}
		\|\sigma_{b_c}(s)\|_{H^1}\lesssim s^{-(K+1)},\quad
		\left|\frac{\lambda_c^{\frac  12}(s)}{\lambda_{\rm app}^{\frac 12}(s)}-1\right|+
		\left|\frac{b_c(s)}{b_{\rm app}(s)}-1\right|
		\lesssim s^{-1}.
	\end{equation}
	According to Proposition 2.1 in \cite{LeMR}, we have
	\begin{equation}\label{eq:P}
		i\partial_s P_c +\partial^2_y P_c-P_c+f(P_c)+\lambda_c g(P_c)
		+\theta_c \frac{|y|^2}{4}P_c =(\Psi_K)_c,
	\end{equation}
	and
	\begin{align}\label{eq:Pb}
		i\partial_s P_{b_c}+\partial^2_y P_{b_c}-&P_{b_c}+f(P_{b_c})+\lambda_c g(P_{b_c})
		-i\frac{(\lambda_c)_s}{\lambda_c}\Lambda P_{b_c}\\\nonumber 
		=-&i\left(\frac{(\lambda_c)_s}{\lambda_c}+b_c\right)\Lambda P_{b_c}+((b_c)_s+b_c^2-\theta_c)\frac{|y|^2}{4}P_{b_c}+(\Psi_K)_c e^{-i\frac{b_c|y|^2}{4}},
	\end{align}
	where 
	\begin{align}\label{theta}
		\theta_c= \sum_{(j,k)\in\Sigma_K}& b_c^{2j}\lambda_c^{k+1} \beta_{j,k},\quad \beta_{j,k} \in \R,\quad  \beta_{0,0}=\beta,\\ 
		\label{est:error}
		\sup_{y\in \R} \left(e^{\frac{|y|}{2}}\left( |(\Psi_K)_c| + |\partial_y (\Psi_K)_c|\right)\right)
		\lesssim& \lambda_c\left(\left|\frac{(\lambda_c)_s}{\lambda_c}+b_c \right|+\left|(b_c)_s+b_c^2-\theta_c\right|\right)
		+(|b_c|^2+\lambda_c)^{K+2}.
	\end{align}
	And by the definition in \eqref{modulation dec of u}, for
	\begin{equation}\label{def:Pblamb}
		\widetilde{Q}_c(s,x):=\frac{1}{\lambda_c^{\frac{1}{2}}(s)}P_{b_c}\left(s,\frac{x}{\lambda_c(s)}\right)e^{i\gamma_c(s)},
	\end{equation}
	we have
	\begin{equation}\label{est:Pblamb dmass}
		\left|\frac{d}{ds}\int_{\R}|\widetilde{Q}_c|^2\,dx\right|
		\lesssim
		\lambda_c\left(
		\left|\frac{(\lambda_c)_s}{\lambda_c}+b_c\right|
		+\left|(b_c)_s+b_c^2-\theta_c\right|
		\right)
		+(b_c^2+\lambda_c)^{K+2},
	\end{equation}
	and
	\begin{equation}\label{est:Pblamb denergy}
		\left|\frac{d}{ds}E(\widetilde{Q}_c)\right|
		\lesssim
		\frac{1}{\lambda_c^2}\left(
		\left|\frac{(\lambda_c)_s}{\lambda_c}+b_c\right|
		+\left|(b_c)_s+b_c^2-\theta_c\right|
		+(b_c^2+\lambda_c)^{K+2}
		\right).
	\end{equation}
	Moreover, there exist $\eta_{j,k}\in\R$ for $(j,k)\in\Sigma_K$ such that
	\begin{equation}\label{est:Pblamb energy}
		\left|E(\widetilde{Q}_c)
		-\frac{\int_{\R}|y|^2Q^2\,dy}{8}\mathcal{E}_c(b_c,\lambda_c)\right|
		\lesssim \frac{(b_c^2+\lambda_c)^{K+2}}{\lambda_c^2},
	\end{equation}
	where
	\begin{equation}\label{def:Eblamb}
		\mathcal{E}_c(b_c,\lambda_c)=\frac{b_c^2}{\lambda_c^2}-\frac{2\beta}{\lambda_c}+\frac{1}{\lambda_c}\sum_{(j,k)\in\Sigma_K,j+k\geq 1}b_c^{2j}\lambda_c^k\eta_{j,k}.
	\end{equation}
	Hence by \eqref{sol:ode app},\eqref{def:tapp}, \eqref{P}, \eqref{est:small est:s}, and \eqref{theta}, direct computation yields as $t \to 0^-$,
	\begin{align}\label{estim tilde u}
		\|\tilde{u}_c\|_{L^2}\lesssim \lambda_c^4, &\quad \|\p_x\tilde{u}_c\|_{L^2}\lesssim \lambda_c^3,\\\label{lambda b}
		\lambda_c(t)=C_\lambda|t|^{\frac{2}{3}}(1+o(1)),&\quad b_c(t)=C_b|t|^{\frac{1}{3}}(1+o(1)), 
	\end{align}
	and
	\begin{align}
		P_c(s,y)=Q+\lambda_c P_{0,0}^{+}+ib_c\lambda_c P_{0,0}^{-}&+O\left(\lambda_c^2e^{-c|y|}\right),\quad \theta_c=\beta\lambda_c +O\left(\lambda_c^2\right),
	\end{align}
	where $C_\lambda =\frac{2}{\beta} C_s^{-\frac{2}{3}}, C_b = 2 C_s^{-\frac{1}{3}}$, and  $P_{0,0}^\pm$ satisfy
	\begin{equation}\label{P00+-:equation}
		L_+P_{0,0}^+- Q^3-\frac{1}{4}\beta|y|^2Q=0,\quad L_-P_{0,0}^-+ P_{0,0}^+=0.
	\end{equation}
	Since $b_c^2/\lambda_c \to2\beta$ by \eqref{lambda b}, expanding the mass of $P_c$ in \eqref{P} yields
	\begin{equation*}
		\|P_c\|_{L^2}^2-\|Q\|_{L^2}^2=2\lambda_c(Q,P_{0,0}^+)+2\lambda_c b_c^2(Q,P_{1,0}^+)+\lambda_c^2\left(2(Q,P_{0,1}^+)+\|P_{0,0}^+\|_{L^2}^2\right)
		+O(\lambda_c^3).
	\end{equation*}
	By \eqref{estim tilde u}, we have $\|\sigma_{b_c}\|_{L^2}\lesssim\lambda_c^4$. Then by the mass conservation law, we obtain
	\begin{equation*}
		\|P_c\|_{L^2}^2-\|Q\|_{L^2}^2
		=-2\text{Re}(P_{b_c},\overline{\sigma_{b_c}})
		-\|\sigma_{b_c}\|_{L^2}^2=O(\lambda_c^4).
	\end{equation*}
	Comparing these two equalities, we have
	\begin{equation}\label{profile mass coefficient identities}
		(Q,P_{0,0}^+)=0,\quad
		4\beta(Q,P_{1,0}^+)+2(Q,P_{0,1}^+)+\|P_{0,0}^+\|_{L^2}^2=0.
	\end{equation}
	
	For the modulation parameters $\lambda_c, b_c, \gamma_c$ of $u_c$, we define 
	\begin{equation}\label{def:modul}
		\Mod_c(s) =\begin{pmatrix}
			\frac{(\lambda_c)_s}{\lambda_c}+ b_c\\
			(b_c)_s+b_c^2-\theta_c\\
			1-(\gamma_c)_s
		\end{pmatrix},
	\end{equation}
	By Lemma 4.1 in \cite{LeMR}, this satisfies
	\begin{equation}\label{est:modul}
		|\Mod_c(s)|\lesssim s^{-(K+2)}.
	\end{equation}
	
	To prove the uniqueness, we decompose
	\begin{equation}\label{tildeu}
		u(t,x)=u_c(t,x)+\tilde{\tilde{u}}(t,x).
	\end{equation}
	And we define $v,w$ by
	\begin{equation*}
		u(t,x)=\frac{1}{\lambda_c^\frac{1}{2}(s)}v\left(s,y\right)e^{i\gamma_c(s)},\quad w(s,y)=v(s,y)e^{i\frac{b_c(s)|y|^2}{4}},
	\end{equation*}
	where $v_c,w_c$ are similarly defined. Hence by \eqref{tildeu}, we have
	\begin{equation}\label{epset:def}
		v\left(s,y\right)=v_c\left(s,y\right)+\eps\left(s,y\right),\quad w\left(s,y\right)=w_c\left(s,y\right)+\et\left(s,y\right),
	\end{equation}
	where 
	\begin{align}\label{tildetildeu eps}
		&\tilde{\tilde{u}}(t,x)=\frac{1}{\lambda_c^{\frac{1}{2}}(s)}\eps\left(s,\frac{x}{\lambda_c(s)}\right)e^{i\gamma_c(s)},\\
		&\et\left(s,y\right)=\eps\left(s,y\right) e^{i\frac{b_c(s)|y|^2}{4}},\quad \eps=\eps_1+i\eps_2.
	\end{align}
	Then direct computation shows that $\tilde{\tilde{u}}$ satisfies
	\begin{equation}\label{equ2tilde}
		i\partial_t\tilde{\tilde{u}}+\partial_x^2\tilde{\tilde{u}}+\left(|u|^4u-|u_c|^4u_c\right)+\left(|u|^2u-|u_c|^2u_c\right)=0.
	\end{equation}
	Moreover, for the discussion of the energy-Morawetz estimates in Sections \ref{property of u}  and \ref{step 2}, we define the linearized energy functional of $\psi(t,y)$ by
	\begin{align*}
		\HHH(\psi;\eta):=&\frac12\|\partial_y \psi\|_{L^2}^2+\frac12\|\psi\|_{L^2}^2-\int_{\R} \left(F(\eta+\psi)-F(\eta)-dF(\eta)\psi\right)\,dy\\
		&-\lambda_c \int_{\R} \left(G(\eta+\psi)-G(\eta)-dG(\eta)\psi\right)\,dy.
	\end{align*}
	and the localized Morawetz functional by
	\begin{equation*}
		\JJJ(\psi):=\frac12\text{Im}\int_{\R}\partial_y \phi_A (y) \partial_y \psi\, \overline{\psi} \, dy,
	\end{equation*}
	where  $\phi:\R\rightarrow \R$ is a smooth, even, convex function that nondecreases on $\R^+$ with
	\begin{equation}\label{phi}
		\phi'(r)=
		\begin{cases}
			r, & 0\leq r<1,\\
			3-e^{-r}, & r>2.
		\end{cases}
	\end{equation}
	and we set $\phi(x)=\phi(|x|)$ and $\phi_A(x)=A^2\phi\left(x/A\right)$ for $A\gg1$.
	
	These functionals are stated in a general form. The precise choice of $(\psi;\eta)$ will be specified in the subsequent sections, where we take $(\psi,\eta)=(\sigma_b,P_b)$ and $(\psi,\eta)=(\eps,v_c)$, respectively. In the latter case, by \eqref{epset:def} and \eqref{tildetildeu eps}, the functionals can be rewritten in terms of $\tilde{\tilde{u}}$ and $u_c$ as follows:
	\begin{align}\label{H:def}
		\HHH(\eps;v_c)=&\frac12\|\partial_y \eps\|_{L^2}^2+\frac12\|\eps\|_{L^2}^2-\int_{\R} \left(F(v_c+\eps)-F(v_c)-dF(v_c)\eps\right)\,dy\\\nonumber
		&-\lambda_c \int_{\R} \left(G(v_c+\eps)-G(v_c)-dG(v_c)\eps\right)\,dy\\\nonumber
		=&\frac12\lambda_{c}^2\|\partial_x \tilde{\tilde{u}}\|_{L^2}^2+\frac12\|\tilde{\tilde{u}}\|_{L^2}^2- \lambda_{c}^2\int_{\R}\left(F(u_c+\tilde{\tilde{u}}) - F(u_c) - dF(u_c)\tilde{\tilde{u}}\right)\,dx\\\nonumber
		&- \lambda_{c}^2\int_{\R}\left(G(u_c+\tilde{\tilde{u}}) - G(u_c) - dG(u_c)\tilde{\tilde{u}}\right)\,dx,
	\end{align}
	and
	\begin{equation}\label{J:def}
		\JJJ(\eps)=\frac12\text{Im}\int_{\R}\partial_y \phi_A (y)\partial_y \eps\, \overline{\eps} \, dy=\frac{\lambda_{c}^2}{2}\text{Im}\int_{\R}A^2\partial_x\phi\left(\frac{x}{A\lambda_c}\right)\partial_x\tilde{\tilde{u}}\,\overline{\tilde{\tilde{u}}}\,dx.
	\end{equation}
	%
	%
	%
	%
	\section[Conformal speed of minimal mass blow-up]{Conformal speed of minimal mass blow-up solution $u$.}\label{property of u} 
	In this section, we first establish uniform properties that hold for an arbitrary minimal mass blow-up solution $u$ of \eqref{dNLS}. We prove that $u$ blows up with the conformal speed:
	\begin{equation*}
		\|\partial_x u(t)\|_{L^2} \sim \frac{1}{|t|^{2/3}}, \quad \text{as}\quad t \to 0^{-}.
	\end{equation*}
	At the same time, we obtain refined estimates for the remainder $\sigma_b$. These estimates will later allow us to compare an arbitrary solution $u$ with the reference solution $u_c$ constructed in \cite{LeMR}, and ultimately to prove the uniqueness by controlling the difference $u - u_c$ in subsequent sections.
	%
	%
	%
	%
	\subsection{A priori bounds}\label{priori bounds of reminder}
	We begin with a variational control of $u$ using the standard modulation theory.
	\begin{lemma}\label{lem:var}
		Let $E_0 \in \mathbb{R}$ and let $u$ be a solution of \eqref{focusing dNLS} with even initial data $u(t_0) \in H^1(\mathbb{R})$ and
		\begin{equation*}
			\|u(t_0)\|_{L^2} = \|Q\|_{L^2},\quad E(u(t_0)) = E_0,
		\end{equation*}
		which blows up at time $T^* = 0$. Then for $t$ close enough to $0^-$, $u$ admits a geometrical decomposition
		\begin{equation}\label{decomposition}
			u(t,x) = \frac{1}{\lambda^{\frac{1}{2}}(t)} \left(Q + \epsilon\right)\left(t,\frac{x}{\lambda(t)}\right)e^{i\gamma(t)},
		\end{equation}
		for some $C^1$ parameters $(\lambda(t),\gamma(t)) \in \mathbb{R}_+^* \times \mathbb{R}$ satisfying
		\begin{equation}
			\|\epsilon(t)\|_{H^1} \to 0, \quad \text{as} \quad t \to 0^-.
		\end{equation}
	\end{lemma}
	
	\begin{proof}
		As in the proof of Lemma 1.1 in \cite{LeMR}, we apply concentration compactness argument to the rescaled function
		\begin{equation*}
			v_0(t,x) = \lambda_0^{\frac{1}{2}}(t) u(t,\lambda_0(t)x)
			\quad \text{with} \quad
			\lambda_0(t) = \frac{\|\partial_x Q\|_{L^2}}{\|\partial_x u(t)\|_{L^2}}.
		\end{equation*}
		Then $\|v_0\|_{L^2} = \|Q\|_{L^2}$ and $\|\partial_x v_0\|_{L^2} = \|\partial_x Q\|_{L^2}$. By the energy conservation law, we have
		\begin{equation*}
			\frac{1}{2} \|\partial_x v_0\|_{L^2}^2 - \frac{1}{6} \|v_0\|_{L^6}^6=\lambda_0^2(t)E_0+\frac{\lambda_0(t)}{4} \|v_0\|_{L^4}^4 \to 0, \quad \text{as}\quad t \to 0^-.
		\end{equation*}
		Hence by a standard concentration compactness argument (see \cite{LP,MeR3}), up to translation and phase shift, $v_0$ converges to $Q$ in $H^1(\mathbb{R})$. Since the initial data are even, the translation parameter can be taken to be zero by symmetry. This yields the decomposition \eqref{decomposition} with $\|\epsilon\|_{H^1} \to 0$.
	\end{proof}
	The decomposition in Lemma \ref{lem:var} provides a rough profile of the solution. Based on Proposition 2.1 in \cite{LeMR}, we sharpen the decomposition \eqref{decomposition} for $t$ close enough to $0^-$,
	\begin{equation}\label{decompostion of u}
		u(t,x) = \frac{1}{\lambda^{\frac12}(t)} (P_b+\sigma_{b})\left(t,\frac{x}{\lambda(t)}\right)e^{i\gamma(t)},
	\end{equation}
	where
	\begin{align}\label{Pb of u}
		&P_{b}(t,y):=P(t,y)e^{-i\frac{b(t)|y|^2}{4}},\quad \sigma_{b}(t,y)=\sigma(t,y)e^{-i\frac{b(t)|y|^2}{4}},\quad y=\frac{x}{\lambda(t)},\\\label{P of u}
		&P(t,y):=Q(y)+\sum_{(j,k)\in\Sigma_K} b^{2j}\lambda^{k+1} P_{j,k}^+(y)
		+i\sum_{(j,k)\in\Sigma_K}  b^{2j+1}\lambda^{k+1} P_{j,k}^-(y),
	\end{align}
	and $\sigma_{b}$ obeys the following orthogonality structure:
	\begin{equation}\label{eq:orth struct}
		\text{Re}(\sigma_{b},\overline{i\Lambda P_b})=\text{Re}(\sigma_{b},\overline{|y|^2P_b})=\text{Re}(\sigma_{b},\overline{i\rho_b} )=0,\quad \rho_b(t,y)=\rho(y)e^{-i\frac{b(t)|y|^2}{4}}.
	\end{equation}
	By Lemma 3.1 in \cite{LeMR}, the parameters $\lambda$, $b$ and $\gamma$ can be chosen $C^1$, with
	$\lambda(t)\to0$, $b(t)\to0$ and $\|\sigma_b(t)\|_{H^1}\to0$ as $t\to0^-$. And we use the definition of $\Mod$ in \eqref{def:modul} with the parameters of $u$. With these orthogonality conditions, we now recall the coercivity property of the linearized operators $L_\pm$ around $Q$ in $H^1_{\rm rad}(\R)$, which will be crucial in the energy estimates below. For a proof, see \cite{LeMR,MeR2,RaS,W}. 
	\begin{lemma}\label{lem:Lpm coer}
		For any $\eps=\eps_1+i\eps_2\in H^1_{\rm rad}(\R)$, there exists a constant $C>0$ such that
		\begin{equation}\label{specprop}
			(L_{+}\eps_1,\eps_1)+(L_{-}\eps_2,\eps_2)\geq C\|\eps\|_{H^1}^2-\frac{1}{C}\left[(\eps_1,Q)^2+(\eps_1,|y|^2Q)^2+(\eps_2,\rho)^2\right].
		\end{equation}
	\end{lemma}
	Based on the refined decomposition \eqref{decompostion of u}, we now derive the energy bound for the remainder $\sigma_b$ and modulation estimates. These estimates are the key tools for controlling the dynamics of an arbitrary minimal mass blow-up solution $u$.
	
	\begin{lemma}\label{lem:energy_mod}
		The following estimates hold for $t$ close enough to $0^-$:
		\begin{enumerate}
			\item Control of the geometrical parameters:
			\begin{equation}\label{eq:mod_control}
				|\mathrm{Mod}(s)| \lesssim (\lambda+b^2)^2 + (\lambda+b^2)\|\sigma_b\|_{H^1} + \|\sigma_b\|_{H^1}^2 + (\lambda+b^2)^{K+2},
			\end{equation}
			where $ds/dt=\lambda^{-2}$.
			\item Energy bound:
			\begin{equation}\label{eq:energy_bound}
				b^2 + \|\sigma_b\|_{H^1}^2 \lesssim \lambda\frac{\|Q\|_{L^4}^4}{4}+ O((\lambda+b^2)^2) .
			\end{equation}
		\end{enumerate}
	\end{lemma}
	
	\begin{proof}
		For the modulation estimates, we sketch the computation of the modulation equations which is a simplified version of the proof of Lemma 4.1 in \cite{LeMR}. Injecting \eqref{decompostion of u} into \eqref{focusing dNLS} and using the equation for $P_b$ in \eqref{eq:Pb} yields
		\begin{align}\label{eq:epsilon}
			i(\sigma_b)_s&+\partial^2_y \sigma_b+ib\Lambda\sigma_b-\sigma_b+\left(f(P_b+\sigma_b)-f(P_b)\right)+\lambda\, \left(g(P_b+\sigma_b)-g(P_b)\right)\\\nonumber
			&-i\left(\frac{\lambda_s}{\lambda}+b\right)\Lambda (P_b+\sigma_b)
			+(1-\gamma_s)(P_b+\sigma_b)
			+\left(b_s+b^2-\theta\right)\frac{|y|^2}{4}P_b
			=-\Psi_K e^{-i\frac{b|y|^2}{4}}.
		\end{align}
		To obtain the dynamics of $\lambda$, $b$ and $\gamma$, we differentiate the orthogonality conditions in \eqref{eq:orth struct} and use \eqref{eq:epsilon} and the estimate for $\Psi_K$ in \eqref{est:error}. By direct computation, we estimate as follows:
		\begin{equation}\label{est:eps orth1:t2}
			|\text{Re}(\sigma_b,\overline{i \partial_s(\Lambda P_b)})| \lesssim \|\sigma_b\|_{L^2}\Big(|\Mod(s)|+b^2(s) + \lambda(s)\Big),
		\end{equation}
		\begin{equation}\label{est:struct1}
			\partial^2_y \sigma_b+ib\Lambda\sigma_b=e^{-ib\frac{|y|^2}{4}}\partial^2_y \left(e^{ib\frac{|y|^2}{4}} \sigma_b\right)+b^2\frac{|y|^2}{4}\sigma_b,
		\end{equation}
		\begin{equation}\label{est:struct2}
			f(P_b+\sigma_b)-f(P_b)=e^{-ib\frac{|y|^2}{4}}df(P)\left(e^{ib\frac{|y|^2}{4}}\sigma_b\right)+O(\lambda|\sigma_b|+|\sigma_b|^2),
		\end{equation}
		and
		\begin{equation}\label{est:struct3}
			\lambda \left(g(P_b+\sigma_b)-g(P_b)\right)=O(\lambda|\sigma_b| ).
		\end{equation}
		Therefore, we have
		\begin{align}\label{est:eps orth1:t1-1}
			&\text{Re}\left(-\partial^2_y \sigma_b-ib\Lambda\sigma_b+\sigma_b-(f(P_b+\sigma_b)-f(P_b))-\lambda \left( g (P_b+\sigma_b)-g(P_b)\right),\overline{\Lambda P_b}\right)\\\nonumber
			=&-2\text{Re}\left(\sigma_b, \overline{P_b}\right)+2b\text{Re}\left(\sigma_b, \overline{i \Lambda P_b}\right)+O\left((\lambda+b^2)\|\sigma_b\|_{H^1}+\|\sigma_b\|_{H^1}^2\right),
		\end{align}
		Similarly, we estimate 
		\begin{align}\label{est:eps orth1:t1-2}
			&\text{Re}\left(-i\left(\frac{\lambda_s}{\lambda}+b\right)\Lambda(P_b+\sigma_b)+(1-\gamma_s)(P_b+\sigma_b)+(b_s+b^2-\theta)\frac{|y|^2}{4}P_b,\overline{\Lambda P_b}\right)\\\nonumber
			=&-\frac{1}{4}\left(b_s+b^2-\theta\right) \|yQ\|_{L^2}^2 +O((\lambda+\|\sigma_b\|_{H^1})|\Mod(s)|),
		\end{align}
		and
		\begin{equation}\label{est:eps orth1:t1-3}
			\left| \text{Re}\left(\Psi_K,\overline{\Lambda P-ib\frac{|y|^2}{2}P}\right)\right|\lesssim \lambda |\Mod(s)| + (b^2+\lambda)^{K+2}.
		\end{equation}
		Combining \eqref{est:eps orth1:t2}, \eqref{est:eps orth1:t1-1}, \eqref{est:eps orth1:t1-2}, and \eqref{est:eps orth1:t1-3} together yields 
		\begin{equation*}
			|b_s+b^2-\theta| \lesssim (\lambda+\|\sigma_b\|_{H^1})|\Mod(s)| +|\text{Re}\left(\sigma_b, \overline{P_b}\right)|+(\lambda+b^2)\|\sigma_b\|_{H^1} + \|\sigma_b\|_{H^1}^2+(\lambda+b^2)^{K+2}.
		\end{equation*}
		Now by the mass conservation law, using the definition of $P_b$ in \eqref{Pb of u} and $(Q,P^{+}_{0,0})=0$, we obtain
		\begin{equation}\label{mass conservation law}
			\|Q\|^2_{L^2}=\|P_b + \sigma_b\|^2_{L^2} =\|Q\|^2_{L^2}+ \|\sigma_b\|_{L^2}^2 + 2\text{Re}\left(\sigma_b,\overline{P_b}\right)+O(\lambda(\lambda+b^2)),
		\end{equation}
		which yields
		\begin{equation}\label{sigmab Pb}
			|\text{Re}\left(\sigma_b, \overline{P_b}\right)| \lesssim \|\sigma_b\|_{L^2}^2+\lambda(\lambda+b^2).
		\end{equation}
		Therefore, we have
		\begin{equation*}
			|b_s+b^2-\theta| \lesssim (\lambda+\|\sigma_b\|_{H^1})|\Mod(s)| +(\lambda+b^2)^2+(\lambda+b^2)\|\sigma_b\|_{H^1} + \|\sigma_b\|_{H^1}^2+(\lambda+b^2)^{K+2}.
		\end{equation*}
		Using the other orthogonality conditions in \eqref{eq:orth struct} in the same way, we obtain
		\begin{equation*}
			|\Mod(s)| \lesssim (\lambda+\|\sigma_b\|_{H^1})|\Mod(s)|+(\lambda+b^2)^2+(\lambda+b^2)\|\sigma_b\|_{H^1} + \|\sigma_b\|_{H^1}^2+(\lambda+b^2)^{K+2}.
		\end{equation*}
		from which we can obtain \eqref{eq:mod_control}.
		
		We next consider the energy conservation law. From the refined modulation decomposition, we compute the kinetic energy
		\begin{equation*}
			\|\partial_x u\|_{L^2}^2 = \frac{1}{\lambda^2}\|\partial_y P_b + \partial_y \sigma_b\|_{L^2}^2.
		\end{equation*}
		By the definition of $P_b$ in \eqref{Pb of u}, we have
		\begin{equation*}
			\partial_y P_b = \partial_y Q e^{-i\frac{b|y|^2}{4}}
			- i\frac{b}{2}yQe^{-i\frac{b|y|^2}{4}}
			+\lambda\partial_yP_{0,0}^+e^{-i\frac{b|y|^2}{4}}
			+O(\lambda(|b|+\lambda)),
		\end{equation*}
		which implies
		\begin{equation*}
			\|\partial_y P_b\|_{L^2}^2 = \|\partial_y Q\|_{L^2}^2 + \frac{b^2}{4}\|yQ\|_{L^2}^2 + 2\lambda(\partial_y Q, \partial_y P_{0,0}^+) + O((\lambda+b^2)^2).
		\end{equation*}
		Therefore, we have
		\begin{align*}
			\lambda^2\|\partial_x u\|_{L^2}^2=&\|\partial_y Q\|_{L^2}^2+\frac{b^2}{4}\|yQ\|_{L^2}^2+2\lambda(\partial_y Q,\partial_y P_{0,0}^+)\\
			&+2\text{Re}\left(\partial_y P_b,\overline{\partial_y\sigma_b}\right)+\|\partial_y\sigma_b\|_{L^2}^2+O((\lambda+b^2)^2).
		\end{align*}
		Similarly, we expand the nonlinear terms $\|u\|_{L^6}^6$ and $\|u\|_{L^4}^4$ by Taylor's formula. We have
		\begin{equation*}
			\begin{aligned}
				\lambda^2\|u\|_{L^6}^6 =& \|P_b+\sigma_{b}\|_{L^6}^6\\
				=& \|Q\|_{L^6}^6 + 6\lambda(Q^5, P_{0,0}^+) + 6 \text{Re} \left(\sigma_b,\overline{|P_b|^4P_b}\right)  \\
				&+3\left(Q^4,|\sigma_{b}|^2\right)+12 \left(Q^4,\sigma_1^2\right)+ O\left(\lambda(\lambda+b^2)+(|b|+\lambda)\|\sigma_b\|^2_{H^1}+ \|\sigma_b\|^3_{H^1} \right),
			\end{aligned}
		\end{equation*}
		and
		\begin{equation*}
			\lambda^2	\|u\|_{L^4}^4 = \lambda \|Q\|_{L^4}^4 + O\left(	\lambda^2+	\lambda \|\sigma_b\|_{H^1} \right),
		\end{equation*}
		where \(\sigma_b = \sigma_1 + i\sigma_2\). Then combining the above equations yields 
		\begin{equation*}
			\begin{aligned}
				\lambda^2E_0
				=&\frac{b^2}{8}\|yQ\|_{L^2}^2-\frac{\lambda}{4}\|Q\|_{L^4}^4
				-\lambda\left(\partial_y^2Q+Q^5,P_{0,0}^+\right)\\
				&+\frac12\|\partial_y\sigma_b\|_{L^2}^2
				-\frac52(Q^4,\sigma_1^2)-\frac12(Q^4,\sigma_2^2)\\
				&-\text{Re}\left(\sigma_b,\overline{\partial_y^2P_b+|P_b|^4P_b}\right)\\
				&+O\left((\lambda+b^2)^2+(\lambda+b^2)\|\sigma_b\|_{H^1}
				+(|b|+\lambda+\|\sigma_b\|_{H^1})\|\sigma_b\|_{H^1}^2\right)\\
				=&\frac{b^2}{8}\|yQ\|_{L^2}^2-\frac{\lambda}{4}\|Q\|_{L^4}^4
				+\frac12(L_+\sigma_1,\sigma_1)+\frac12(L_-\sigma_2,\sigma_2)\\
				&-\text{Re}\left(\sigma_b,\overline{\partial_y^2P_b-P_b+|P_b|^4P_b}\right)\\
				&+O\left((\lambda+b^2)^2+(\lambda+b^2)\|\sigma_b\|_{H^1}
				+(|b|+\lambda+\|\sigma_b\|_{H^1})\|\sigma_b\|_{H^1}^2\right).
			\end{aligned}
		\end{equation*}
		where we use the equation \eqref{sigmab Pb} and $(Q,P^{+}_{0,0})=0$ in the second equality. To estimate the remaining term, we observe that $P_b(s,y)$ satisfies
		\begin{equation*}
			i\partial_s P_b+\partial_y^2P_b-P_b+|P_b|^4P_b+\lambda|P_b|^2P_b
			=-ib\Lambda P_b+(b_s+b^2-\theta)\frac{|y|^2}{4}P_b
			+\Psi_K e^{-i\frac{b|y|^2}{4}} .
		\end{equation*}
		By the definition of $P_b$ in \eqref{Pb of u} and  the orthogonality conditions for $\sigma_b$ in \eqref{eq:orth struct}, we have
		\begin{equation*}
			\begin{aligned}
				\text{Re}(\sigma_b,\overline{i\partial_s P_b})&=\text{Re}(\sigma_b,\overline{i\partial_s P e^{-ib|y|^2/4}})+\frac{b_s}{4}\text{Re}(\sigma_b,\overline{|y|^2P_b})\\
				&=O\left(\lambda(|b|+\lambda+b^2+|\Mod|)\|\sigma_b\|_{H^1}\right).
			\end{aligned}
		\end{equation*}
		Therefore, we can rewrite:
		\begin{align}\label{lambda E0}
			\lambda^2 E_0 =& \frac{b^2}{8}\|yQ\|_{L^2}^2 - \frac{\lambda}{4}\|Q\|_{L^4}^4 + \frac{1}{2} \left(L_+\sigma_1,\sigma_1\right) + \frac{1}{2} \left(L_-\sigma_2,\sigma_2\right)\\\nonumber &+O\left((\lambda+b^2)^2+(\lambda+b^2)\|\sigma_b\|_{H^1}+(|b|+\lambda+\|\sigma_b\|_{H^1})\|\sigma_b\|_{H^1}^2\right).
		\end{align}
		Using the coercivity property in Lemma \ref{lem:Lpm coer}, we obtain
		\begin{equation*}
			(L_{+}\sigma_1,\sigma_1)+(L_{-}\sigma_2,\sigma_2)\geq C\|\sigma_b\|_{H^1}^2-\frac{1}{C}\left[(\sigma_1,Q)^2+(\sigma_1,|y|^2Q)^2+(\sigma_2,\rho)^2\right].
		\end{equation*}
		By \eqref{eq:orth struct} and \eqref{sigmab Pb}, we have
		\begin{equation*}
			\begin{aligned}
				&(\sigma_1,Q)=\text{Re}\left(\sigma_b, \overline{Q}\right)=O((|b|+\lambda)\|\sigma_b\|_{L^2}+\|\sigma_b\|_{L^2}^2+(\lambda+b^2)^2),\\
				&(\sigma_1,|y|^2Q)=\text{Re}\left(\sigma_b,\overline{|y|^2 Q}\right)=O((|b|+\lambda)\|\sigma_b\|_{L^2}),\\ &(\sigma_2,\rho)=\text{Re}\left(\sigma_b,\overline{i\rho}\right)=O((|b|+\lambda)\|\sigma_b\|_{L^2}),
			\end{aligned}
		\end{equation*}
		where we use the fact that  $|P_b-Q|\lesssim Q^{\frac{1}{2}}(|b|+\lambda)$.
		Therefore, we obtain
		\begin{equation}\label{coercivity of L}
			(L_{+}\sigma_1,\sigma_1)+(L_{-}\sigma_2,\sigma_2)\geq C\|\sigma_b\|_{H^1}^2-O\left((\lambda+b^2)^4\right).
		\end{equation}
		Injecting this into \eqref{lambda E0} yields \eqref{eq:energy_bound}.
	\end{proof}
	By Lemma \ref{lem:energy_mod}, after absorbing the small quadratic terms in \eqref{eq:energy_bound}, we have
	\begin{equation}\label{coarse blow-up bounds}
		b^2+\|\sigma_b\|_{H^1}^2\lesssim\lambda,\quad
		|\Mod|\lesssim\lambda,\quad |b_s|\lesssim\lambda,\quad
		\frac{\lambda_s}{\lambda}=-b+O(\lambda),
	\end{equation}
	which yields $\left|(\lambda^{\frac32})_t\right|\lesssim 1$. Then since $\lambda(t)\to0$, we obtain
	\begin{equation}\label{coarse scale upper}
		\lambda(t)\lesssim |t|^{\frac23}.
	\end{equation}
	%
	%
	%
	%
	\subsection{Decay away from the blow-up point and the blow-up speed}\label{subsec:exterior-decay}
	We now define $\tilde u$ and $\widetilde Q$ by \eqref{modulation dec of u} and \eqref{def:Pblamb}, respectively:
	\begin{equation*}
		u(t,x)=\widetilde Q(t,x)+\tilde u(t,x),\quad
		\widetilde{Q}(t,x):=\frac{1}{\lambda^{\frac{1}{2}}}P_{b}\left(t,\frac{x}{\lambda}\right)e^{i\gamma}.
	\end{equation*}
	Then by \eqref{decompostion of u}, we have
	\begin{equation}\label{rough physical remainder}
		\|\tilde u\|_{L^2}\leq \|\sigma_b\|_{H^1},\quad
		\lambda\|\partial_x\tilde u\|_{L^2}\leq \|\sigma_b\|_{H^1},\quad
		\|\tilde u\|_{L^\infty}\lesssim
		\lambda^{-\frac12}\|\sigma_b\|_{H^1}.
	\end{equation}
	We first establish the following decay property away from the blow-up point.
	\begin{lemma}\label{lem:fixed exterior decay}
		For every $R>0$, we have
		\begin{equation}\label{fixed exterior decay}
			\|u(t)\|_{H^1(|x|>R)}\to0,\quad\text{as}\quad t\to0^-.
		\end{equation}
	\end{lemma}
	
	\begin{proof}
		Let $\zeta\in C^\infty(\R)$ be a bounded odd function such that
		\begin{equation*}
			\zeta'\geq0,\quad
			\zeta=0\ \text{for } |x|\leq R/8,
			\quad\text{and}\quad
			\zeta'(x)=
			\begin{cases}
				1, & R/4\leq|x|\leq R/2,\\
				0, & |x|\geq R.
			\end{cases}
		\end{equation*}
		Then by \eqref{coarse blow-up bounds}, \eqref{rough physical remainder}, and the exponential decay of $\widetilde Q$, for any fixed $r>0$, we have
		\begin{equation}\label{exterior rough bounds}
			\|u\|_{L^2(|x|>r)}\lesssim\lambda^{\frac12},
			\quad
			\|u_x\|_{L^2(|x|>r)}\lesssim\lambda^{-\frac12},
			\quad
			\|u\|_{L^\infty(|x|>r)}\lesssim1.
		\end{equation}
		Direct computation yields the following localized Morawetz identity
		\begin{equation*}
			\frac{d}{dt}\text{Im}
			\int_{\R}\zeta u_x\overline u\,dx
			=2\int_{\R}\zeta'|u_x|^2\,dx
			-\frac12\int_{\R}\zeta'''|u|^2\,dx-\int_{\R}\zeta'
			\left(\frac23|u|^6+\frac12|u|^4\right)dx.
		\end{equation*}
		By the above estimates and the definition of $\zeta$, we obtain
		\begin{equation*}
			\left|\text{Im}\int_{\R}\zeta u_x\overline u\,dx\right|
			\lesssim1,\quad
			\frac{d}{dt}\text{Im}
			\int_{\R}\zeta u_x\overline u\,dx
			\geq2\int_{R/4<|x|<R/2}|u_x|^2\,dx-C,
		\end{equation*}
		where explicit integration yields
		\begin{equation}\label{exterior spacetime bound}
			\int_{t_0}^T\int_{R/4<|x|<R/2}
			|u_x|^2\,dx\,dt\lesssim1.
		\end{equation}
		We then let $v_R=\chi_0u$, where $\chi_0$ is a smooth function with $0\leq\chi_0\leq1$ and
		\begin{equation*}
			\chi_0(x)=
			\begin{cases}
				0, & |x|\leq R/4,\\
				1, & |x|\geq R/2.
			\end{cases}
		\end{equation*}
		Therefore $v_R$ satisfies
		\begin{equation}\label{exterior cutoff equation}
			i\partial_t v_R+\partial_x^2v_R=-\mathcal N(v_R)+G_0
		\end{equation}
		with
		\begin{equation*}
			G_0=2\chi_0'u_x+\chi_0''u+\mathcal N(\chi_0u)-\chi_0\mathcal N(u).
		\end{equation*}
		By \eqref{exterior rough bounds} and interpolation, we have
		\begin{equation}\label{exterior cutoff bounds}
			\|v_R(t)\|_{L^2}\to0,\quad
			\|v_R(t)\|_{H^{\frac12}}
			+\|v_R(t)\|_{L^\infty}\lesssim1.
		\end{equation}
		Since $u$ is even, it remains to prove that $\|\partial_xv_R(t)\|_{L^2(x>R)}\to0$ as $t\to0^-$. To this end, we let $\chi$ be a smooth nondecreasing
		function such that
		\begin{equation*}
			\chi(x)=
			\begin{cases}
				0, & x\leq 3R/4,\\
				1, & x\geq R.
			\end{cases}
		\end{equation*}
		We first establish a uniform bound for $\|\chi\partial_xv_R\|_{L^2}$ by decomposing $v_R$ into positive and negative frequencies. We denote the corresponding projections by $P_+$ and $P_-$, respectively. For $h=P_\pm h$ and $q=(\chi^2)'$, we have
		\begin{equation}\label{localized flux estimate}
			\pm\text{Im}\int_{\R}q\partial_xh\overline h\,dx
			\geq\int_{\R}q\left||D|^{\frac12}h\right|^2dx
			-C\|h\|_{H^{-\frac12}}^2.
		\end{equation}
		Indeed, by Plancherel's theorem and symmetrization, direct computation yields
		\begin{align*}
			\left|\pm\text{Im}\int_{\R}q\partial_xh\overline h\,dx
			-\int_{\R}q\left||D|^{\frac12}h\right|^2dx\right|
			&\lesssim
			\iint_{\R^2}
			\left|\frac{|\xi|+|\eta|}{2}-\sqrt{|\xi||\eta|}\right|
			|\widehat q(\xi-\eta)|
			|\widehat h(\xi)||\widehat h(\eta)|\,d\xi d\eta\\
			&\lesssim
			\iint_{\R^2}
			(\sqrt{|\xi|}-\sqrt{|\eta|})^2
			|\widehat q(\xi-\eta)|
			|\widehat h(\xi)||\widehat h(\eta)|\,d\xi d\eta.
		\end{align*}
		Since $h=P_\pm h$, for $\pm\xi,\pm\eta\geq0$, we have
		\begin{equation*}
			(\sqrt{|\xi|}-\sqrt{|\eta|})^2
			\langle\xi\rangle^{\frac12}
			\langle\eta\rangle^{\frac12}
			\lesssim\langle\xi-\eta\rangle^2.
		\end{equation*}
		Then by Young's inequality, we obtain
		\begin{equation*}
			\left|\pm\text{Im}\int_{\R}q\partial_xh\overline h\,dx
			-\int_{\R}q\left||D|^{\frac12}h\right|^2dx\right|\lesssim
			\|\langle\cdot\rangle^2\widehat q\|_{L^1}
			\|\langle\cdot\rangle^{-\frac12}\widehat h\|_{L^2}^2
			\lesssim\|h\|_{H^{-\frac12}}^2.
		\end{equation*}
		To justify the following computations at the $H^1$ level,
		we introduce the difference quotient
		\begin{equation*}
			D_dh=\frac{h(\cdot+d)-h}{d},\quad \text{with}\quad d\neq0.
		\end{equation*}
		We then define
		\begin{equation*}
			h_\pm=P_\pm D_dv_R,\quad
			\mathcal L_\pm=\|\chi h_\pm\|_{L^2}^2,\quad
			\mathcal L=\mathcal L_++\mathcal L_-.
		\end{equation*}
		By \eqref{exterior cutoff equation}, direct computation yields
		\begin{equation}\label{localized mass identity}
			\frac{d}{dt}\mathcal L_\pm
			=2\text{Im}\int_{\R}q\partial_xh_\pm
			\overline{h_\pm}\,dx+2\text{Im}\int_{\R}
			\chi^2P_\pm D_d(G_0-\mathcal N(v_R))
			\overline{h_\pm}\,dx.
		\end{equation}
		For the first term on the right-hand side of \eqref{localized mass identity}, by \eqref{exterior cutoff bounds}, we have
		\begin{equation*}
			\|h_\pm\|_{H^{-\frac12}}
			\lesssim\|v_R\|_{H^{\frac12}}\lesssim1,
		\end{equation*}
		which yields by \eqref{localized flux estimate}
		\begin{equation*}
			\pm\text{Im}\int_{\R}q\partial_xh_\pm \overline{h_\pm}\,dx\geq-C.
		\end{equation*}
		And for the second term on the right-hand side of \eqref{localized mass identity}, we establish the following commutator estimates. Let $p$ denote the symbol of $P_\pm$, then we have
		\begin{equation}\label{exterior symbol estimate}
			|p(\xi)-p(\eta)||\eta|\lesssim|\xi-\eta|.
		\end{equation}
		More generally, let $\mathcal S$ be a Fourier multiplier whose symbol satisfies \eqref{exterior symbol estimate}.
		Since
		\begin{equation*}
			\left|\frac{e^{id\eta}-1}{d}\right|\leq|\eta|,
		\end{equation*}
		we obtain
		\begin{equation*}
			\left|\widehat{[\chi,\mathcal S]D_dh}(\xi)\right|
			\lesssim\int_{\R}
			|\widehat{\chi'}(\xi-\eta)|
			|\widehat h(\eta)|\,d\eta.
		\end{equation*}
		Therefore, by Young's inequality, we have
		\begin{equation}\label{exterior commutator estimate}
			\|[\chi,\mathcal S]D_dh\|_{L^2}
			+\|[\chi,\mathcal S]\partial_xh\|_{L^2}
			\lesssim\|\widehat{\chi'}\|_{L^1}\|h\|_{L^2},
		\end{equation}
		which implies that \eqref{exterior commutator estimate} holds for $\mathcal S=P_\pm$. Applying this estimate to $G_0-\mathcal N(v_R)$ yields
		\begin{equation*}
			\|\chi P_\pm D_d(G_0-\mathcal N(v_R))\|_{L^2}\lesssim
			\|G_0-\mathcal N(v_R)\|_{L^2}
			+\|\chi D_d(G_0-\mathcal N(v_R))\|_{L^2}.
		\end{equation*}
		By \eqref{exterior cutoff bounds} and the definitions of $\chi$ and $\chi_0$, for $|d|$ small enough, we have
		\begin{equation*}
			|\chi D_d\mathcal N(v_R)|
			\lesssim|\chi D_dv_R|,
			\quad\chi D_dG_0=0,
		\end{equation*}
		which yields
		\begin{equation*}
			\|\chi P_\pm D_d(G_0-\mathcal N(v_R))\|_{L^2}\lesssim \|G_0\|_{L^2}+\|\mathcal N(v_R)\|_{L^2}
			+\|\chi D_dv_R\|_{L^2} \lesssim1 +\sqrt{\mathcal L}+\|G_0\|_{L^2}.
		\end{equation*}
		Hence by the Cauchy-Schwarz inequality, we have
		\begin{equation*}
			\left|\text{Im}\int_{\R}\chi^2P_\pm D_d(G_0-\mathcal N(v_R))\overline{h_\pm}\,dx\right|
			\lesssim(1+\sqrt{\mathcal L}+\|G_0\|_{L^2})\sqrt{\mathcal L_\pm} \lesssim 1+\mathcal L+\|G_0\|_{L^2}^2.
		\end{equation*}
		Combining the estimates above with \eqref{localized mass identity} yields
		\begin{equation}\label{exterior mass inequalities}
			\frac{d}{dt}\mathcal L_+ \geq-C(\mathcal L+1+\|G_0\|_{L^2}^2),\quad
			\frac{d}{dt}\mathcal L_- \leq C(\mathcal L+1+\|G_0\|_{L^2}^2).
		\end{equation}
		And for fixed $d\neq0$, by \eqref{exterior cutoff bounds}, we have
		\begin{equation*}
			\|D_dv_R(t)\|_{L^2}\leq\frac{2}{|d|}\|v_R(t)\|_{L^2}\to 0, \quad t\to0^-.
		\end{equation*}
		Then integrating the first inequality in \eqref{exterior mass inequalities} from $t$ to $0$ and the second from $t_0$ to $t$ yields
		\begin{equation*}
			\sup_{t_0\leq\tau<0}\mathcal L(\tau) \leq\|\partial_xv_R(t_0)\|_{L^2}^2+C\int_{t_0}^0(1+\|G_0(\tau)\|_{L^2}^2)\,d\tau
			+C|t_0| \sup_{t_0\leq\tau<0}\mathcal L(\tau).
		\end{equation*}
		By \eqref{exterior spacetime bound} and \eqref{exterior rough bounds}, we obtain
		\begin{equation*}
			\int_{t_0}^0\|G_0(\tau)\|_{L^2}^2\,d\tau<\infty.
		\end{equation*}
		Therefore, choosing $t_0$ sufficiently close to $0^-$ and letting $d\to0$ yield, for $ t_0\leq t<0$
		\begin{equation}\label{uniform exterior H1 bound}
			\|\chi\partial_xv_R(t)\|_{L^2}\lesssim1.
		\end{equation}
		
		We next prove the $L^2$ decay of $\chi\partial_xv_R$. For $0<\kappa<\kappa_{\max}$, we let
		\begin{equation*}
			\mathcal T_\pm
			=P_\pm P_{\leq\kappa_{\max}}P_{>\kappa},
			\quad
			h_\pm^\kappa=\mathcal T_\pm\partial_xv_R,
			\quad
			\mathcal L_\pm^\kappa
			=\|\chi h_\pm^\kappa\|_{L^2}^2.
		\end{equation*}
		where $P_{\leq\kappa}$ denotes a standard smooth frequency cutoff and $P_{>\kappa}=1-P_{\leq\kappa}$. Then by \eqref{exterior commutator estimate}, we obtain
		\begin{align*}
			\|\chi\mathcal T_\pm
			\partial_x(G_0-\mathcal N(v_R))\|_{L^2}
			&\lesssim
			\|[\chi,\mathcal T_\pm]\partial_xG_0\|_{L^2}
			+\|[\chi,\mathcal T_\pm]
			\partial_x\mathcal N(v_R)\|_{L^2}
			+\|\chi\partial_x\mathcal N(v_R)\|_{L^2}\\
			&\lesssim1+\|G_0\|_{L^2},
		\end{align*}
		where we use \eqref{exterior cutoff bounds} and \eqref{uniform exterior H1 bound} in the second inequality.
		Similarly, applying \eqref{localized flux estimate} to $h_\pm^\kappa$ yields
		\begin{equation*}
			\frac{d}{dt}\mathcal L_+^\kappa \geq-C(\mathcal L_+^\kappa+1+\|G_0\|_{L^2}^2),\quad
			\frac{d}{dt}\mathcal L_-^\kappa\leq C(\mathcal L_-^\kappa+1+\|G_0\|_{L^2}^2).
		\end{equation*}
		And for fixed $\kappa_{\max}$, by \eqref{exterior cutoff bounds}, we have
		\begin{equation*}
			\|h_\pm^\kappa(t)\|_{L^2}
			\lesssim\kappa_{\max}\|v_R(t)\|_{L^2}\to0
		\end{equation*}
		Integrating the inequalities for $\mathcal L_+^\kappa$ and $\mathcal L_-^\kappa$ from $t$ to $0$ and from $t_1$ to $t$, respectively and letting $\kappa_{\max}\to\infty$ yields, for $t_0\leq t_1\leq t<0$,
		\begin{equation}\label{exterior high frequency estimate}
			\|\chi\partial_xP_{>\kappa}v_R(t)\|_{L^2}^2
			\lesssim\|\partial_xP_{>\kappa}v_R(t_1)\|_{L^2}^2
			+\int_{t_1}^0(1+\|G_0(\tau)\|_{L^2}^2)\,d\tau.
		\end{equation}
		On the other hand, for fixed $\kappa$, by \eqref{exterior cutoff bounds}, we obtain
		\begin{equation*}
			\|\chi\partial_xP_{\leq\kappa}v_R(t)\|_{L^2} \lesssim\kappa\|v_R(t)\|_{L^2}\to0, \quad t\to0^-.
		\end{equation*}
		Therefore, taking the limit superior as $t\to0^-$ and then letting $\kappa\to\infty$ yield
		\begin{equation*}
			\limsup_{t\to0^-}
			\|\chi\partial_xv_R(t)\|_{L^2}^2
			\lesssim\int_{t_1}^0
			(1+\|G_0(\tau)\|_{L^2}^2)\,d\tau.
		\end{equation*}
		which, by letting $t_1\to0^-$, yields
		\begin{equation*}
			\|\partial_xv_R(t)\|_{L^2(x>R)}\to0.
		\end{equation*}
		By the evenness of $u$, the same holds for the case of $x<-R$. This completes the proof.
	\end{proof}
	
	Based on the $H^1$ decay established in Lemma \ref{lem:fixed exterior decay}, we now determine the orders of $\lambda$ and $b$ for an arbitrary minimal mass blow-up solution using a localized virial argument.
	
	\begin{lemma}\label{lem:coarse terminal scale}
		For $t$ close enough to $0^-$, we have
		\begin{equation}\label{coarse terminal bounds}
			\lambda(t)\sim |t|^{\frac23},\quad b(t)\sim \lambda^{\frac12}(t),\quad b(t)>0 .
		\end{equation}
	\end{lemma}
	\begin{proof}
		We first derive localized virial estimates. To this end, we introduce a bounded nonnegative function
		$\Phi\in C^\infty(\R)$ satisfying $(\Phi')^2\leq4\Phi$ and
		\begin{equation*}
			\Phi(x)=
			\begin{cases}
				x^2, & |x|\leq1,\\
				\text{const.}, & |x|\geq2.
			\end{cases}
		\end{equation*}
		We then let
		\begin{equation*}
			V(t)=\int_{\R}\Phi|u|^2\,dx.
		\end{equation*}
		By the localized virial identity and Lemma \ref{lem:fixed exterior decay}, we have
		\begin{equation}\label{localized variance identity}
			V''(t)=16E_0+2\|u(t)\|_{L^4}^4+o(1) =\frac{2\|Q\|_{L^4}^4+o(1)}{\lambda(t)},
		\end{equation}
		where we use $P_b+\sigma_b\to Q$ in $H^1$ in the last equality. Moreover, this convergence yields
		\begin{equation}\label{localized variance bounds}
			V(t)\to0,\quad V(t)\gtrsim\lambda^2(t).
		\end{equation}
		Next, to estimate $V'(t)$, expanding $u=\widetilde Q+\tilde u$, we have
		\begin{equation}\label{V'}
			V'(t)=2\text{Im}\int_{\R}\Phi'\partial_x\widetilde Q\overline{\widetilde Q}\,dx 
			+2\text{Im}\int_{\R}\Phi'(\partial_x\widetilde Q\overline{\tilde u}
			+\partial_x\tilde u\overline{\widetilde Q})\,dx
			+2\text{Im}\int_{\R}\Phi'\partial_x\tilde u\overline{\tilde u}\,dx.
		\end{equation}
		Then by \eqref{coarse blow-up bounds}, \eqref{rough physical remainder} and the exponential decay of $\widetilde Q$, we obtain
		\begin{equation*}
			\left|\text{Im}\int_{\R}\Phi'
			\partial_x\widetilde Q
			\overline{\widetilde Q}\,dx\right|
			\lesssim|b|\lesssim\lambda^{\frac12},
		\end{equation*}
		and
		\begin{equation*}
			\left|\int_{\R}\Phi'
			(\partial_x\widetilde Q\overline{\tilde u}
			+\partial_x\tilde u
			\overline{\widetilde Q})\,dx\right|\lesssim
			\|\Phi'\partial_x\widetilde Q\|_{L^2}
			\|\tilde u\|_{L^2}
			+\|\Phi'\widetilde Q\|_{L^2}
			\|\partial_x\tilde u\|_{L^2}
			\lesssim\lambda^{\frac12}.
		\end{equation*}
		Concerning the last term on the right-hand side of \eqref{V'}, for any fixed $d>0$, by \eqref{rough physical remainder} and \eqref{fixed exterior decay}, we have
		\begin{align*}
			\left|\int_{|x|<d}\Phi'
			\partial_x\tilde u\overline{\tilde u}\,dx\right|
			&\lesssim d\|\tilde u\|_{L^2}
			\|\partial_x\tilde u\|_{L^2}\lesssim d,\\
			\left|\int_{|x|\geq d}\Phi'
			\partial_x\tilde u\overline{\tilde u}\,dx\right|
			&\lesssim\|\tilde u\|_{H^1(|x|\geq d)}^2\to0.
		\end{align*}
		Therefore, taking $t\to0^-$ and then letting $d\to0$ yields
		\begin{equation}\label{localized variance derivative}
			V'(t)\to0.
		\end{equation}
		To relate $V'(t)$ to $V''(t)$, we introduce the critical energy
		\begin{equation*}
			E_{\mathrm{crit}}(u)
			=\frac12\|\partial_xu\|_{L^2}^2
			-\frac16\|u\|_{L^6}^6
			=E_0+\frac14\|u\|_{L^4}^4.
		\end{equation*}
		Then by the sharp Gagliardo-Nirenberg inequality, for any $a\in\R$, we have
		\begin{equation*}
			0\leq E_{\mathrm{crit}}(e^{ia\Phi}u)
			=E_{\mathrm{crit}}(u)+\frac{a}{2}V'(t)
			+\frac{a^2}{2}\int_{\R}(\Phi')^2|u|^2\,dx.
		\end{equation*}
		Since the discriminant of the quadratic polynomial in $a$ is nonpositive, we obtain
		\begin{equation}\label{localized phase estimate}
			(V')^2 \leq8E_{\mathrm{crit}}(u)
			\int_{\R}(\Phi')^2|u|^2\,dx \leq 32VE_{\mathrm{crit}}(u).
		\end{equation}
		For convenience, we let $W(h)=V(-h)$ for $h>0$. Combining \eqref{localized variance identity}-\eqref{localized phase estimate} yields
		\begin{equation}\label{localized variance inequalities}
			W''\gtrsim W^{-\frac12},\quad
			W''-\frac{(W')^2}{4W}\geq-C,\quad
			W(0)=W'(0)=0.
		\end{equation}
		Since $W'>0$, multiplying the first inequality in \eqref{localized variance inequalities} by $W'$ and integrating yields
		\begin{equation*}
			(W')^2\gtrsim\sqrt W,
		\end{equation*}
		which, by further integration, yields
		\begin{equation*}
			W(h)\gtrsim h^{\frac43}.
		\end{equation*}
		Then to derive the corresponding upper bound, we use the second inequality in \eqref{localized variance inequalities} and obtain
		\begin{equation*}
			(W^{\frac34})''
			=\frac34W^{-\frac14}
			\left(W''-\frac{(W')^2}{4W}\right)
			\geq-CW^{-\frac14}\geq-C'h^{-\frac13}.
		\end{equation*}
		Therefore, for $C''$ large enough, $W^{\frac34}+C''h^{\frac53}$ is convex. And since $W(0)=0$ and $W(h)\gtrsim h^{\frac43}$, we observe that
		\begin{equation*}
			\frac{W^{\frac34}(h)+C''h^{\frac53}}{h}
		\end{equation*}
		is nondecreasing and bounded below by a positive constant, which yields
		\begin{equation}\label{localized variance asymptotics}
			W(h)=a_0h^{\frac43}(1+o(1)),\quad 0<a_0<\infty.
		\end{equation}
		
		We now determine the order of $\lambda$ by a rescaling argument. For any sequence $h_n\to0^+$, we define
		\begin{equation*}
			\lambda_n(\tau)=h_n^{-\frac23}\lambda(-h_n\tau),
			\quad \tau>0.
		\end{equation*}
		By \eqref{coarse blow-up bounds} and \eqref{coarse scale upper}, we have
		\begin{equation*}
			\lambda_n(\tau)\lesssim\tau^{\frac23},\quad
			\left|\frac{d}{d\tau}\lambda_n^{\frac32}(\tau)\right|
			=\left|(\lambda^{\frac32})_t(-h_n\tau)\right|
			\lesssim1.
		\end{equation*}
		Up to a subsequence, $\lambda_n$ converges locally uniformly to $\lambda_*$ on $(0,\infty)$. Then by \eqref{localized variance asymptotics}, we obtain
		\begin{equation*}
			h_n^{-\frac43}W(h_n\tau)\to a_0\tau^{\frac43}
			\quad\text{locally uniformly on }(0,\infty).
		\end{equation*}
		Taking two derivatives in distributions and using \eqref{localized variance identity} yields
		\begin{equation}\label{rescaled variance limit}
			h_n^{\frac23}W''(h_n\tau)
			=\frac{2\|Q\|_{L^4}^4+o(1)}{\lambda_n(\tau)}
			\to\frac{4a_0}{9}\tau^{-\frac23}.
		\end{equation}
		Combining this with the locally uniform convergence of $\lambda_n$ yields
		\begin{equation*}
			2\|Q\|_{L^4}^4
			=\frac{4a_0}{9}\tau^{-\frac23}\lambda_*(\tau),
		\end{equation*}
		which implies
		\begin{equation*}
			\lambda_*(\tau)=c_\lambda\tau^{\frac23},
			\quad c_\lambda=\frac{9\|Q\|_{L^4}^4}{2a_0}.
		\end{equation*}
		Since $\lambda_*(1)=c_\lambda$ and the sequence $h_n$ is arbitrary, we obtain
		\begin{equation}\label{coarse lambda asymptotics}
			\lambda(t)=(c_\lambda+o(1))|t|^{\frac23}.
		\end{equation}
		
		Finally, for the order of $b$, we similarly define
		\begin{equation*}
			b_n(\tau)=h_n^{-\frac13}b(-h_n\tau), \quad \tau>0.
		\end{equation*}
		By \eqref{coarse blow-up bounds} and \eqref{coarse lambda asymptotics}, we have
		\begin{equation*}
			|b_n(\tau)|\lesssim\tau^{\frac13},
			\quad
			|b_n'(\tau)|\lesssim\tau^{-\frac23}.
		\end{equation*}
		Up to a subsequence, $b_n$ converges locally uniformly to $b_*$ on $(0,\infty)$. Then we observe that
		\begin{equation*}
			\frac{d}{d\tau}\lambda_n^{\frac32}(\tau)
			=\frac32\frac{b_n(\tau)}
			{\sqrt{\lambda_n(\tau)}}+o(1).
		\end{equation*}
		Therefore, passing to the limit in distributions yields
		\begin{equation*}
			b_*(\tau)=\frac23c_\lambda^2\tau^{\frac13}.
		\end{equation*}
		Since $b_*(1)=\frac23c_\lambda^2$ and the sequence $h_n$ is arbitrary, we obtain
		\begin{equation*}
			b(t)=\left(\frac23c_\lambda^2+o(1)\right)|t|^{\frac13},
		\end{equation*}
		which completes the proof of the lemma.
	\end{proof}
	%
	%
	%
	%
	\subsection{Frequency estimates for the remainder}
	Based on \eqref{coarse terminal bounds} in Lemma \ref{lem:coarse terminal scale}, we now derive frequency estimates for $\tilde u$ to control $\partial_y\sigma_b$ in the region $|y|>A$ for $A$ large enough. These estimates will be used in the subsequent energy-Morawetz argument to improve the estimates for the remainder.
	
	\begin{lemma}\label{lem:remainder frequency estimates}
		Let $r(t)=\|\sigma_b(t)\|_{H^1}$ and
		\begin{equation}\label{def of r*}
			r_*(t)=\sup_{2t\leq\tau\leq t/2}r(\tau).
		\end{equation}
		For every $B\geq1$, we have
		\begin{equation}\label{remainder high frequency}
			\|\partial_xP_{>B/\lambda(t)}\tilde u(t)\|_{L^2}
			\lesssim B^{-\frac12}
			\frac{r_*(t)+\lambda(t)}{\lambda(t)}+o(1),\quad \text{as}\quad t\to0^-,
		\end{equation}
		where $P_{>B/\lambda(t)}$ denotes a standard smooth high-frequency cutoff. Moreover, for any $\delta>0$, there exist $A$ large enough and a constant $C>0$ such that, for $t$ close enough to $0^-$, 
		\begin{equation}\label{relative exterior gradient}
			\|\partial_y\sigma_b(t)\|_{L^2(|y|>A)} \leq\delta r_*(t)+C\lambda(t).
		\end{equation}
	\end{lemma}
	
	\begin{proof}
		By the decomposition $u=\widetilde Q+\tilde u$, we have
		\begin{equation}\label{remainder equation}
			i\partial_t\tilde u+\partial_x^2\tilde u =-\mathcal N(\tilde u)+\mathfrak F,
		\end{equation}
		where
		\begin{equation*}
			\mathfrak F=-\left(\mathcal N(\widetilde Q+\tilde u)
			-\mathcal N(\widetilde Q)-\mathcal N(\tilde u)\right)
			-\left(i\partial_t\widetilde Q+\partial_x^2\widetilde Q
			+\mathcal N(\widetilde Q)\right).
		\end{equation*}
		Then by \eqref{eq:Pb}, \eqref{est:error}, \eqref{coarse blow-up bounds}, and \eqref{rough physical remainder}, direct computation yields
		\begin{equation}\label{weighted source}
			L(t):=\|e^{c|x|/\lambda}\mathfrak F\|_{L^1} \lesssim \lambda^{-\frac32}(r+\lambda),\quad
			\|e^{c|x|/\lambda}\partial_x\mathfrak F\|_{L^1}\lesssim \lambda^{-\frac52}(r+\lambda),
		\end{equation}
		and
		\begin{equation*}
			\|\mathcal N(\tilde u)\|_{H^1}
			\lesssim\lambda^{-\frac12}.
		\end{equation*}
		By the Duhamel formula, we define
		\begin{equation*}
			z(t)=\tilde u(t)+i\int_t^0
			e^{i(t-\tau)\partial_x^2}\mathcal N(\tilde u(\tau))\,d\tau.
		\end{equation*}
		Then $z(t)$ satisfies
		\begin{equation}\label{remainder linear equation}
			iz_t+\partial_x^2z=\mathfrak F.
		\end{equation}
		And by \eqref{coarse terminal bounds} in Lemma \ref{lem:coarse terminal scale}, we obtain
		\begin{equation}\label{remainder correction estimate}
			\|z(t)-\tilde u(t)\|_{H^1}
			\lesssim\int_t^0|\tau|^{-\frac13}\,d\tau
			\lesssim|t|^{\frac23}.
		\end{equation}
		For the subsequent frequency estimates, we first derive two Duhamel formulas for $z$. Fix $t_0<0$ close enough to $0^-$ and let $P_\kappa=P_{\leq\kappa}-P_{\leq\kappa/2}$ denote the Littlewood-Paley projection to frequencies $|\xi|\sim\kappa$, where $\kappa\in 2^{\mathbb Z}$. Then by \eqref{coarse terminal bounds} and \eqref{weighted source}, for fixed $\kappa$, we observe that
		\begin{equation*}
			\partial_xP_\kappa\mathfrak F\in L^1((t_0,0);L^2).
		\end{equation*}
		Moreover, by \eqref{rough physical remainder} and \eqref{remainder correction estimate}, we have
		\begin{equation*}
			\|\partial_xP_\kappa z(t)\|_{L^2}
			\lesssim\kappa\|z(t)\|_{L^2}\to0, \quad \text{as}\quad t\to0^-.
		\end{equation*}
		Therefore, we obtain the forward Duhamel formula
		\begin{equation}\label{remainder forward Duhamel formula}
			\partial_xP_\kappa z(t)
			=e^{i(t-t_0)\partial_x^2}\partial_xP_\kappa z(t_0)
			-i\int_{t_0}^t e^{i(t-\tau)\partial_x^2}
			\partial_xP_\kappa\mathfrak F(\tau)\,d\tau,
		\end{equation}
		and the backward Duhamel formula
		\begin{equation}\label{remainder backward Duhamel formula}
			\partial_xP_\kappa z(t)
			=i\int_t^0 e^{i(t-\tau)\partial_x^2}
			\partial_xP_\kappa\mathfrak F(\tau)\,d\tau.
		\end{equation}
		We now prove \eqref{remainder high frequency} by a double Duhamel argument. For convenience, we let $\ell=\lambda(t)$ for fixed $t\in(t_0,0)$. Then combining \eqref{remainder forward Duhamel formula} and \eqref{remainder backward Duhamel formula} yields
		\begin{align}\label{remainder double Duhamel estimate}
			\|\partial_xP_\kappa z(t)\|_{L^2}^2
			\leq&\|\partial_xP_\kappa z(t_0)\|_{L^2}
			\|\partial_xP_\kappa z(t)\|_{L^2}
			\\\nonumber
			&+\int_{t_0}^t\int_t^0
			\left|\dual{\partial_x\mathfrak F(t_-)}
			{e^{i(t_--t_+)\partial_x^2}P_\kappa^2
				\partial_x\mathfrak F(t_+)}\right|
			\,dt_+dt_-.
		\end{align}
		To estimate the double integral in \eqref{remainder double Duhamel estimate}, we let $\tilde t=t_+-t_-$ and denote the kernel of $e^{it\partial_x^2}P_\kappa^2$ by $K_\kappa$. Then by integration by parts in frequency, for some $c_0>0$, any integer $m_0>2$, and $j=0,2$, we have
		\begin{equation}\label{remainder kernel estimate}
			|\partial_x^jK_\kappa(-\tilde t,x-y)|
			\lesssim
			\begin{cases}
				\kappa^{1+j}(1+\kappa^2\tilde t)^{-m_0},
				& |x-y|\leq c_0\kappa\tilde t,\\
				\kappa^{1+j},
				& |x-y|>c_0\kappa\tilde t.
			\end{cases}
		\end{equation}
		We first consider the region $2t\leq t_-<t<t_+\leq t/2$. By \eqref{coarse terminal bounds} and \eqref{weighted source}, we have
		\begin{equation*}
			\|e^{c|x|/\ell}\partial_x\mathfrak F(t_-)\|_{L^1}
			\|e^{c|x|/\ell}\partial_x\mathfrak F(t_+)\|_{L^1}
			\lesssim\ell^{-5}(r_*(t)+\ell)^2.
		\end{equation*}
		And we observe that $e^{-c(|x|+|y|)/\ell} \lesssim e^{-c'\kappa\tilde t/\ell}$ for $|x-y|>c_0\kappa\tilde t$. Therefore, combining the estimates above and changing variables from $(t_-,t_+)$ to $(t_-,\tilde t)$ yield
		\begin{align*}
			&\iint_{2t\leq t_-<t<t_+\leq t/2}
			\left|\dual{\partial_x\mathfrak F(t_-)}
			{e^{i(t_--t_+)\partial_x^2}P_\kappa^2
				\partial_x\mathfrak F(t_+)}\right|\,dt_+dt_-\\
			\lesssim&\kappa\ell^{-5}(r_*(t)+\ell)^2
			\int_0^\infty\tilde t
			\left[(1+\kappa^2\tilde t)^{-m_0}
			+e^{-c'\kappa\tilde t/\ell}\right]\,d\tilde t\\
			\lesssim&
			\frac{(r_*(t)+\ell)^2}{\ell^2}
			\left[(\kappa\ell)^{-3}+(\kappa\ell)^{-1}\right].
		\end{align*}
		For the remaining time region $\Omega=([t_0,t]\times[t,0])\setminus([2t,t]\times[t,t/2])$, by direct computation, we have
		\begin{equation*}
			\tilde t\gtrsim|t_-|\gtrsim|t|,\quad
			\max(\lambda(t_-),\lambda(t_+))
			\lesssim\tilde t^{\frac23},
		\end{equation*}
		which implies that $e^{-c(|x|/\lambda(t_-)+|y|/\lambda(t_+))}\lesssim e^{-c'\kappa|t|^{\frac13}}$ for $|x-y|>c_0\kappa\tilde t$.
		Then by integration by parts, we obtain
		\begin{align*}
			&\iint_{\Omega}
			\left|\dual{\partial_x\mathfrak F(t_-)}
			{e^{i(t_--t_+)\partial_x^2}P_\kappa^2
				\partial_x\mathfrak F(t_+)}\right|\,dt_+dt_-\\
			\lesssim&
			\kappa^3\left[(1+\kappa^2|t|)^{-m_0}+e^{-c'\kappa|t|^{\frac13}}\right]
			\int_{t_0}^t\lambda^{-1}(t_-)\,dt_-
			\int_t^0\lambda^{-1}(t_+)\,dt_+\\
			\lesssim&
			\kappa^3|t|^{\frac13}
			\left[(1+\kappa^2|t|)^{-m_0}+e^{-c'\kappa|t|^{\frac13}}\right].
		\end{align*}
		By summing over the dyadic frequencies $\kappa\geq\kappa_0$, where $\kappa_0\sim B/\ell\sim B|t|^{-\frac23}$, we obtain
		\begin{equation*}
			\sum_{\kappa\geq\kappa_0}
			\left[(\kappa\ell)^{-3}+(\kappa\ell)^{-1}\right]
			\lesssim B^{-1}.
		\end{equation*}
		and for $m_0\geq6$,
		\begin{equation*}
			\sum_{\kappa\geq\kappa_0}\kappa^3|t|^{\frac13}
			\left[(1+\kappa^2|t|)^{-m_0}+e^{-c'\kappa|t|^{\frac13}}\right]
			\lesssim
			B^{3-2m_0}|t|^{\frac{m_0-5}{3}}
			+|t|^{\frac13}\kappa_0^3e^{-c'\kappa_0|t|^{\frac13}}=o(1).
		\end{equation*}
		Then since $z(t_0)\in H^1$ and $\kappa_0\to\infty$ as $t\to0^-$, we have
		\begin{equation*}
			\sum_{\kappa\geq\kappa_0}\|\partial_xP_\kappa z(t_0)\|_{L^2}^2 \lesssim
			\int_{|\xi|\gtrsim\kappa_0} |\widehat{\partial_x z(t_0)}(\xi)|^2\,d\xi \to0.
		\end{equation*}
		Therefore, summing \eqref{remainder double Duhamel estimate} over $\kappa\geq\kappa_0$ yields
		\begin{equation*}
			\|\partial_xP_{>B/\ell}z(t)\|_{L^2}^2 \lesssim B^{-1}\frac{(r_*(t)+\ell)^2}{\ell^2}+o(1),
		\end{equation*}
		which, together with \eqref{remainder correction estimate}, yields \eqref{remainder high frequency}.
		
		We next prove \eqref{relative exterior gradient}. Since $u$ is even, it suffices to consider the region $x>A\ell$. First, for the high frequencies, based on the proof of \eqref{remainder high frequency} above, we have
		\begin{equation*}
			\left\|\sum_{\kappa\ell>B}\partial_xP_\kappa\tilde u(t)\right\|_{L^2}
			\lesssim B^{-\frac12}\frac{r_*(t)+\ell}{\ell}+o(1).
		\end{equation*}
		And for the low frequencies, fixing $0<\nu<1$, we obtain by Bernstein's inequality
		\begin{equation*}
			\left\|\sum_{\kappa\ell\leq\nu}\partial_xP_\kappa\tilde u(t)\right\|_{L^2}
			\lesssim\frac{\nu}{\ell}\|\tilde u(t)\|_{L^2}
			\lesssim\frac{\nu}{\ell}r(t).
		\end{equation*}
		Finally, for the middle frequencies $\nu<\kappa\ell\leq B$, we use \eqref{remainder backward Duhamel formula} for positive frequencies and \eqref{remainder forward Duhamel formula} for negative frequencies. Then we denote the corresponding time intervals by $\mathcal I_+=[t,0)$ and $\mathcal I_-=[t_0,t]$, respectively. For $\tau\in\mathcal I_\pm$, $\pm\xi\geq0$, and $\tilde\tau=|t-\tau|$, we have
		\begin{equation*}
			\partial_\xi\left((x-y)\xi-(t-\tau)\xi^2\right)
			=x-y+2\tilde\tau|\xi|.
		\end{equation*}
		Then by integration by parts in frequency, as in \eqref{remainder kernel estimate}, for $x>0$, we have
		\begin{equation*}
			|\partial_xK_\kappa^\pm(t-\tau,x-y)|
			\lesssim
			\begin{cases}
				\kappa^2(1+\kappa x+\kappa^2\tilde\tau)^{-m_0},
				& |y|\leq c_0(x+\kappa\tilde\tau),\\
				\kappa^2,
				& |y|>c_0(x+\kappa\tilde\tau),
			\end{cases}
		\end{equation*}
		where $K_\kappa^\pm$ denotes the kernel of $e^{it\partial_x^2}P_\kappa P_\pm$. Combining these kernel estimates with the definition of $L(\tau)$ in \eqref{weighted source}, we obtain
		\begin{equation}\label{middle frequency kernel estimate}
			|\partial_xe^{i(t-\tau)\partial_x^2}P_\kappa P_\pm\mathfrak F(\tau)(x)|
			\lesssim\kappa^2L(\tau)
			\left[(1+\kappa x+\kappa^2\tilde\tau)^{-m_0}
			+e^{-c'(x+\kappa\tilde\tau)/\lambda(\tau)}\right].
		\end{equation}
		Similarly, we first consider the region $2t\leq\tau\leq t/2$. Integrating \eqref{middle frequency kernel estimate} in time yields
		\begin{align*}
			&\int_{\mathcal I_\pm\cap[2t,t/2]}
			|\partial_xe^{i(t-\tau)\partial_x^2}P_\kappa P_\pm\mathfrak F(\tau)(x)|\,d\tau\\
			\lesssim&
			\kappa^2\ell^{-\frac32}(r_*(t)+\ell)
			\int_0^\infty
			\left[(1+\kappa x+\kappa^2\tilde\tau)^{-m_0}
			+e^{-c'(x+\kappa\tilde\tau)/\ell}\right]\,d\tilde\tau\\
			\lesssim&
			\ell^{-\frac32}(r_*(t)+\ell)
			\left[(1+\kappa x)^{1-m_0}
			+\kappa\ell e^{-c'x/\ell}\right].
		\end{align*}
		Since $\nu<\kappa\ell\leq B$, by direct computation, we have
		\begin{equation*}
			\|(1+\kappa x)^{1-m_0}\|_{L^2(x>A\ell)}
			\lesssim\ell^{\frac12}(1+\nu A)^{\frac32-m_0},
		\end{equation*}
		and
		\begin{equation*}
			\|\kappa\ell e^{-c'x/\ell}\|_{L^2(x>A\ell)}
			\lesssim\ell^{\frac12}e^{-c'A}.
		\end{equation*}
		Therefore, summing over the middle frequencies yields
		\begin{equation*}
			\sum_{\nu<\kappa\ell\leq B}
			\left\|
			\int_{\mathcal I_\pm\cap[2t,t/2]}
			e^{i(t-\tau)\partial_x^2}P_\kappa P_\pm\partial_x\mathfrak F(\tau)\,d\tau
			\right\|_{L^2(x>A\ell)}
			\lesssim\varepsilon_{\nu,B}(A)\frac{r_*(t)+\ell}{\ell},
		\end{equation*}
		where $\varepsilon_{\nu,B}(A)\to0$ as $A\to\infty$ for fixed $\nu$ and $B$.
		
		For the remaining time region, we observe that $\tilde\tau\gtrsim|t|$ and $\lambda(\tau)\lesssim\tilde\tau^{\frac23}$. Since $\kappa\sim|t|^{-\frac23}$ for fixed $\nu$ and $B$, integrating \eqref{middle frequency kernel estimate} in time and summing over the middle frequencies yield
		\begin{align*}
			&\sum_{\nu<\kappa\ell\leq B}
			\left\|
			\int_{\mathcal I_\pm\setminus[2t,t/2]}
			e^{i(t-\tau)\partial_x^2}P_\kappa P_\pm
			\partial_x\mathfrak F(\tau)\,d\tau
			\right\|_{L^2(x>A\ell)}\\
			\lesssim&
			\sum_{\nu<\kappa\ell\leq B}
			\left[\kappa^{\frac32}(1+\kappa^2|t|)^{-m_0+\frac12}
			+\kappa^2e^{-c'\kappa|t|^{\frac13}}\right]
			\int_{t_0}^0L(\tau)\,d\tau\\
			\lesssim&
			\left(|t|^{\frac{2m_0-7}{6}}
			+|t|^{-\frac43}e^{-c|t|^{-\frac13}}\right)
			\int_{t_0}^0L(\tau)\,d\tau=o(1),
		\end{align*}
		where we use $L(\tau)\lesssim\lambda^{-1}(\tau)\in L^1(t_0,0)$. Moreover, for fixed $\nu$ and $B$, the sum of the initial terms in \eqref{remainder forward Duhamel formula} is bounded in $L^2$ by $C\|\partial_xz(t_0)\|_{L^2}$.
		
		Combining the estimates for the low, middle and high frequencies with \eqref{remainder correction estimate}, and using the evenness of $u$, we obtain
		\begin{equation*}
			\|\partial_x\tilde u(t)\|_{L^2(|x|>A\ell)}
			\leq\left(C\nu+CB^{-\frac12}+\varepsilon_{\nu,B}(A)\right)
			\frac{r_*(t)}{\ell}+C_1.
		\end{equation*}
		which yields
		\begin{equation*}
			\|\partial_y\sigma_b(t)\|_{L^2(|y|>A)}
			\leq\left(C\nu+CB^{-\frac12}+\varepsilon_{\nu,B}(A)\right)
			r_*(t)+C_1\ell.
		\end{equation*}
		Therefore, for any $\delta>0$, we choose successively $\nu$ small enough, $B$ large enough and $A$ large enough such that
		\begin{equation*}
			C\nu+CB^{-\frac12}+\varepsilon_{\nu,B}(A)\leq\delta.
		\end{equation*}
		Then we obtain \eqref{relative exterior gradient}.
	\end{proof}
	
	%
	%
	%
	%
	\subsection{Energy-Morawetz estimates}\label{subsec:single-profile-morawetz}
	We now derive energy-Morawetz estimates by using the functionals $\HHH=\HHH(\sigma_b;P_b)$ and $\JJJ=\JJJ(\sigma_b)$ defined in Section \ref{notation}, with $\lambda_c$ replaced by $\lambda$. We first introduce the following localized coercivity estimate. For a proof, see \cite{LeMR,RaS}.
	\begin{lemma}\label{lem:localized-coercivity}
		There exists $A_0>1$ such that for any $A>A_0$ and any even function $v=v_1+iv_2\in H^1(\R)$, we have
		\begin{equation*}
			\int_{\R}\left(\partial_y^2\phi_A|\partial_y v|^2+|v|^2-Q^4(5v_1^2+v_2^2)\right)\,dy \geq c\|v\|_{L^2}^2
			-C\left((v_1,Q)^2+(v_1,|y|^2Q)^2+(v_2,\rho)^2\right).
		\end{equation*}
	\end{lemma}
	
	To estimate the energy-Morawetz functionals and their time derivatives, we first define
	\begin{equation}\label{def of Y}
		Y_1(t)=\frac{\|\sigma_b(t)\|_{H^1}^2}{\lambda(t)},\quad
		Y(t)=\frac{\|\sigma_b(t)\|_{H^1}^2}{\lambda^2(t)},\quad
		Z(t)=\frac{2\beta\lambda(t)-b^2(t)}{\lambda^2(t)}.
	\end{equation}
	Then by \eqref{lambda E0}-\eqref{coarse blow-up bounds}, we have
	\begin{equation*}
		cY-C-C\sqrt{Y}-o(1)Y
		\leq \frac{\|yQ\|_{L^2}^2}{8}Z
		\leq CY+C+C\sqrt{Y}+o(1)Y,
	\end{equation*}
	which yields by Young's inequality
	\begin{equation}\label{rough-defect-control}
		cY-C\leq Z\leq C(1+Y).
	\end{equation}
	Now we claim the following estimates.
	
	\begin{lemma}\label{lem:single-profile-energy-morawetz}
		Let
		\begin{equation*}
			\mathcal K_1(t)=\frac{\HHH+b\JJJ}{\lambda},\quad
			\KKK(t)=\frac{\HHH+b\JJJ}{\lambda^2}.
		\end{equation*}
		For $A$ large enough and $t$ close enough to $0^-$, we have
		\begin{equation}\label{K1 bounds}
			|\mathcal K_1|\leq CY_1,\quad
			\mathcal K_1\geq cY_1-C\lambda^3,
		\end{equation}
		and
		\begin{equation}\label{K1 inequality}
			\lambda^3(\mathcal K_1)_t
			\geq cb r^2-Cb\|\partial_y\sigma_b\|_{L^2(|y|>A)}^2-C_1b\lambda^2,
		\end{equation}
		where $c,C$ are independent of $A$. Moreover, if $Y$ is bounded, we have 
		\begin{equation}\label{K bounds}
			|\KKK|\leq CY,\quad \KKK\geq cY-C\lambda^4,
		\end{equation}
		and
		\begin{equation}\label{K-upper-gronwall}
			\KKK_t\geq c\frac{b}{\lambda^4}\|\sigma_b\|_{L^2}^2
			-C\left(\lambda+\lambda^{-\frac12}\sqrt Y+\lambda^{-1}Y\right).
		\end{equation}
	\end{lemma}
	\begin{proof}
		We first prove \eqref{K1 bounds}. By \eqref{H:def}, \eqref{J:def}, \eqref{coercivity of L}, and $r=\|\sigma_b\|_{H^1}$, direct computation yields
		\begin{equation*}
			|\HHH|\lesssim r^2,\quad
			\HHH\geq cr^2-C\lambda^4,\quad
			|\JJJ|\lesssim Ar^2.
		\end{equation*}
		Since $b\to0$, for fixed $A$ and $t$ close enough to $0^-$, we obtain
		\begin{equation*}
			|\mathcal K_1|\leq C\frac{r^2}{\lambda}=CY_1,\quad
			\mathcal K_1\geq\frac{cr^2-C\lambda^4}{\lambda}=cY_1-C\lambda^3.
		\end{equation*}
		To prove \eqref{K1 inequality}, we divide the time derivative of $\HHH$ into two parts:
		\begin{equation}\label{eq:dsH}
			\frac{d}{ds}\HHH= D_s \HHH +\dual{D_{\sigma_b} \HHH}{(\sigma_b)_s}.
		\end{equation}
		where $D_s$ (respectively, $D_{\sigma_b}$) denotes differentiation of the functional with respect to $s$ (respectively, $\sigma_b$). And for the first term, we have
		\begin{equation*}
			|D_s\HHH| \lesssim\lambda r^2.
		\end{equation*}
		For the second term, by \eqref{eq:epsilon}, we compute:
		\begin{align*}
			\dual{D_{\sigma_b}\HHH}{(\sigma_b)_s}
			=&\dual{D_{\sigma_b}\HHH}{i\Mod_{\mathrm{op}}P_b}
			+\frac{\lambda_s}{\lambda}\dual{D_{\sigma_b}\HHH}{\Lambda\sigma_b}\\
			&+(1-\gamma_s)\dual{D_{\sigma_b}\HHH}{i\sigma_b}
			+\dual{D_{\sigma_b}\HHH}{i\Psi_K e^{-i\frac{b|y|^2}{4}}}.
		\end{align*}
		where
		\begin{equation*}
			\Mod_{\mathrm{op}}P_b=-i\left(\frac{\lambda_s}{\lambda}+b\right)\Lambda P_b
			+(b_s+b^2-\theta)\frac{|y|^2}{4}P_b+(1-\gamma_s)P_b.
		\end{equation*}
		Then by \eqref{eq:orth struct} and $|P_b-Q|\lesssim Q^{\frac{1}{2}}(|b|+\lambda)$, we obtain
		\begin{align*}
			&\dual{D_{\sigma_b}\HHH}{\Lambda P_b}
			=-2\text{Re}(\sigma_b,\overline{P_b})+O\left(\lambda^{\frac12}r+r^2\right),\\
			&\left|\dual{D_{\sigma_b}\HHH}{iP_b}\right|
			+\left|\dual{D_{\sigma_b}\HHH}{i\frac{|y|^2}{4}P_b}\right|
			\lesssim\lambda^{\frac12}r+r^2,
		\end{align*}
		Combining the estimates above with \eqref{sigmab Pb} and \eqref{coarse blow-up bounds} yields
		\begin{equation*}
			\left|\dual{D_{\sigma_b}\HHH}{i\Mod_{\mathrm{op}}P_b}\right|
			\lesssim\lambda^{\frac32}r+\lambda r^2+\lambda^3.
		\end{equation*}
		Similarly, by \eqref{est:error} and \eqref{coarse blow-up bounds}, we have
		\begin{align*}
			&\frac{\lambda_s}{\lambda}\dual{D_{\sigma_b}\HHH}{\Lambda\sigma_b}
			=\frac{\lambda_s}{\lambda}\left(\|\partial_y\sigma_b\|_{L^2}^2
			-\dual{f(P_b+\sigma_b)-f(P_b)}{\Lambda\sigma_b}
			\right)+O(\lambda^{\frac32}r^2),\\
			&\left|(1-\gamma_s)\dual{D_{\sigma_b}\HHH}{i\sigma_b}\right| \lesssim |\Mod|r^2\lesssim\lambda r^2,
		\end{align*}
		and
		\begin{equation*}
			\left|\dual{D_{\sigma_b}\HHH}{i\Psi_K e^{-i\frac{b|y|^2}{4}}}\right|\lesssim r\left(\lambda|\Mod|+(b^2+\lambda)^{K+2}\right)
			\lesssim \lambda^2r .
		\end{equation*}
		Therefore, combining the estimates above yields
		\begin{equation}\label{ds H coarse}
			\frac{d}{ds}\HHH
			=\frac{\lambda_s}{\lambda}
			\left(\|\partial_y\sigma_b\|_{L^2}^2
			-\dual{f(P_b+\sigma_b)-f(P_b)}{\Lambda\sigma_b}\right)
			+O\left(\lambda r^2+\lambda^{\frac32}r+\lambda^3\right).
		\end{equation}
		Next, for the time derivative of $\JJJ$, by \eqref{eq:epsilon} and \eqref{coarse blow-up bounds} (see Lemma 5.6 and the proof of (5.3) in \cite{LeMR}), we obtain
		\begin{align*}
			\frac{d}{ds}\JJJ
			=&\int_{\R}\partial_y^2\phi_A|\partial_y\sigma_b|^2\,dy
			-\frac14\int_{\R}\partial_y^4\phi_A|\sigma_b|^2\,dy\\\nonumber
			&-\dual{f(P_b+\sigma_b)-f(P_b)}
			{\frac12\partial_y^2\phi_A\sigma_b+\partial_y\phi_A\partial_y\sigma_b}
			+O\left(\lambda^{\frac12}r^2+\lambda r\right).
		\end{align*}
		which, together with \eqref{ds H coarse}, yields
		\begin{align}\label{common Morawetz derivative}
			\frac{d}{ds}\HHH+b\frac{d}{ds}\JJJ
			=&-b\|\partial_y\sigma_b\|_{L^2}^2
			+b\int_{\R}\partial_y^2\phi_A|\partial_y\sigma_b|^2\,dy\\\nonumber
			&+O\left(\frac{b}{A^2}\|\sigma_b\|_{L^2}^2\right)
			+O\left(\lambda r^2+\lambda^{\frac32}r+\lambda^3\right).
		\end{align}
		Therefore, by direct computation, we have
		\begin{align*}
			\lambda^3(\mathcal K_1)_t
			&=\frac{d}{ds}\HHH+b\frac{d}{ds}\JJJ+b_s\JJJ
			-\frac{\lambda_s}{\lambda}(\HHH+b\JJJ)\\
			&=b\HHH+\frac{d}{ds}\HHH+b\frac{d}{ds}\JJJ
			+O(\lambda r^2)\\
			&\geq cb r^2-Cb\|\partial_y\sigma_b\|_{L^2(|y|>A)}^2
			-\frac{Cb}{A^2}r^2-C_1\left(\lambda r^2+\lambda^{\frac32}r+\lambda^3\right)\\
			&\geq c'br^2-Cb\|\partial_y\sigma_b\|_{L^2(|y|>A)}^2
			-C_1b\lambda^2,
		\end{align*}
		where in the last inequality we use Young's inequality, choose $A$ large enough, and then take $t$ close enough to $0^-$.
		
		Finally, we estimate $\KKK$ under the assumption that $Y$ is bounded. Hence by \eqref{profile mass coefficient identities}, \eqref{eq:mod_control}, and \eqref{rough-defect-control}, we have
		\begin{equation}\label{improved modulation and mass estimates}
			|Z|\lesssim 1,\quad \|P_b\|_{L^2}^2-\|Q\|_{L^2}^2=O(\lambda^3),\quad\text{and}\quad
			|\Mod|\lesssim \lambda^2 .
		\end{equation}
		Then by the mass conservation law and \eqref{eq:orth struct}, we obtain
		\begin{equation*}
			|(\sigma_1,Q)|+|(\sigma_1,|y|^2Q)|+|(\sigma_2,\rho)|
			\lesssim\lambda^{\frac12}\|\sigma_b\|_{L^2}+\lambda^3.
		\end{equation*}
		Combining this estimate with \eqref{specprop} yields
		\begin{equation*}
			|\HHH+b\JJJ|\lesssim r^2,\quad
			\HHH+b\JJJ\geq cr^2-C\lambda^6,
		\end{equation*}
		which implies \eqref{K bounds}. 
		
		To prove \eqref{K-upper-gronwall}, arguing as above with the improved estimates in \eqref{improved modulation and mass estimates}, we observe that the last error term in \eqref{common Morawetz derivative} is bounded by $C\left(\lambda r^2+\lambda^{\frac52}r+\lambda^5\right)$. Then by direct computation and Lemma \ref{lem:localized-coercivity}, we obtain
		\begin{align*}
			\lambda^4\KKK_t
			=&\frac{d}{ds}\HHH+b\frac{d}{ds}\JJJ+b_s\JJJ
			-2\frac{\lambda_s}{\lambda}(\HHH+b\JJJ)\\
			=&2b\HHH+\frac{d}{ds}\HHH+b\frac{d}{ds}\JJJ
			+O(\lambda r^2)\\
			=&b\int_{\R}\left(\partial_y^2\phi_A|\partial_y\sigma_b|^2
			+|\sigma_b|^2-Q^4(5\sigma_1^2+\sigma_2^2)\right)\,dy\\
			&+O\left(\frac{b}{A^2}\|\sigma_b\|_{L^2}^2\right)
			+O\left(\lambda r^2+\lambda^{\frac52}r+\lambda^5\right)\\
			\geq& cb\|\sigma_b\|_{L^2}^2
			-C\left(\lambda r^2+\lambda^{\frac52}r+\lambda^5\right),
		\end{align*}
		Therefore, dividing by $\lambda^4$ and using $r=\lambda\sqrt Y$ yield
		\eqref{K-upper-gronwall}.
	\end{proof}
	%
	%
	%
	%
	\subsection{Improved estimates for the remainder}
	We now combine the frequency and energy-Morawetz estimates to derive refined estimates for $\sigma_b$. We first improve the a priori bound for $\sigma_b$. This allows us to determine the leading terms of $\lambda$ and $b$. 
	\begin{lemma}\label{lem:terminal-defect-control}
		For $t$ close enough to $0^-$, we have
		\begin{equation}\label{improved estim lambda2}
			\|\sigma_b(t)\|_{H^1}^2\lesssim\lambda^2(t).
		\end{equation}
	\end{lemma}
	
	\begin{proof}
		Based on Lemma \ref{lem:remainder frequency estimates} and Lemma \ref{lem:single-profile-energy-morawetz}, for $\delta>0$, we choose $A$ large enough such that \eqref{relative exterior gradient} and \eqref{K1 inequality} hold. Then by the definitions of $r_*$ in \eqref{def of r*} and $Y_1$ in \eqref{def of Y}, we have
		\begin{equation*}
			r_*^2(t)\lesssim\lambda(t)
			\sup_{2t\leq q\leq t/2}Y_1(q),\quad
			\frac{b}{\lambda^2}\sim|t|^{-1},\quad
			\text{and}\quad\frac{b}{\lambda}\sim|t|^{-\frac13}.
		\end{equation*}
		Then by \eqref{relative exterior gradient}, we obtain
		\begin{equation*}
			\frac{b}{\lambda^3}\|\partial_y\sigma_b\|_{L^2(|y|>A)}^2
			\leq C\delta^2\frac{b}{\lambda^3}r_*^2+C_1\frac{b}{\lambda}
			\leq C\delta^2|t|^{-1}\sup_{2t\leq q\leq t/2}Y_1(q)
			+C_1|t|^{-\frac13}.
		\end{equation*}
		Therefore, injecting this estimate into \eqref{K1 inequality} yields
		\begin{equation}\label{K1 differential inequality}
			(\mathcal K_1)_t
			\geq a(t)\mathcal K_1
			-C\delta^2|t|^{-1}
			\sup_{2t\leq q\leq t/2}Y_1(q)
			-C_1|t|^{-\frac13},\quad a(t)\sim|t|^{-1},
		\end{equation}
		where $a(t)$ and $C$ are independent of $\delta$. To integrate \eqref{K1 differential inequality}, we let
		\begin{equation*}
			\mu_t(\tau)=\exp\left(-\int_t^\tau a(q)\,dq\right)
			\leq\left(\frac{|\tau|}{|t|}\right)^c,
			\quad t\leq\tau<0.
		\end{equation*}
		Since $|\mathcal K_1|\lesssim Y_1\lesssim1$, we observe that $\mu_t(\tau)\mathcal K_1(\tau)\to0$ as $\tau\to0^-$. Then by \eqref{K1 bounds}, multiplying \eqref{K1 differential inequality} by $\mu_t$ and integrating from $t$ to $0$ yield
		\begin{equation}\label{Y1 integral bound}
			Y_1(t)
			\leq C_1|t|^{\frac23}
			+C\delta^2\int_t^0
			\left(\frac{|\tau|}{|t|}\right)^c
			\sup_{2\tau\leq q\leq\tau/2}
			Y_1(q)\frac{d\tau}{|\tau|}.
		\end{equation}
		To control $Y_1$, for $t_0<0$ close enough to $0^-$ and $\eta>0$, we define
		\begin{equation*}
			Y_{1,\eta}
			=\sup_{t_0\leq q<0}
			\frac{Y_1(q)}{(|q|+\eta)^{\frac23}}<\infty.
		\end{equation*}
		Then  by \eqref{Y1 integral bound}, for $t_0/2\leq t<0$, we obtain
		\begin{align*}
			Y_1(t)
			&\leq C_1|t|^{\frac23}
			+C\delta^2Y_{1,\eta}
			\int_t^0
			\left(\frac{|\tau|}{|t|}\right)^c
			(2|\tau|+\eta)^{\frac23}
			\frac{d\tau}{|\tau|}\\
			&\leq
			(C_1+C\delta^2Y_{1,\eta})(|t|+\eta)^{\frac23}.
		\end{align*}
		And for $t_0\leq t\leq t_0/2$, we have
		\begin{equation*}
			\frac{Y_1(t)}{(|t|+\eta)^{\frac23}}
			\lesssim|t_0|^{-\frac23}.
		\end{equation*}
		Therefore, taking the supremum yields
		\begin{equation*}
			Y_{1,\eta}\leq C_1+C\delta^2Y_{1,\eta},
		\end{equation*}
		uniformly in $\eta$. Then choosing $\delta$ small enough and letting $\eta\to0$ yield
		\begin{equation*}
			Y_1(t)\lesssim|t|^{\frac23}\sim\lambda(t),
		\end{equation*}
		which implies
		\begin{equation*}
			\|\sigma_b(t)\|_{H^1}^2=\lambda(t)Y_1(t)\lesssim\lambda^2(t).
		\end{equation*}
	\end{proof}
	
	We now refine the estimates for $\lambda$ and $b$ in \eqref{coarse terminal bounds} and determine the behavior of $\gamma$.
	
	\begin{lemma}\label{lem:terminal-scale-law}
		For $t$ close enough to $0^-$, we have
		\begin{equation}\label{arbitrary scale law}
			\lambda(t)=C_\lambda|t|^{\frac23}+O(|t|^{\frac43}),\quad b(t)=C_b|t|^{\frac13}+O(|t|),
		\end{equation}
		where $C_\lambda=(9\beta/2)^{\frac13}$ and $C_b=(6\beta^2)^{\frac13}$ are the constants in \eqref{lambda b}. Moreover, there exists $\gamma_0\in\R$ such that
		\begin{equation}\label{phase asymptotics}
			\gamma(t)=\frac{3}{C_\lambda^2|t|^{\frac13}}
			+\gamma_0+O(|t|^{\frac13}).
		\end{equation}
	\end{lemma}
	
	\begin{proof}
		By \eqref{improved modulation and mass estimates} and \eqref{improved estim lambda2}, we have
		\begin{equation*}
			b=\sqrt{2\beta}\lambda^{\frac12}+O(\lambda^{\frac32}),\quad
			\lambda_t=-\frac{b}{\lambda}+O(\lambda),
		\end{equation*}
		which yields
		\begin{equation*}
			\left(\lambda^{\frac32}\right)_t
			=-\frac32\sqrt{2\beta}+O(\lambda).
		\end{equation*}
		By direct computation, we obtain
		\begin{equation*}
			\lambda^{\frac32}(t)
			=\frac32\sqrt{2\beta}|t|+O(|t|^{\frac53}).
		\end{equation*}
		Then combining this with the estimate for $b$ above yields
		\eqref{arbitrary scale law}. Moreover, by
		\eqref{improved modulation and mass estimates} and
		\eqref{arbitrary scale law}, we have
		\begin{equation*}
			\gamma_t=\frac{\gamma_s}{\lambda^2}
			=\frac{1}{\lambda^2}+O(1)
			=\frac{1}{C_\lambda^2|t|^{\frac43}}
			+O(|t|^{-\frac23}),
		\end{equation*}
		which, by integration, yields \eqref{phase asymptotics}.
	\end{proof}
	
	To further improve the estimate for $\sigma_b$ in \eqref{improved estim lambda2}, we combine the high-frequency estimate \eqref{remainder high frequency} in Lemma \ref{lem:remainder frequency estimates} with the energy-Morawetz estimate \eqref{K-upper-gronwall} in Lemma \ref{lem:single-profile-energy-morawetz}. We first claim the following convergence result.
	
	\begin{lemma}\label{lem:terminal-sequence}
		There exists a sequence $t_n\to0^-$ such that $Y(t_n)\to0$.
	\end{lemma}
	
	\begin{proof}
		By the definition of $Y$ in \eqref{def of Y}, \eqref{K bounds}, and \eqref{improved estim lambda2}, we observe that $Y$ and $\KKK$ are bounded for $t$ close enough to $0^-$. Therefore, we can rewrite \eqref{K-upper-gronwall}:
		\begin{equation*}
			\KKK_t\geq
			\frac{c}{|t|}
			\frac{\|\sigma_b(t)\|_{L^2}^2}{\lambda^2(t)}
			-C|t|^{-\frac23}.
		\end{equation*}
		Then integrating from a fixed $t_*<0$ to $T<0$ and letting $T\to0^-$ yield
		\begin{equation*}
			\int_{t_*}^0
			\frac{\|\sigma_b(t)\|_{L^2}^2}{\lambda^2(t)}
			\frac{dt}{|t|}<\infty.
		\end{equation*}
		Since $\int_{t_*}^0\frac{dt}{|t|}=\infty$, there exists a sequence $t_n\to0^-$ such that
		\begin{equation*}
			\frac{\|\sigma_b(t_n)\|_{L^2}}{\lambda(t_n)}\to0.
		\end{equation*}
		It remains to prove that $\|\partial_y\sigma_b(t_n)\|_{L^2}/\lambda(t_n)=\|\partial_x\tilde u(t_n)\|_{L^2}\to0$. As in Section 3.3, we consider the low and high frequencies of $\tilde u$. For the low frequencies, fixing $B\geq1$, we obtain by Bernstein's inequality
		\begin{equation*}
			\|\partial_xP_{\leq B/\lambda(t_n)}\tilde u(t_n)\|_{L^2}
			\lesssim B
			\frac{\|\sigma_b(t_n)\|_{L^2}}{\lambda(t_n)}
			\to0.
		\end{equation*}
		And for the high frequencies, by \eqref{remainder high frequency} and $r_*(t)\lesssim\lambda(t)$, we obtain
		\begin{equation*}
			\limsup_{n\to\infty}
			\|\partial_xP_{>B/\lambda(t_n)}\tilde u(t_n)\|_{L^2}
			\lesssim B^{-\frac12}.
		\end{equation*}
		Therefore, combining the estimates above and letting $B\to\infty$ yield $\|\partial_x\tilde u(t_n)\|_{L^2}\to0$, which implies
		\begin{equation*}
			Y(t_n)
			=\frac{\|\sigma_b(t_n)\|_{L^2}^2}{\lambda^2(t_n)}
			+\frac{\|\partial_y\sigma_b(t_n)\|_{L^2}^2}{\lambda^2(t_n)}
			\to0.
		\end{equation*}
	\end{proof}
	
	Based on the convergence above, we now derive a refined estimate for $\sigma_b$. This estimate provides the required smallness of the remainder for the comparison of $u$ and $u_c$ in the next section.
	
	\begin{proposition}\label{lem:refined estimate of sigmab}
		For $t$ close enough to $0^-$, we have
		\begin{equation}\label{refined estimate of sigmab}
			\|\sigma_b(t)\|_{H^1}^2\lesssim\lambda^4(t).
		\end{equation}
	\end{proposition}
	
	\begin{proof}
		By \eqref{K bounds} in Lemma \ref{lem:single-profile-energy-morawetz} and Lemma \ref{lem:terminal-sequence}, there exists a sequence $t_n\to0^-$ such that $|\KKK(t_n)|\lesssim Y(t_n)\to0$. Then integrating \eqref{K-upper-gronwall} from $t$ to $t_n$ and letting $n\to\infty$ yield
		\begin{equation}\label{K-integrated-gronwall}
			Y(t)\lesssim\lambda^4(t)
			+\int_t^0
			\left(\lambda+\lambda^{-\frac12}\sqrt Y
			+\lambda^{-1}Y\right)(\tau)\,d\tau.
		\end{equation}
		We let
		\begin{equation*}
			Y_*(t)=\sup_{t\leq\tau<0}Y(\tau).
		\end{equation*} 
		By \eqref{arbitrary scale law}, for $t\leq q<0$, we have
		\begin{align*}
			Y(q)
			&\lesssim |q|^{\frac83}
			+\int_q^0\left(
			|\tau|^{\frac23}
			+|\tau|^{-\frac13}\sqrt{Y_*(t)}
			+|\tau|^{-\frac23}Y_*(t)\right)\,d\tau\\
			&\lesssim |t|^{\frac53}
			+|t|^{\frac23}\sqrt{Y_*(t)}
			+|t|^{\frac13}Y_*(t).
		\end{align*}
		Taking the supremum yields, for $t$ close enough to $0^-$,
		\begin{equation*}
			Y_*(t)\lesssim |t|^{\frac43},
		\end{equation*}
		which implies
		\begin{equation*}
			\|\sigma_b(t)\|_{H^1}^2\lesssim\lambda^2(t)|t|^{\frac43}\lesssim\lambda^4(t).
		\end{equation*}
	\end{proof}
	
	%
	%
	%
	%
	
	\section[Strong convergence]{$H^1$ convergence to zero.}\label{step 1} 
	We now compare $u$ with the reference solution $u_c$ introduced in Section \ref{notation}. By Lemma \ref{lem:terminal-scale-law},
	\eqref{arbitrary scale law} and \eqref{phase asymptotics} also hold for $u_c$. By phase invariance, we choose $u_c$ to have the same phase parameter $\gamma_0$ as $u$. As the first step, we claim that $u-u_c$ strongly converges to $0$ in $H^1(\R)$, which is the key to the proof. Using the decomposition from Section \ref{subsec:exterior-decay}, we write
	\begin{equation}\label{dec of u}
		u(t,x) = \frac{1}{\lambda^{\frac12}(t)} (P_b+\sigma_{b})\left(t,\frac{x}{\lambda(t)}\right)e^{i\gamma(t)}=\widetilde Q(t,x)+\tilde u(t,x),
	\end{equation}
	where by Proposition \ref{lem:refined estimate of sigmab}, we have
	\begin{equation}\label{tilde u}
		\|\tilde{u}\|_{L^2}\lesssim |t|^\frac{4}{3},\quad
		\|\p_x \tilde{u}\|_{L^2}\lesssim |t|^\frac{2}{3}.
	\end{equation}
	
	\begin{proposition}\label{prop1}
		The strong convergence at blow-up time holds:
		\begin{equation}
			u-u_c \rightarrow 0,\quad \text{in}\  H^1(\R).
		\end{equation} 
		More precisely,
		\begin{equation}\label{prop1 inequ}
			\frac{\|u-u_c\|_{L^2}}{|t|^{\frac{2}{3}}}+\|\p_x u-\p_x u_c\|_{L^2}\lesssim |t|^\frac{2}{3}, \quad \text{as}\quad t \to 0^-.
		\end{equation} 
	\end{proposition}
	
	\begin{proof}
		Based on the modulation decomposition in \eqref{modulation dec of u} and \eqref{dec of u}, we have
		\begin{align}\label{u-uc}
			\frac{\|u-u_c\|_{L^2}}{|t|^{\frac{2}{3}}}+\|\p_x u-\p_x u_c\|_{L^2} \lesssim&  \frac{\|\tilde{u}\|_{L^2}}{|t|^{\frac{2}{3}}}+\|\p_x \tilde{u}\|_{L^2}
			+\frac{\|\tilde{u}_c\|_{L^2}}{|t|^{\frac{2}{3}}}+\|\p_x \tilde{u}_c\|_{L^2}\\\nonumber
			&+\frac{\|\tilde{Q}-\tilde{Q}_c\|_{L^2}}{|t|^{\frac{2}{3}}}+\|\p_x \tilde{Q}- \p_x \tilde{Q}_c\|_{L^2}.
		\end{align} 
		By \eqref{estim tilde u} and \eqref{lambda b}, we have
		\begin{align}\label{tilde uc}
			\|\tilde{u}_c\|_{L^2}\lesssim |t|^\frac{8}{3},\quad \|\p_x \tilde{u}_c\|_{L^2}\lesssim |t|^2.
		\end{align}
		Next, for the second line of \eqref{u-uc},  we compare the modulation parameters of $u$ and $u_c$ and then obtain the following estimates.
		\begin{lemma}\label{est:modulation parameters}
			For $\lambda,b,\gamma$ and $\lambda_c,b_c,\gamma_c$, we have
			\begin{equation}\label{modulation inequ}
				\frac{|\lambda-\lambda_c|}{|t|^\frac{1}{3}}+|b-b_c| \lesssim |t|^2,\quad |\gamma-\gamma_c|\lesssim |t|^{\frac{4}{3}},\quad \text{as}\quad t \to 0^-.
			\end{equation}
		\end{lemma}
		\begin{proof}
			We first estimate $\lambda-\lambda_c$ and $b-b_c$. Based on \eqref{arbitrary scale law}, we define
			\begin{align}\nonumber
				&Z_1=\lambda-\lambda_c,\quad Z_2=|t|^\frac{1}{3}\left(b-b_c\right),\\\nonumber
				&\PPP=(\lambda,|t|^\frac{1}{3}b),\quad \PPP_c=(\lambda_c,|t|^\frac{1}{3}b_c)\\\label{PPP}
				&\Delta\PPP=\PPP-\PPP_c= O(|t|^{\frac43}).
			\end{align}
			We rewrite the modulation equations in the original time variable $t$:
			\begin{equation}\label{lambdat bt}
				(\lambda)_t+\frac{b}{\lambda}=\frac{1}{\lambda}\left(\frac{\lambda_s}{\lambda}+b\right).
			\end{equation}
			Direct computation yields
			\begin{equation*}
				\frac{b}{\lambda}-\frac{b_c}{\lambda_c}=
				-\frac{2}{3|t|}Z_1+\frac{1}{C_\lambda|t|}Z_2
				+O\left(\frac{|\Delta\PPP|}{|t|^{\frac{1}{3}}}\right).
			\end{equation*}
			Before injecting the equation above into \eqref{lambdat bt}, we rewrite the modulation estimates. Arguing as in the proof of Lemma \ref{lem:energy_mod} (see also Appendix A in \cite{RaS}) and using \eqref{refined estimate of sigmab}, we obtain
			\begin{equation*}
				\Mod(t)=\mathcal R(\lambda,b^2)+O(\lambda^3),
			\end{equation*}
			where $\mathcal R(\lambda,b^2)=\mathbf c(\|P_b\|_{L^2}^2-\|Q\|_{L^2}^2)$ for some $\mathbf c\in\R^3$. Then by \eqref{profile mass coefficient identities} and \eqref{P of u}, direct computation implies that $\mathcal R$ is a polynomial in $(\lambda,b^2)$ satisfying
			\begin{equation*}
				|\mathcal R(\lambda,b^2)|\lesssim(\lambda+b^2)^2.
			\end{equation*}
			Therefore, using the same estimate for $\Mod_c$ and the fact that $\mathcal R$ vanishes at least at order two at the origin, we obtain
			\begin{equation*}
				|\Mod(t)-\Mod_c(t)|
				\lesssim |t|^{\frac23}|\Delta\PPP|+|t|^2.
			\end{equation*}
			Combining the equations and estimates above yields
			\begin{equation}\label{connection of lambda}
				(Z_1)_t-\frac{2}{3|t|}Z_1+\frac{1}{C_\lambda|t|}Z_2=F_1,\quad |F_1|\lesssim |t|^\frac{4}{3}+\frac{|\Delta\PPP|}{|t|^{\frac{1}{3}}}.
			\end{equation}
			To derive the estimate for $\lambda-\lambda_c$ and $b-b_c$, we seek new relations between  $Z_1$ and $Z_2$. We recall the corresponding estimate for $\widetilde Q$ in \eqref{est:Pblamb energy} and relate $E(\widetilde Q)$  to the conserved quantity $E_0$. By direct computation, we have
			\begin{align*}
				\lambda^2(E_0-E(\widetilde Q))
				&=\frac12\left(\|P_b\|_{L^2}^2-\|Q\|_{L^2}^2\right)
				+O\left(\lambda^{\frac32}\|\sigma_b\|_{H^1}
				+\|\sigma_b\|_{H^1}^2\right)\\
				&=\frac12\left(\|P_b\|_{L^2}^2-\|Q\|_{L^2}^2\right)
				+O(|t|^{\frac73}).
			\end{align*}
			The same identity holds for $u_c$ with energy $E_0$. Then by \eqref{est:Pblamb energy} and \eqref{def:Eblamb},
			subtracting the two identities yields 
			\begin{equation}\label{important inequ}
				\left|(b^2-2\beta\lambda)-(b_c^2-2\beta\lambda_c)\right|
				\lesssim |t|^{\frac{2}{3}}|\Delta\PPP|+|t|^{\frac{7}{3}}.
			\end{equation}
			Since $\beta=C_\lambda C_b/3$ and 
			\begin{equation*}
				b^2-b^{2}_{c}=(b+b_c)(b-b_c)=\left(2C_b+ O(|t|^{\frac{2}{3}})\right){Z_2},
			\end{equation*}
			we obtain
			\begin{equation}\label{CZ1-3Z2}
				|C_\lambda Z_1-3 Z_2|  \lesssim |t|^{\frac{2}{3}}|\Delta\PPP|+|t|^\frac{7}{3}.
			\end{equation}
			Now back to \eqref{connection of lambda}, we can rewrite:
			\begin{equation*}
				(Z_1)_t-\frac{1}{3|t|}Z_1=\tilde{F_1},\quad
				|\tilde{F_1}|\lesssim |t|^{\frac{4}{3}}+\frac{|\Delta\PPP|}{|t|^\frac{1}{3}},\quad \text{and}\quad |t|^\frac{1}{3}Z_1(t) \rightarrow 0,\quad \text{as}\quad t\rightarrow 0^-.
			\end{equation*}
			Therefore, explicit integration yields
			\begin{align*}
				|Z_1(t)|
				&\lesssim |t|^{-\frac13}
				\int_t^0|\tau|^{\frac13}|\tilde{F}_1(\tau)|\,d\tau\\
				&\lesssim |t|^{\frac73}
				+|t|^{-\frac13}\int_t^0|\Delta\PPP(\tau)|\,d\tau.
			\end{align*}
			Combining this with \eqref{CZ1-3Z2}, we have
			\begin{equation*}
				|\Delta\PPP(t)|\lesssim |t|^{\frac73}
				+|t|^{\frac23}|\Delta\PPP(t)|
				+|t|^{-\frac13}\int_t^0|\Delta\PPP(\tau)|\,d\tau,
			\end{equation*}
			which, by iteration, yields
			\begin{equation*}
				|\lambda-\lambda_c|+|t|^{\frac13}|b-b_c|
				\lesssim |t|^{\frac73}.
			\end{equation*}
			Finally, to derive the estimate for $\gamma-\gamma_c$, we have
			\begin{equation}\label{gamma}
				\frac{1}{\lambda^2}-\gamma_t=\frac{1}{\lambda^2}(1-\gamma_s).
			\end{equation}
			Direct computation yields 
			\begin{equation}
				(\Delta{\gamma})_t+\frac{2}{C_\lambda^3|t|^2}\Delta{\lambda}=F_2,
			\end{equation}
			where
			\begin{equation}
				|F_2| \lesssim |t|^\frac{2}{3}+\frac{|\Delta\PPP|}{|t|^{\frac{4}{3}}}.
			\end{equation}
			Then by the estimate for $\Delta{\PPP}$, we have
			\begin{equation}\label{esti gamma}
				|\gamma-\gamma_c| \lesssim |t|^\frac{4}{3},
			\end{equation}
			which completes the proof of the lemma.
		\end{proof}
		Returning to the proof of  Proposition \ref{prop1}, by Lemma \ref{est:modulation parameters}, direct computation yields
		\begin{align}\label{est:Q-Qc}
			&\|\tilde{Q}-\tilde{Q}_c\|_{L^2} \lesssim \frac{|\lambda-\lambda_c|}{|t|^\frac{2}{3}}+|b-b_c|+|\gamma-\gamma_c|\lesssim |t|^\frac{4}{3},\\ \label{est:pQ-pQc}
			&\|\p_x\tilde{Q}-\p_x\tilde{Q}_c\|_{L^2} \lesssim \frac{|\lambda-\lambda_c|}{|t|^\frac{4}{3}}+\frac{|b-b_c|}{|t|^\frac{2}{3}}+\frac{|\gamma-\gamma_c|}{|t|^\frac{2}{3}} \lesssim |t|^\frac{2}{3}.
		\end{align}
		Injecting \eqref{tilde u},\eqref{tilde uc},\eqref{est:Q-Qc}, and \eqref{est:pQ-pQc} into \eqref{u-uc} then implies \eqref{prop1 inequ}.
	\end{proof}
	%
	%
	%
	%
	
	\section[Energy estimates near the reference solution]{Energy estimates for the flow near $u_c$}\label{step 2}
	By \eqref{tildeu} and \eqref{prop1 inequ} in Proposition \ref{prop1}, we obtain a priori estimate:	
	\begin{equation}\label{estu2tilde}
		\|\tilde{\tilde{u}}\|_{L^2}\lesssim\lambda_c^{2},\quad \|\p_x\tilde{\tilde{u}}\|_{L^2}\lesssim\lambda_c.
	\end{equation}
	Hence we let
	\begin{equation}\label{N:def}
		N(t)=\sup_{t<\tau<0}\left(\frac{\|\tilde{\tilde{u}}(\tau)\|_{L^2}^2}{\lambda_c^3(\tau)}+
		\frac{\|\p_x\tilde{\tilde{u}}(\tau)\|_{L^2}^2}{\lambda_c(\tau)}\right).
	\end{equation}
	and
	\begin{equation}\label{Scal:def}
		\textrm{Scal}(t)=(\eps_1,Q)^2+(\eps_2,\Lambda Q)^2+(\eps_1,|y|^2Q)^2+(\eps_2,\rho)^2.
	\end{equation}
	Then by the definition in \eqref{tildetildeu eps}, direct computation yields
	\begin{equation}\label{sobolev:near uc}
		\|\eps\|_{H^1}\lesssim\lambda_c^2,\quad
		\|\utt\|_{L^\infty}\lesssim
		\|\utt\|_{L^2}^{\frac{1}{2}}\|\partial_x\utt\|_{L^2}^{\frac{1}{2}}
		\lesssim\lambda_c^{\frac{3}{2}}.
	\end{equation}
	To prove $\tilde{\tilde{u}}=0$, we will show that $N(t)=0$. We then claim the following energy bound:
	\begin{proposition}\label{the estimate of N}
		For t close enough to $0^-$, we have
		\begin{equation}\label{N:est}
			N(t)\lesssim\sup_{t< \tau < 0}\left(\frac{\textrm{Scal}(\tau)}{\lambda_c^3(\tau)}+\frac{1}{\lambda_c(\tau)}\int_{\tau}^0\frac{\textrm{Scal}(\xi)}{\lambda_c^\frac{7}{2}(\xi)}d\xi\right).
		\end{equation}
	\end{proposition}
	
	Before the proof of Proposition \ref{the estimate of N}, we first claim the following generalized energy estimate:
	\begin{lemma}\label{Iest}
		Let
		\begin{equation}
			\III(\utt)=\III_1(\utt)+\III_2(\utt),\quad
			\III_1(\utt)=\lambda_c^{-2}\HHH(\eps;v_c),\quad
			\III_2(\utt)=b_c\lambda_c^{-2}\JJJ(\eps).
		\end{equation}
		where $\HHH$ and $\JJJ$ are defined in \eqref{H:def} and \eqref{J:def}, respectively. Then the following holds:
		\begin{align}\label{Iest:final}
			\frac{d\III}{dt}=&-\frac{2}{\lambda_c^2}\text{Im}\int_{\R}|u_c|^2u_c^2\overline{\utt^2}\,dx
			-\text{Re}\int_{\R}\partial_tu_c\overline{\left(u_c^3\overline{\utt^2}+3|u_c|^2\overline{u_c}
				\utt^2+6|u_c|^2u_c|\utt|^2\right)}\,dx\\\nonumber
			&+b_c\int_{\R} \left[\frac{|\utt|^2}{\lambda_c^4}+ A^2\partial_x^2\phi\left(\frac{x}{A\lambda_c}\right)|\partial_x\utt|^2
			-\frac{A^2}{4}\partial_x^4\phi\left(\frac{x}{A\lambda_c}\right)|\utt|^2\right]dx\\\nonumber
			&+b_c\text{Re}\int_{\R}A^2\partial_x\phi\left(\frac{x}{A\lambda_c}\right)\left(u_c^3\overline{\utt^2}+3|u_c|^2\overline{u_c}
			\utt^2+6|u_c|^2u_c|\utt|^2\right)\partial_x\overline{u_c}\,dx\\\nonumber
			&+O\left(\frac{\|\utt\|_{L^2}^2}{\lambda_c^3}+\frac{\|\p_x\utt\|_{L^2}^2}{\lambda_c}\right).
		\end{align}
	\end{lemma}
	\begin{proof}
		\textbf{Step 1.} Algebraic derivation of the energy part.
		
		By direct computation, we have
		\begin{align}\label{I1est:initial}
			\frac{d\III_1}{dt}
			=&-\frac{(\lambda_c)_t}{\lambda_c^3}\int_{\R} | \tilde{\tilde{u}}|^2 \,dx\\\nonumber
			&-\text{Re} \left(\partial_t \tilde{\tilde{u}},\overline{\partial_x^2\tilde{\tilde{u}}-\frac{\tilde{\tilde{u}}}{\lambda_c^2}+\left(f(u_c+\tilde{\tilde{u}})-f(u_c)\right)+
				\left(g(u_c+\tilde{\tilde{u}})-g(u_c)\right)}\right)\\\nonumber
			&-\text{Re}\left(  \partial_tu_c,\overline{\left(f(u_c+\tilde{\tilde{u}})-f(u_c)-df(u_c)\tilde{\tilde{u}}\right)+\left(g(u_c+\tilde{\tilde{u}})-g(u_c)-dg(u_c)\tilde{\tilde{u}}\right)}  \right).
		\end{align}
		First, concerning the first term, by \eqref{est:modul} and $ds/dt=1/\lambda_c^2$, we obtain
		\begin{equation}\label{I1est:term2}
			-\frac{(\lambda_c)_t}{\lambda_c^3}\int_{\R} |\tilde{\tilde{u}}|^2\,dx=\frac{b_c}{\lambda_c^4}\int_{\R} |\tilde{\tilde{u}}|^2\,dx
			-\frac{\lambda_c(\lambda_c)_t+b_c}{\lambda_c^4}\int_{\R} |\tilde{\tilde{u}}|^2\,dx=\frac{b_c}{\lambda_c^4}\int_{\R} |\tilde{\tilde{u}}|^2\,dx+O\left(b_c\|\tilde{\tilde{u}}\|_{L^2}^2\right).
		\end{equation}
		Then for the second line of \eqref{I1est:initial}, since $\tilde{\tilde{u}}$ satisfies \eqref{equ2tilde}, we have
		\begin{align*}
			&-\text{Re} \left(\partial_t \tilde{\tilde{u}},\overline{\partial_x^2\tilde{\tilde{u}}-\frac{\tilde{\tilde{u}}}{\lambda_c^2}+\left(f(u_c+\tilde{\tilde{u}})-f(u_c)\right)+
				\left(g(u_c+\tilde{\tilde{u}})-g(u_c)\right)}\right)\\
			= &-\text{Im}\left( \partial_x^2\tilde{\tilde{u}}+\left(f(u_c+\tilde{\tilde{u}})-f(u_c)\right)+
			\left(g(u_c+\tilde{\tilde{u}})-g(u_c)\right), \overline{\frac{\tilde{\tilde{u}}}{\lambda_c^2}} \right)\\
			=&-\frac{1}{\lambda_c^2}\text{Im}\left( f(u_c+\tilde{\tilde{u}})-f(u_c)+g(u_c+\tilde{\tilde{u}})-g(u_c) ,\overline{\tilde{\tilde{u}}}    \right)\\
			= &\,\frac{1}{\lambda_c^2}\text{Im}\left(\tilde{\tilde{u}},\overline{f(u_c+\tilde{\tilde{u}})-f(u_c)-df(u_c)\tilde{\tilde{u}}}\right)
			-\frac{2}{\lambda_c^2}\text{Im}\int_{\R} |u_c|^2u_c^2\,\overline{\tilde{\tilde{u}}^2}\,dx\\
			&+\frac{1}{\lambda_c^2}\text{Im}\left(\tilde{\tilde{u}},\overline{g(u_c+\tilde{\tilde{u}})-g(u_c)}\right).
		\end{align*}
		By \eqref{estu2tilde} and \eqref{sobolev:near uc}, we compute:
		\begin{align*}
			&\left|\frac{1}{\lambda_c^2}\text{Im}\left(\tilde{\tilde{u}},\overline{f(u_c+\tilde{\tilde{u}})-f(u_c)-df(u_c)\tilde{\tilde{u}}}\right)\right|\\
			\lesssim&\, \frac{1}{\lambda_c^2}\int_{\R}\left( |\tilde{\tilde{u}}|^3|u_c|^3+|\tilde{\tilde{u}}|^4|u_c|^2+|\tilde{\tilde{u}}|^5|u_c|+|\tilde{\tilde{u}}|^6\right)\,dx
			\lesssim \frac{\|\tilde{\tilde{u}}\|_{L^2}^2 }{\lambda_{c}^2}.
		\end{align*}
		and
		\begin{equation*}
			\left|\frac{1}{\lambda_c^2}\text{Im}\left(\tilde{\tilde{u}},\overline{g(u_c+\tilde{\tilde{u}})-g(u_c)}\right)\right|\\
			\lesssim\, \frac{1}{\lambda_c^2}\int_{\R}\left( |\tilde{\tilde{u}}|^2|u_c|^2+|\tilde{\tilde{u}}|^3|u_c|+|\tilde{\tilde{u}}|^4\right)\,dx
			\lesssim \frac{\|\tilde{\tilde{u}}\|_{L^2}^2 }{\lambda_{c}^3}.
		\end{equation*}
		Therefore, we have
		\begin{align}\label{I1est:term1}
			&-\text{Re} \left(\partial_t \tilde{\tilde{u}},\overline{\partial_x^2\tilde{\tilde{u}}-\frac{\tilde{\tilde{u}}}{\lambda_c^2}+\left(f(u_c+\tilde{\tilde{u}})-f(u_c)\right)+
				\left(g(u_c+\tilde{\tilde{u}})-g(u_c)\right)}\right)\\\nonumber
			=&-\frac{2}{\lambda_c^2}\text{Im}\int_{\R}|u_c|^2u_c^2\,\overline{\tilde{\tilde{u}}^2}\,dx+O\left(\frac{\|\tilde{\tilde{u}}\|_{L^2}^2 }{\lambda_{c}^3}\right).
		\end{align}
		Finally, by \eqref{focusing dNLS} and \eqref{sobolev:near uc}, we estimate the last line of \eqref{I1est:initial}:
		\begin{align}\label{I1est:term3}
			&-\text{Re}\left(  \partial_tu_c,\overline{\left(f(u_c+\tilde{\tilde{u}})-f(u_c)-df(u_c)\tilde{\tilde{u}}\right)+\left(g(u_c+\tilde{\tilde{u}})-g(u_c)-dg(u_c)\tilde{\tilde{u}}\right)}  \right)\\\nonumber
			=&-\text{Re}\int_{\R}\partial_tu_c\overline{\left(u_c^3\overline{\tilde{\tilde{u}}^2}+3|u_c|^2\overline{u_c}
				\tilde{\tilde{u}}^2+6|u_c|^2u_c|\tilde{\tilde{u}}|^2\right)}\,dx
			+O\left( \frac{\|\tilde{\tilde{u}}\|_{L^2}^2 }{\lambda_{c}^3}+\frac{\|\p_x\tilde{\tilde{u}}\|^2_{L^2}}{\lambda_{c}} \right).
		\end{align}
		Injecting \eqref{I1est:term2}, \eqref{I1est:term1}, \eqref{I1est:term3} into \eqref{I1est:initial} yields
		\begin{align}\label{I1est:final}
			\frac{d\III_1}{dt}=&\frac{b_c}{\lambda_c^4}\int_{\R}|\tilde{\tilde{u}}|^2\,dx-\frac{2}{\lambda_c^2}\text{Im}\int_{\R}|u_c|^2u_c^2\overline{\tilde{\tilde{u}}^2}\,dx\\\nonumber
			&-\text{Re}\int_{\R}\partial_tu_c\overline{\left(u_c^3\overline{\tilde{\tilde{u}}^2}+3|u_c|^2\overline{u_c}
				\tilde{\tilde{u}}^2+6|u_c|^2u_c|\tilde{\tilde{u}}|^2\right)}\,dx
			+O\left( \frac{\|\tilde{\tilde{u}}\|_{L^2}^2 }{\lambda_{c}^3}+\frac{\|\p_x\tilde{\tilde{u}}\|^2_{L^2}}{\lambda_{c}} \right).
		\end{align}
		
		\textbf{Step 2.} Algebraic derivation of the localized Morawetz part.
		
		Let
		\begin{equation*}
			\partial_x\tilde{\phi}(t,x):=b_cA^2\partial_x\phi\left(\frac{x}{A\lambda_c}\right).
		\end{equation*}
		Direct computation yields 
		\begin{equation}\label{I2est:initial}
			\frac{d\III_2}{dt}=\frac{1}{2}\text{Im}\int_{\R}\partial_t\partial_x\tilde{\phi}\cdot\partial_x\tilde{\tilde{u}}\,\overline{\tilde{\tilde{u}}}\,dx
			+\text{Re}\int_{\R} i\partial_t\tilde{\tilde{u}}\overline{\left(\frac{1}{2}\partial_x^2\tilde{\phi}\,\tilde{\tilde{u}}+\partial_x\tilde{\phi}\cdot\partial_x\tilde{\tilde{u}}\right)}\,dx.
		\end{equation}
		We first estimate the first term in \eqref{I2est:initial}:
		\begin{equation}\label{I2est:term1final}
			\left|\text{Im}\int_{\R}\partial_t\partial_x\tilde{\phi}\cdot\partial_x\tilde{\tilde{u}}\,\overline{\tilde{\tilde{u}}}\,dx \right|\lesssim\frac{1}{\lambda_c^2}\|\tilde{\tilde{u}}\|_{L^2}
			\|\partial_x\tilde{\tilde{u}}\|_{L^2}\lesssim O\left(\frac{\|\tilde{\tilde{u}}\|_{L^2}^2}{\lambda_c^3}+\frac{\|\partial_x\tilde{\tilde{u}}\|^2_{L^2}}
			{\lambda_c}
			\right),
		\end{equation}
		where, by the definition of $\phi$ in \eqref{phi}, we use the following estimate:
		\begin{equation*}
			|\partial_t\partial_x\tilde{\phi}|\leq \left|\partial_t b_cA^2\partial_x\phi\left(\frac{x}{A\lambda_c}\right)\right|+\left|b_cA^2\partial_t\partial_x\phi\left(\frac{x}{A\lambda_c}\right)\right| \lesssim \frac{1}{\lambda_c^2}.
		\end{equation*}
		Then for the second term in \eqref{I2est:initial}, by integration by parts, we compute from \eqref{equ2tilde}:
		\begin{align}\label{I2est:term2}
			&\text{Re}\int_{\R} i\partial_t\tilde{\tilde{u}}\overline{\left(\frac{1}{2}\partial_x^2\tilde{\phi}\,\tilde{\tilde{u}}+\partial_x\tilde{\phi}\cdot\partial_x\tilde{\tilde{u}}\right)}\,dx\\\nonumber
			=\ &b_c\int_{\R} A^2\partial_x^2\phi\left(\frac{x}{A\lambda_c}\right)|\partial_x\tilde{\tilde{u}}|^2\,dx
			-\frac{b_c}{4}\int_{\R}A^2\partial_x^4\phi\left(\frac{x}{A\lambda_c}\right)|\tilde{\tilde{u}}|^2\,dx\\\nonumber
			&-\frac{b_c}{2}\text{Re}\int_{\R} A^2\partial_x^2\phi\left(\frac{x}{A\lambda_c}\right)\left(|u|^4u-|u_c|^4u_c\right)\overline{\tilde{\tilde{u}}}\,dx\\\nonumber
			&-b_c\text{Re}\int_{\R} A^2\partial_x\phi\left(\frac{x}{A\lambda_c}\right)\left(|u|^4u-|u_c|^4u_c\right)\partial_x\overline{\tilde{\tilde{u}}}\,dx\\\nonumber
			&-\frac{b_c}{2}\text{Re}\int_{\R}  A^2\partial_x^2\phi\left(\frac{x}{A\lambda_c}\right)\left(|u|^2u-|u_c|^2u_c\right)\overline{\tilde{\tilde{u}}}\,dx\\\nonumber
			&-b_c\text{Re}\int_{\R}  A^2\partial_x\phi\left(\frac{x}{A\lambda_c}\right)\left(|u|^2u-|u_c|^2u_c\right)\partial_x\overline{\tilde{\tilde{u}}}\,dx.
		\end{align}
		By the definition of $\phi$ in \eqref{phi}, we estimate the last two lines in \eqref{I2est:term2}:
		
		\begin{align}\label{I2est:term2line3}
			&\left|b_c\text{Re}\int_{\R}
			\left[\frac{A^2}{2}\partial_x^2\phi\left(\frac{x}{A\lambda_c}\right)
			\overline{\tilde{\tilde{u}}}
			+A^2\partial_x\phi\left(\frac{x}{A\lambda_c}\right)
			\partial_x\overline{\tilde{\tilde{u}}}\right]
			\left(|u|^2u-|u_c|^2u_c\right)\,dx\right|\\\nonumber
			\lesssim&\,\frac{\|\utt\|_{L^2}^2}{\lambda_c^{\frac{5}{2}}}
			+\frac{\|\utt\|_{L^2}\|\partial_x\utt\|_{L^2}}{\lambda_c^{\frac{3}{2}}}.
		\end{align}
		Then for the last two lines in \eqref{I2est:term2}, we expand the nonlinear terms to estimate the cubic and higher-order terms. By integration by parts, we compute the quadratic terms of $\tilde{\tilde{u}}$:
		\begin{align}\label{I2est:term2line45}
			&b_c\text{Re}\int_{\R}\left[\frac{A^2}{2} \partial_x^2\phi\left(\frac{x}{A\lambda_c}\right)\overline{\tilde{\tilde{u}}}+A^2\partial_x\phi\left(\frac{x}{A\lambda_c}\right)\partial_x\overline{\tilde{\tilde{u}}}\right]\left(|u|^4u-|u_c|^4u_c\right)\,dx\\\nonumber
			=&b_c\text{Re}\int_{\R}\left[\frac{A^2}{2} \partial_x^2\phi\left(\frac{x}{A\lambda_c}\right)\overline{\tilde{\tilde{u}}}+A^2\partial_x\phi\left(\frac{x}{A\lambda_c}\right)\partial_x\overline{\tilde{\tilde{u}}}\right]\left(df(u_c)\utt\right)\,dx\\\nonumber
			&+O\left(\frac{\|\utt\|_{L^2}^2}{\lambda_c^{\frac{3}{2}}}+\frac{\|\utt\|_{L^2}\|\partial_x\utt\|_{L^2}}{\lambda_c^{\frac{1}{2}}}\right)\\\nonumber
			= &-b_c\text{Re} \int_{\R} A^2\partial_x\phi\left(\frac{x}{A\lambda_c}\right)\left(u_c^3\overline{\tilde{\tilde{u}}^2}+3|u_c|^2\overline{u_c}
			\tilde{\tilde{u}}^2+6|u_c|^2u_c|\tilde{\tilde{u}}|^2\right)\partial_x\overline{u_c}\,dx\\\nonumber &+O\left(\frac{\|\utt\|_{L^2}^2}{\lambda_c^{\frac{3}{2}}}+\frac{\|\utt\|_{L^2}\|\partial_x\utt\|_{L^2}}{\lambda_c^{\frac{1}{2}}}\right).
		\end{align}
		Injecting \eqref{I2est:term2line3} and \eqref{I2est:term2line45}
		into \eqref{I2est:term2} then yields
		\begin{align}\label{I2est:term2final}
			&\text{Re}\int_{\R} i\partial_t\tilde{\tilde{u}}\overline{\left(\frac{1}{2}\partial_x^2\tilde{\phi}\,\tilde{\tilde{u}}+\partial_x\tilde{\phi}\cdot\partial_x\tilde{\tilde{u}}\right)}\,dx \\\nonumber
			=\ &b_c\int_{\R} A^2\partial_x^2\phi\left(\frac{x}{A\lambda_c}\right)|\partial_x\tilde{\tilde{u}}|^2\,dx
			-\frac{b_c}{4}\int_{\R}A^2\partial_x^4\phi\left(\frac{x}{A\lambda_c}\right)|\tilde{\tilde{u}}|^2\,dx\\\nonumber
			&+b_c\text{Re} \int_{\R} A^2\partial_x\phi\left(\frac{x}{A\lambda_c}\right)\left(u_c^3\overline{\tilde{\tilde{u}}^2}+3|u_c|^2\overline{u_c}
			\tilde{\tilde{u}}^2+6|u_c|^2u_c|\tilde{\tilde{u}}|^2\right)\partial_x\overline{u_c}\,dx\\\nonumber
			&+O\left(\frac{\|\utt\|_{L^2}^2}{\lambda_c^3}+\frac{\|\partial_x\utt\|_{L^2}^2}{\lambda_c}\right).
		\end{align}		
		Combining \eqref{I1est:final}, \eqref{I2est:term1final} and \eqref{I2est:term2final} yields \eqref{Iest:final}.
	\end{proof}
	\begin{proof}[Proof of Proposition \ref{the estimate of N}]
		\textbf{Step 1.} Application of Lemma \ref{Iest}.
		
		We claim that
		\begin{equation}\label{Iest:claim}
			\frac{\|\utt\|_{L^2}^2}{\lambda_c^{\frac72}}
			+O\left(N(t)+\frac{\mathrm{Scal}(t)}{\lambda_c^{\frac72}}\right)
			\lesssim\frac{d\III}{dt}.
		\end{equation}
		Indeed, expanding $u_c=\widetilde{Q}_c+\tilde{u}_c$ by \eqref{modulation dec of u}, we rewrite the first line on the right-hand side of \eqref{Iest:final} as follows:
		\begin{align}\label{Ical:term12}
			&-\frac{2}{\lambda_c^2}\text{Im}\int_{\R}|u_c|^2u_c^2\overline{\tilde{\tilde{u}}^2}\,dx
			-\text{Re}\int_{\R}\partial_tu_c\overline{\left(u_c^3\overline{\tilde{\tilde{u}}^2}+3|u_c|^2\overline{u_c}
				\tilde{\tilde{u}}^2+6|u_c|^2u_c|\tilde{\tilde{u}}|^2\right)}\,dx\\\nonumber
			=\ &-\frac{2}{\lambda_c^2}\text{Im}\int_{\R}|\widetilde{Q}_c|^2\widetilde{Q}_c^2\overline{\tilde{\tilde{u}}^2}\,dx
			-\text{Re}\int_{\R}\partial_t\widetilde{Q}_c\overline{\left(\widetilde{Q}_c^3\overline{\tilde{\tilde{u}}^2}+3|\widetilde{Q}_c|^2\overline{\widetilde{Q}_c}
				\tilde{\tilde{u}}^2+6|\widetilde{Q}_c|^2\widetilde{Q}_c|\tilde{\tilde{u}}|^2\right)}\,dx\\\nonumber
			&-\frac{2}{\lambda_c^2}\text{Im}\int_{\R}  \left(|u_c|^2u_c^2-|\widetilde{Q}_c|^2\widetilde{Q}_c^2\right)\overline{\tilde{\tilde{u}}^2}\,dx\\\nonumber
			&-\text{Re}\int_{\R} \partial_t\widetilde{Q}_c\overline{\left[\left(u_c^3-\widetilde{Q}_c^3\right) \overline{\tilde{\tilde{u}}^2}
				+3\left( |u_c|^2\overline{u_c} -|\widetilde{Q}_c|^2\overline{\widetilde{Q}_c}\right)\tilde{\tilde{u}}^2
				+6\left( |u_c|^2u_c-|\widetilde{Q}_c|^2\widetilde{Q}_c\right)|\tilde{\tilde{u}}|^2
				\right]}\,dx\\\nonumber
			&-\text{Re}\int_{\R}\partial_t\tilde{u}_c\overline{\left(\widetilde{Q}_c^3\overline{\tilde{\tilde{u}}^2}+3|\widetilde{Q}_c|^2\overline{\widetilde{Q}_c}
				\tilde{\tilde{u}}^2+6|\widetilde{Q}_c|^2\widetilde{Q}_c|\tilde{\tilde{u}}|^2\right)}\,dx\\\nonumber
			&-\text{Re}\int_{\R} \partial_t\tilde{u}_c\overline{\left[\left(u_c^3-\widetilde{Q}_c^3\right) \overline{\tilde{\tilde{u}}^2}
				+3\left( |u_c|^2\overline{u_c} -|\widetilde{Q}_c|^2\overline{\widetilde{Q}_c}\right)\tilde{\tilde{u}}^2
				+6\left( |u_c|^2u_c-|\widetilde{Q}_c|^2\widetilde{Q}_c\right)|\tilde{\tilde{u}}|^2
				\right]}\,dx.
		\end{align}
		By the definition of $\tilde{Q}_c$ in \eqref{modulation dec of u}, direct computation yields
		\begin{align}\label{Qctildet}
			\partial_t \widetilde{Q}_c =\     &-\frac{1}{2}\frac{(\lambda_c)_t}{\lambda_c}\widetilde{Q}_c+i(\gamma_c)_t\widetilde{Q}_c-\frac{(\lambda_c)_t}{\lambda_c}x\partial_x\widetilde{Q}_c
			+\lambda_c^{-\frac{1}{2}}\partial_tP_{b_c}e^{i\gamma_c} \\\nonumber
			=\ &\left(\frac{b_c}{2\lambda_c^2}+\frac{i}{\lambda_c^2}\right)\widetilde{Q}_c+\frac{b_c}{\lambda_c}\frac{x}{\lambda_c}\partial_x\widetilde{Q}_c
			+O\left(\lambda_c^{-\frac{3}{2}}e^{-\frac{c|x|}{\lambda_c}}\right),
		\end{align}
		which implies
		\begin{align*}
			\|\partial_t \widetilde{Q}_c\|_{L^\infty}
			\lesssim\ \lambda_c^{-\frac{5}{2}}.
		\end{align*}
		Injecting \eqref{Qctildet} into the first line on the right-hand side of \eqref{Ical:term12} then yields
		\begin{align}\label{Icalterm12:term12}
			&-\frac{2}{\lambda_c^2}\text{Im}\int_{\R}|\widetilde{Q}_c|^2\widetilde{Q}_c^2\overline{\tilde{\tilde{u}}^2}\,dx
			-\text{Re}\int_{\R}\partial_t\widetilde{Q}_c\overline{\left(\widetilde{Q}_c^3\overline{\tilde{\tilde{u}}^2}+3|\widetilde{Q}_c|^2\overline{\widetilde{Q}_c}
				\tilde{\tilde{u}}^2+6|\widetilde{Q}_c|^2\widetilde{Q}_c|\tilde{\tilde{u}}|^2\right)}\,dx\\\nonumber
			=\ &-\frac{b_c}{\lambda_c^2}\int_{\R} |\widetilde{Q}_c|^2
			\left[\left(|\widetilde{Q}_c|^2+4\widetilde{\Sigma}_c^2\right)\tilde{\tilde{u}}^2_1+8\widetilde{\Sigma}_c\widetilde{\Theta}_c\tilde{\tilde{u}}_1\tilde{\tilde{u}}_2
			+\left(|\widetilde{Q}_c|^2+4\widetilde{\Theta}_c^2\right)\tilde{\tilde{u}}^2_2\right]\,dx\\\nonumber
			&-\frac{b_c}{\lambda_c}\text{Re}\int_{\R}\left(\frac{x}{\lambda_c}\right)\left(\widetilde{Q}_c^3\overline{\tilde{\tilde{u}}^2}+3|\widetilde{Q}_c|^2\overline{\widetilde{Q}_c}
			\tilde{\tilde{u}}^2+6|\widetilde{Q}_c|^2\widetilde{Q}_c|\tilde{\tilde{u}}|^2\right)\partial_x\overline{\widetilde{Q}_c}\,dx+O\left(\frac{\|\tilde{\tilde{u}}\|_{L^2}^2}{\lambda_c^3}\right),
		\end{align}
		where $\tilde{\tilde{u}}=\tilde{\tilde{u}}_1+i\tilde{\tilde{u}}_2$ and $\widetilde{Q}_c=\widetilde{\Sigma}_c+i\widetilde{\Theta}_c$.
		
		Second, for the next two line on the right-hand side of \eqref{Ical:term12}, we also expand  $u_c=\widetilde{Q}_c+\tilde{u}_c$. Then by the Sobolev embedding and the estimate in \eqref{estim tilde u}, we have
		\begin{align}\label{Icalterm12:term3}
			&\left|\frac{2}{\lambda_c^2}\text{Im}\int_{\R}  \left(|u_c|^2u_c^2-|\widetilde{Q}_c|^2\widetilde{Q}_c^2\right)\overline{\tilde{\tilde{u}}^2}\,dx
			\right|\\\nonumber
			\lesssim & \frac{1}{\lambda_c^2}\int_{\R}  \left(|\widetilde{Q}_c|^3|\tilde{u}_c|+|\widetilde{Q}_c|^2|\tilde{u}_c|^2+|\widetilde{Q}_c||\tilde{u}_c|^3+|\tilde{u}_c|^4\right)|\tilde{\tilde{u}}|^2\,dx\\\nonumber
			\lesssim& \frac{1}{\lambda_c^2}\|\widetilde{Q}_c\|_{L^\infty}^3\|\tilde{u}_c\|^\frac{1}{2}_{L^2}\|\p_x\tilde{u}_c\|^\frac{1}{2}_{L^2}\|\tilde{\tilde{u}}\|_{L^2}^2
			\lesssim \|\tilde{\tilde{u}}\|_{L^2}^2,
		\end{align}
		and 
		\begin{align}\label{Icalterm12:term4}
			&\left|\text{Re}\int_{\R} \partial_t\widetilde{Q}_c\overline{\left[\left(u_c^3-\widetilde{Q}_c^3\right) \overline{\tilde{\tilde{u}}^2}
				+3\left( |u_c|^2\overline{u_c} -|\widetilde{Q}_c|^2\overline{\widetilde{Q}_c}\right)\tilde{\tilde{u}}^2
				+6\left( |u_c|^2u_c-|\widetilde{Q}_c|^2\widetilde{Q}_c\right)|\tilde{\tilde{u}}|^2
				\right]}\,dx \right|\\\nonumber
			\lesssim & \|\partial_t\widetilde{Q}_c\|_{L^\infty}\|\widetilde{Q}_c\|_{L^\infty}^2\|\tilde{u}_c\|^\frac{1}{2}_{L^2}\|\p_x\tilde{u}_c\|^\frac{1}{2}_{L^2}\|\tilde{\tilde{u}}\|_{L^2}^2
			\lesssim \|\tilde{\tilde{u}}\|_{L^2}^2.
		\end{align}
		And for the last two terms on the right-hand side of \eqref{Ical:term12}, we observe that $\tilde{u}_c$ satisfies
		\begin{equation}\label{equctilde}
			i\partial_t\tilde{u}_c=-\partial_x^2\tilde{u}_c-\left(|u_c|^4u_c-|\widetilde{Q}_c|^4\widetilde{Q}_c\right)-\left(|u_c|^2u_c-|\widetilde{Q}_c|^2\widetilde{Q}_c\right)-\tilde{\psi}_c,
		\end{equation}
		where $\tilde{\psi}_c$ is defined as
		\begin{equation*}
			\tilde{\psi}_c=i\partial_t\widetilde{Q}_c+\partial_x^2\widetilde{Q}_c+|\widetilde{Q}_c|^4\widetilde{Q}_c+|\widetilde{Q}_c|^2\widetilde{Q}_c.
		\end{equation*}
		By the definition of $P_{b_c}$ in \eqref{modulation dec of u}, we have
		\begin{align*}
			\lambda_c^{\frac{5}{2}}e^{-i\gamma_c}\tilde{\psi}_c
			=&i\partial_sP_{b_c}+\p_y^2P_{b_c}-P_{b_c}+f(P_{b_c})+\lambda_cg(P_{b_c})-i\frac{(\lambda_c)_s}{\lambda_c}\Lambda P_{b_c}
			-(\gamma_c)_sP_{b_c}+P_{b_c}\\
			=&(1-(\gamma_c)_s)P_{b_c}-i\left(\frac{(\lambda_c)_s}{\lambda_c}+b_c\right)\Lambda P_{b_c}+((b_c)_s+b^2_c-\theta_c)\frac{|y|^2}{4}P_{b_c}+(\Psi_K)_c e^{-ib_c\frac{|y|^2}{4}},
		\end{align*}
		where we use the equation of $P_{b_c}$ in \eqref{eq:Pb} in the second equality.
		Then by \eqref{est:error} and \eqref{est:modul}, we obtain
		\begin{equation}\label{psi:est}
			\|\tilde{\psi}_c\|_{L^2}\lesssim \lambda_c^{-2}\left(|\textrm{Mod}_c(t)|+\lambda_c^{K+2}\right)\lesssim \lambda_c^2.
		\end{equation}
		Therefore, by the Sobolev embedding, we estimate the last two terms on the right-hand side of \eqref{Ical:term12}:
		\begin{align}\label{Icalterm12:term5}
			&\left|\text{Re}\int_{\R}\partial_t\tilde{u}_c\overline{\left(\widetilde{Q}_c^3\overline{\tilde{\tilde{u}}^2}+3|\widetilde{Q}_c|^2\overline{\widetilde{Q}_c}
				\tilde{\tilde{u}}^2+6|\widetilde{Q}_c|^2\widetilde{Q}_c|\tilde{\tilde{u}}|^2\right)}\,dx\right|\\\nonumber
			\lesssim & 
			\left\|\partial_x\tilde{u}_c\right\|_{L^2}
			\left\|\partial_x\left(\widetilde{Q}_c^3\overline{\tilde{\tilde{u}}^2}+3|\widetilde{Q}_c|^2\overline{\widetilde{Q}_c}
			\tilde{\tilde{u}}^2+6|\widetilde{Q}_c|^2\widetilde{Q}_c|\tilde{\tilde{u}}|^2 \right)\right\|_{L^2}\\\nonumber
			&+\left\||u_c|^4u_c-|\widetilde{Q}_c|^4\widetilde{Q}_c+|u_c|^2u_c-|\widetilde{Q}_c|^2\widetilde{Q}_c+\tilde{\psi}_c\right\|_{L^2}\left\| \widetilde{Q}_c^3\overline{\tilde{\tilde{u}}^2}+3|\widetilde{Q}_c|^2\overline{\widetilde{Q}_c}
			\tilde{\tilde{u}}^2+6|\widetilde{Q}_c|^2\widetilde{Q}_c|\tilde{\tilde{u}}|^2\right\|_{L^2}\\\nonumber
			\lesssim &\left\|\partial_x\tilde{u}_c\right\|_{L^2}\left(\|\widetilde{Q}_c\|_{L^\infty}^2\|\partial_x\widetilde{Q}_c\|_{L^\infty}\|\tilde{\tilde{u}}\|_{L^4}^2
			+\|\widetilde{Q}_c\|_{L^\infty}^3\|\tilde{\tilde{u}}\|_{L^\infty}\|\partial_x\tilde{\tilde{u}}\|_{L^2}\right)
			\\\nonumber
			&+\left(\|\widetilde{Q}_c\|_{L^\infty}^4\|\tilde{u}_c\|_{L^2}+\|\widetilde{Q}_c\|_{L^\infty}^2\|\tilde{u}_c\|_{L^2}+\|\tilde{\psi}_c\|_{L^2}\right)\|\widetilde{Q}_c\|_{L^\infty}^3\|\tilde{\tilde{u}}\|_{L^4}^2\\\nonumber
			\lesssim \ 
			&\lambda_c^{\frac{1}{2}} \|\tilde{\tilde{u}}\|^\frac{3}{2} _{L^2}\|\partial_x\tilde{\tilde{u}}\|^\frac{1}{2} _{L^2}+ \lambda_c^{\frac{3}{2}} \|\tilde{\tilde{u}}\|^\frac{1}{2} _{L^2}\|\partial_x\tilde{\tilde{u}}\|^\frac{3}{2} _{L^2},
		\end{align}
		and 
		\begin{align}\label{Icalterm12:term6}
			&\left|\text{Re}\int_{\R} \partial_t\tilde{u}_c\overline{\left[\left(u_c^3-\widetilde{Q}_c^3\right)\overline{\tilde{\tilde{u}}^2}
				+3\left( |u_c|^2\overline{u_c} -|\widetilde{Q}_c|^2\overline{\widetilde{Q}_c}\right)\tilde{\tilde{u}}^2
				+6\left( |u_c|^2u_c-|\widetilde{Q}_c|^2\widetilde{Q}_c\right)|\tilde{\tilde{u}}|^2
				\right]}\,dx\right|\\\nonumber
			\lesssim\ & \left\|\partial_x\tilde{u}_c\right\|_{L^2}\left(\|\Qct\|_{L^\infty}\|\partial_x\Qct\|_{L^\infty}\|\uct\|_{L^2}\|\utt\|_{L^\infty}^2+\|\Qct\|_{L^\infty}^2\|\p_x\uct\|_{L^2}\|\utt\|_{L^\infty}^2
			\right.\\\nonumber
			&\left.+\|\Qct\|_{L^\infty}^2\|\uct\|_{L^\infty}\|\utt\|_{L^\infty}\|\p_x\utt\|_{L^2}\right)+\|\uct\|_{L^2}\left\|\partial_x\tilde{u}_c\right\|_{L^2}\|\Qct\|_{L^\infty}^2\|\utt\|_{L^2}\|\p_x\utt\|_{L^2}
			\\\nonumber
			&+\left(\|\widetilde{Q}_c\|_{L^\infty}^4\|\tilde{u}_c\|_{L^2}+\|\tilde{\psi}_c\|_{L^2}\right)\|\Qct\|_{L^\infty}^2\|\uct\|_{L^2}\|\utt\|_{L^\infty}^2\\\nonumber
			\lesssim\ & \lambda_{c}^5\|\tilde{\tilde{u}}\|_{L^2}\|\partial_x\tilde{\tilde{u}}\|_{L^2}+\lambda_{c}^\frac{11}{2}\|\tilde{\tilde{u}}\|_{L^2}^\frac{1}{2}\|\partial_x\tilde{\tilde{u}}\|_{L^2}^\frac{3}{2}.
		\end{align}
		Now concerning the last term on the right-hand side of \eqref{Iest:final}, direct computation yields
		\begin{align}\label{Iest:term5}
			&\text{Re} \int_{\R} A^2\partial_x\phi\left(\frac{x}{A\lambda_c}\right)\left(u_c^3\overline{\tilde{\tilde{u}}^2}+3|u_c|^2\overline{u_c}
			\tilde{\tilde{u}}^2+6|u_c|^2u_c|\tilde{\tilde{u}}|^2\right)\partial_x\overline{u_c}\,dx\\\nonumber
			=\  &\text{Re} \int_{\R} A^2\partial_x\phi\left(\frac{x}{A\lambda_c}\right)\left(\widetilde{Q}_c^3\overline{\tilde{\tilde{u}}^2}+3|\widetilde{Q}_c|^2\overline{\widetilde{Q}_c}
			\tilde{\tilde{u}}^2+6|\widetilde{Q}_c|^2\widetilde{Q}_c|\tilde{\tilde{u}}|^2\right)\partial_x\overline{\widetilde{Q}_c}\,dx+\textrm{Error},
		\end{align}
		where
		\begin{align}\label{error:est}
			\lambda_c|\textrm{Error}| \lesssim & \int_{\R} |\widetilde{Q}_c|^3|\tilde{\tilde{u}}|^2|\partial_x \tilde{u}_c|\,dx+\int_{\R} \left(|\widetilde{Q}_c|^2+|\tilde{u}_c|^2\right)|\tilde{u}_c||\tilde{\tilde{u}}|^2|\partial_x u_c|\,dx \\\nonumber
			\lesssim &
			\|\widetilde{Q}_c\|_{L^\infty}^3\|\partial_x\tilde{u}_c\|_{L^2}\|\tilde{\tilde{u}}\|_{L^2}\|\tilde{\tilde{u}}\|_{L^\infty}+\left(\|\widetilde{Q}_c\|_{L^\infty}^2+\|\tilde{u}_c\|_{L^\infty}^2\right)\|\tilde{u}_c\|_{L^2}\|\partial_x u_c\|_{L^2} \|\tilde{\tilde{u}}\|_{L^\infty}^2\\\nonumber
			\lesssim\ & \lambda_{c}^{\frac{3}{2}}\|\tilde{\tilde{u}}\|_{L^2}^\frac{3}{2}\|\partial_x\tilde{\tilde{u}}\|_{L^2}^\frac{1}{2}
			+\lambda_{c}^{2}\|\tilde{\tilde{u}}\|_{L^2}\|\partial_x\tilde{\tilde{u}}\|_{L^2}.
		\end{align}
		Injecting \eqref{Ical:term12}, \eqref{Icalterm12:term12}, \eqref{Icalterm12:term3}, \eqref{Icalterm12:term4}, \eqref{Icalterm12:term5}, \eqref{Icalterm12:term6}, \eqref{Iest:term5}, and \eqref{error:est} into \eqref{Iest:final} yields 
		\begin{align}\label{Itest:final}
			\frac{d\III}{dt}=&b_c\int_{\R} \left[\frac{|\tilde{\tilde{u}}|^2}{\lambda_c^4}+ A^2\partial_x^2\phi\left(\frac{x}{A\lambda_c}\right)|\partial_x\tilde{\tilde{u}}|^2
			-\frac{A^2}{4}\partial_x^4\phi\left(\frac{x}{A\lambda_c}\right)|\tilde{\tilde{u}}|^2\right.\\\nonumber
			&\left.-\frac{|\widetilde{Q}_c|^2}{\lambda_c^2}
			\left[\left(|\widetilde{Q}_c|^2+4\widetilde{\Sigma}_c^2\right)\tilde{\tilde{u}}^2_1+8\widetilde{\Sigma}_c\widetilde{\Theta}_c\tilde{\tilde{u}}_1\tilde{\tilde{u}}_2
			+\left(|\widetilde{Q}_c|^2+4\widetilde{\Theta}_c^2\right)\tilde{\tilde{u}}^2_2\right]\right]\,dx\\\nonumber
			&+\frac{b_c}{\lambda_c}\text{Re}\int_{\R}\left[A^2\lambda_{c}\partial_x\phi\left(\frac{x}{A\lambda_c}\right)-\frac{x}{\lambda_c}\right]\left(\widetilde{Q}_c^3\overline{\tilde{\tilde{u}}^2}
			+3|\widetilde{Q}_c|^2\overline{\widetilde{Q}_c}
			\tilde{\tilde{u}}^2+6|\widetilde{Q}_c|^2\widetilde{Q}_c|\tilde{\tilde{u}}|^2\right)\partial_x\overline{\widetilde{Q}_c}\,dx\\\nonumber
			&+O\left(\frac{\|\tilde{\tilde{u}}\|_{L^2}^2}{\lambda_c^3}+\frac{\|\partial_x\tilde{\tilde{u}}\|_{L^2}^2}{\lambda_c}\right).
		\end{align}
		Then we rewrite this in renormalized variables by \eqref{tildetildeu eps}:
		\begin{align}\label{Ieps}
			\frac{d\III}{dt}=\ &\frac{b_c}{\lambda_c^4}\Bigg\{\int_{\R} \Big[|\eps|^2+ \partial_y^2\phi_A|\partial_y\eps|^2
			-\frac{1}{4}\partial_y^4\phi_A|\eps|^2\\\nonumber
			&-|P_{b_c}|^2
			\left[\left(|P_{b_c}|^2+4\Sigma_{b_c}^2\right)\eps^2_1+8\Sigma_{b_c}\Theta_{b_c}\eps_1\eps_2
			+\left(|P_{b_c}|^2+4\Theta_{b_c}^2\right)\eps^2_2\right]\Big]\,dy\\\nonumber
			&+\text{Re}\int_{\R}\left[\partial_y\phi_A-y\right]\left(P_{b_c}^3\overline{\eps}
			^2+3|P_{b_c}|^2\overline{P_{b_c}}
			\eps^2+6|P_{b_c}|^2P_{b_c}|\eps|^2\right)\partial_y\overline{P_{b_c}}\,dy\Bigg\}
			\\\nonumber
			&+O\left(\frac{\|\eps\|_{H^1}^2}{\lambda_c^3}\right),
		\end{align}
		where $P_{b_c}=\Sigma_{b_c}+i\Theta_{b_c}$. Then by $|P_{b_c}-Q|\lesssim Q^{\frac12}|b_c|$ and Lemma \ref{lem:localized-coercivity}, for $A$ large enough, we have
		\begin{equation}
			\frac{d\III}{dt} \gtrsim \frac{b_c}{\lambda_c^4}\|\eps\|_{L^2}^2
			+O\left(\frac{b_c}{\lambda_c^4}\mathrm{Scal}(t)
			+\frac{\|\eps\|_{H^1}^2}{\lambda_c^3}\right).
		\end{equation}
		Therefore, by \eqref{tildetildeu eps} and the definition of $N(t)$ in \eqref{N:def}, we obtain \eqref{Iest:claim}.
		
		\textbf{Step 2.} Coercivity of $\III$.
		
		By the definition of $\mathcal I$ above, we have
		\begin{align}\label{I1:def}
			\III(t)=&\frac{1}{2}\int_{\R} |\partial_x\tilde{\tilde{u}}|^2\,dx+\frac{1}{2}\int_{\R} \frac{|\tilde{\tilde{u}}|^2}{\lambda_c^2}\,dx
			-\int_{\R} \left( F(u_c+\tilde{\tilde{u}})-F(u_c)-dF(u_c)\tilde{\tilde{u}}\right)\,dx\\\nonumber
			&-\int_{\R} \left(G(u_c+\tilde{\tilde{u}})-G(u_c)-dG(u_c)\tilde{\tilde{u}}\right)\,dx+\frac{b_c}{2}\text{Im}\int_{\R} A^2\partial_x\phi\left(\frac{x}{A\lambda_c}\right)\partial_x\tilde{\tilde{u}}\,\overline{\tilde{\tilde{u}}}\,dx.
		\end{align}
		For the Morawetz part, we first have
		\begin{equation}\label{IIest:line4}
			\left|\frac{b_c}{2}\text{Im}\int_{\R} A^2\partial_x\phi\left(\frac{x}{A\lambda_c}\right)\partial_x\tilde{\tilde{u}}\,\overline{\tilde{\tilde{u}}}\,dx\right|
			\lesssim \lambda_c^{-\frac{1}{2}}\|\utt\|_{L^2}\|\partial_x\utt\|_{L^2}.
		\end{equation}
		Then by the Sobolev embedding, direct computation yields
		\begin{align}\label{IIest:line2}
			&\left|\int_{\R} \left( F(u_c+\tilde{\tilde{u}})-F(u_c)-dF(u_c)\tilde{\tilde{u}}\right)\,dx\right|\\\nonumber
			\lesssim\ &\int_{\R} \left(|u_c|^4|\utt|^2+|u_c|^3|\utt|^3+|u_c|^2|\utt|^4+|u_c||\utt|^5+|\utt|^6\right)\,dx\\\nonumber
			\lesssim\ &\|u_c\|_{L^\infty}^4\|\utt\|_{L^2}^2
			\lesssim \frac{\|\utt\|_{L^2}^2}{\lambda_c^2},
		\end{align}
		and
		\begin{equation}\label{IIest:line3}
			\left|\int_{\R} \left(G(u_c+\tilde{\tilde{u}})-G(u_c)-dG(u_c)\tilde{\tilde{u}}\right)\,dx\right|
			\lesssim (\|u_c\|_{L^2}^2+\|\utt\|_{L^2}^2)\|\utt\|_{L^\infty}^2
			\lesssim\|\utt\|_{L^2}\|\partial_x\utt\|_{L^2}.
		\end{equation}
		Therefore, on the one hand, combining \eqref{I1:def}, \eqref{IIest:line4}, \eqref{IIest:line2}, \eqref{IIest:line3}, and the bounds in \eqref{estu2tilde} yields
		\begin{equation}\label{I:bdcondi}
			|\III(t)|\lesssim \frac{\|\utt(t)\|_{L^2}^2}{\lambda_c^2(t)}+\|\partial_x\utt\|_{L^2}^2\to 0, \quad \text{as}\quad t \to 0^-.
		\end{equation}
		On the other hand, we claim the following lower bound:
		\begin{align}\label{IIest:lowerbound}
			\III(t)& \geq \frac{1}{\lambda_c^2}\left[C\|\eps\|_{H^1}^2-\frac{1}{C}\textrm{Scal}(t)\right].
		\end{align}
		Indeed, by \eqref{IIest:line4} and \eqref{IIest:line3}, we rewrite \eqref{I1:def} as follows:
		\begin{align}\label{III:def}
			\III(t)=&\frac{1}{2}\int_{\R} |\partial_x\tilde{\tilde{u}}|^2\,dx+\frac{1}{2}\int_{\R} \frac{|\tilde{\tilde{u}}|^2}{\lambda_c^2}\,dx
			-\int_{\R} \left( F(u_c+\tilde{\tilde{u}})-F(u_c)-dF(u_c)\tilde{\tilde{u}}\right)\,dx\\\nonumber
			&+o\left(\frac{\|\utt\|_{L^2}^2}{\lambda_c^2}+\|\partial_x\utt\|_{L^2}^2\right).
		\end{align}
		Then based on \eqref{IIest:line2}, by expanding $u_c=\widetilde{Q}_c+\tilde{u}_c$ and estimating cubic and higher-order terms, we have
		\begin{align*}
			&\int_{\R} \left( F(u_c+\tilde{\tilde{u}})-F(u_c)-dF(u_c)\tilde{\tilde{u}}\right)\,dx\\
			= &\frac{1}{2}\int_{\R}\left(|u_c|^2\overline{u_c}^2\utt^2+|u_c|^2u_c^2\overline{\utt^2}+3|u_c|^4|\utt|^2\right)\,dx
			+o\left(\|\partial_x\utt\|_{L^2}^2+\frac{\|\utt\|_{L^2}^2}{\lambda_c^2}\right)\\
			=&\frac{1}{2}\int_{\R}\left(|\Qct|^2\overline{\Qct^2}\utt^2+|\Qct|^2\Qct^2\overline{\utt^2}+3|\Qct|^4|\utt|^2\right)\,dx\\
			&+\frac{1}{2}\int_{\R}\left[\left(|u_c|^2\overline{u_c}^2-|\Qct|^2\overline{\Qct^2} \right)\utt^2+\left( |u_c|^2u_c^2-|\Qct|^2\Qct^2\right)\overline{\utt^2}
			+3\left( |u_c|^4-|\Qct|^4\right)|\utt|^2
			\right]\,dx\\
			&+o\left(\|\partial_x\utt\|_{L^2}^2+\frac{\|\utt\|_{L^2}^2}{\lambda_c^2}\right)\\
			=&\frac{1}{2}\int_{\R}\left(|\Qct|^2\overline{\Qct^2}\utt^2+|\Qct|^2\Qct^2\overline{\utt^2}+3|\Qct|^4|\utt|^2\right)\,dx+o\left(\|\partial_x\utt\|_{L^2}^2+\frac{\|\utt\|_{L^2}^2}{\lambda_c^2}\right),
		\end{align*}
		where we use the following estimate in the last equality:
		\begin{align*}
			&\left|\frac{1}{2}\int_{\R}\left[\left(|u_c|^2\overline{u_c}^2-|\Qct|^2\overline{\Qct^2} \right)\utt^2+\left( |u_c|^2u_c^2-|\Qct|^2\Qct^2\right)\overline{\utt^2}
			+3\left( |u_c|^4-|\Qct|^4\right)|\utt|^2
			\right]\,dx\right|\\
			\lesssim &\int_{\R}\left(|\Qct|^3|\uct| +|\Qct|^2|\uct|^2 +|\Qct||\uct|^3+|\uct|^4\right)|\utt|^2\,dx\\
			\lesssim &\|\Qct\|_{L^\infty}^3\|\uct\|_{L^\infty}\|\utt\|_{L^2}^2\lesssim \lambda_c^{2}\|\utt\|_{L^2}^2.
		\end{align*}
		Then by the definition of $\Qct$ and $\utt$ in \eqref{modulation dec of u} and \eqref{tildetildeu eps},
		we have
		\begin{align*}
			\III(t)=&\frac{1}{2\lambda_c^2}\bigg\{ \|\p_y\eps\|_{L^2}^2+\|\eps\|_{L^2}^2\\
			&-\int_{\R} |P_{b_c}|^2
			\left[\left(|P_{b_c}|^2+4\Sigma_{b_c}^2\right)\eps^2_1+8\Sigma_{b_c}\Theta_{b_c}\eps_1\eps_2
			+\left(|P_{b_c}|^2+4\Theta_{b_c}^2\right)\eps^2_2\right]\,dy\bigg\}
			+o\left(\frac{\|\eps\|_{H^1}^2}{\lambda_c^2}\right)\\
			=&\frac{1}{2\lambda_c^2}\left[\left(L_+\eps_1,\eps_1\right)+\left(L_-\eps_2,\eps_2\right)\right]+o\left(\frac{\|\eps\|_{H^1}^2}{\lambda_c^2}\right),
		\end{align*}
		where we use the proximity of $P_{b_c}$ to $Q$ in the last equality. Hence together with \eqref{specprop}, this yields \eqref{IIest:lowerbound}.
		
		\textbf{Step 3.} Proof of \eqref{N:est}.
		
		Based on the conclusion of Steps 1 and 2, by the boundary condition in \eqref{I:bdcondi} and the lower bound in \eqref{IIest:lowerbound}, we integrate \eqref{Iest:claim} from $\tau$ to $r<0$
		\begin{align*}
			\frac{\|\utt(\tau)\|_{L^2}^2}{\lambda_c^2(\tau)}
			+\|\p_x\utt(\tau)\|_{L^2}^2
			+\int_\tau^0\frac{\|\utt(\xi)\|_{L^2}^2}{\lambda_c^{\frac{7}{2}}(\xi)}\,d\xi
			\lesssim&\frac{\mathrm{Scal}(\tau)}{\lambda_c^2(\tau)}
			+\int_\tau^0N(\xi)\,d\xi
			+\int_\tau^0\frac{\mathrm{Scal}(\xi)}{\lambda_c^{\frac{7}{2}}(\xi)}\,d\xi.
		\end{align*}
		Then by the definition of $N(t)$ in \eqref{N:def}, dividing by $\lambda_c(\tau)$ and taking the supremum yields
		\begin{equation*}
			N(t)\lesssim
			\sup_{t<\tau<0}\left(
			\frac{\mathrm{Scal}(\tau)}{\lambda_c^3(\tau)}
			+\frac1{\lambda_c(\tau)}
			\int_\tau^0\frac{\mathrm{Scal}(\xi)}{\lambda_c^{\frac{7}{2}}(\xi)}\,d\xi
			\right).
		\end{equation*}
		This completes the proof of Proposition \ref{the estimate of N}.
	\end{proof}

	%
	%
	%
	%
	\section{Control of the scalar products and proof of uniqueness }\label{step 3}
	In this section, we control the scalar products in \eqref{N:est} and then complete the proof of uniqueness. We first claim the following estimate:
	\begin{proposition}\label{control of the scalar products}
		For $t$ close enough to $0^-$, we have
		\begin{equation}\label{scal:est}
			\textrm{Scal}(t)\lesssim |t|^{\frac{8}{3}}N(t).
		\end{equation}
	\end{proposition}
	\begin{proof}
		\textbf{Step 1.} Approximate equation in conformal variables up to order $O(\lambda_c^2)$.
		
		By the definition of $\et$ in \eqref{epset:def}, $\et$ satisfies
		\begin{align}\label{epstilde:equation}
			&i\p_s\et+\p_y^2\et-\et+\theta_c\frac{|y|^2}{4}\et+\left(|w|^4w-|w_c|^4w_c\right)+\lambda_c\left(|w|^2w-|w_c|^2w_c\right)\\\nonumber
			=&i\left(\frac{(\lambda_c)_s}{\lambda_c}+b_c\right)\left(\Lambda \et-ib_c\frac{|y|^2}{2}\et\right)-\left((b_c)_s+b_c^2-\theta_c\right)\frac{|y|^2}{4}\et+\left((\gamma_c)_s-1\right)\et.
		\end{align}
		And by \eqref{modulation dec of u} and \eqref{P}, we recall that 
		\begin{equation}\label{appsolution:order3/2}
			w_c=P_c+\sigma_{c},\quad P_c=Q+\lambda_cP_{0,0}^{+}+ib_c\lambda_cP_{0,0}^{-}+O\left(\lambda_c^2e^{-c|y|}\right).
		\end{equation}
		
		We now expand the nonlinear term in \eqref{epstilde:equation} and derive the equation at order $O(\lambda_c^2)$ by \eqref{appsolution:order3/2}:
		\begin{equation}\label{epstilde:equationorder3/2}
			-i\p_s\et+\MMM(\et)=-\psi_c,
		\end{equation}
		where
		\begin{align}\label{M:def}
			&\MMM(\et)=\MMM_1(\et)+i\MMM_2(\et),\quad \et=\et_1+i\et_2,\\ \label{M1:def}
			&\MMM_1(\et)=-\p_y^2\et_1+\et_1-5Q^4\et_1-20\lambda_cQ^3P_{0,0}^+\et_1-\frac{\beta}{4}\lambda_c|y|^2\et_1-3\lambda_c Q^2\et_1-4b_c\lambda_cQ^3P_{0,0}^{-}\et_2,\\
			\label{M2:def}
			&\MMM_2(\et)=-\p_y^2\et_2+\et_2-Q^4\et_2-4\lambda_cQ^3P_{0,0}^+\et_2-\frac{\beta}{4}\lambda_c|y|^2\et_2-\lambda_c Q^2\et_2-4b_c\lambda_cQ^3P_{0,0}^{-}\et_1,
		\end{align}
		and the remainder term $\psi_c$ satisfies
		\begin{equation}\label{sec6:tested-remainder}
			\psi_c=O\left(\lambda_{c}^2(1+|y|^2)|\et|+\lambda_{c}^\frac{9}{2}(1+|y|)|\p_y\et|\right).
		\end{equation}
		\textbf{Step 2.} Control of the even directions.
		
		We first claim that there exist real-valued functions
		$R_0,R_1,R_2\in\mathcal Y$ such that
		\begin{align}\label{E:equality}
			&\left(\et,\MMM(\Lambda P_c+\lambda_cR_0
			+i\lambda_c^{\frac{3}{2}}R_1)
			-i\p_s(\Lambda P_c+\lambda_cR_0
			+i\lambda_c^{\frac{3}{2}}R_1)\right)\\\nonumber
			=&\left(\et,-2P_c+\frac{3\beta}{4}
			\lambda_c|y|^2Q\right)
			+O\left(\lambda_c^2\|\et\|_{L^2}\right),
		\end{align}
		and
		\begin{equation}\label{F:equality}
			\left(\et,\MMM(i(|y|^2P_c+\lambda_cR_2))
			-i\p_s(i(|y|^2P_c+\lambda_cR_2))\right)=\left(\et,-4i(\Lambda P_c+\lambda_cR_0)\right)
			+O\left(\lambda_c^{\frac{3}{2}}\|\et\|_{L^2}\right).
		\end{equation}
		Indeed, by the definition of $\MMM$ in
		\eqref{M:def}-\eqref{M2:def}, we have
		\begin{align}\label{relation3:computation}
			&\left(\et,\MMM(\Lambda P_c+\lambda_cR_0
			+i\lambda_c^{\frac{3}{2}}R_1)
			-i\p_s(\Lambda P_c+\lambda_cR_0
			+i\lambda_c^{\frac{3}{2}}R_1)\right)\\\nonumber
			=&\left(\et,\MMM(\Lambda P_c)+\lambda_cL_+R_0
			+i\lambda_c^{\frac{3}{2}}L_-R_1
			-i\p_s\Lambda P_c-i\p_s(\lambda_cR_0)\right)
			+O\left(\lambda_c^2\|\et\|_{L^2}\right).
		\end{align}
		To evaluate $\left(\et,\MMM(\Lambda P_c)-i\p_s\Lambda P_c\right)$,
		by the definition of $P_c$ in \eqref{P}, we have
		\begin{align}\label{M(LambdaPc):equation}
			&\left(\et,\MMM(\Lambda P_c)-i\p_s\Lambda P_c\right)\\\nonumber
			=&\left(\et,-\p_y^2\Lambda P_c+\Lambda P_c
			-i\p_s\Lambda P_c\right)-\left(\et,5Q^4\Lambda Q
			+5\lambda_cQ^4\Lambda P_{0,0}^{+}
			+20\lambda_cP_{0,0}^{+}Q^3\Lambda Q\right)\\\nonumber
			& -\left(\et,ib_c\lambda_cQ^4\Lambda P_{0,0}^{-}
			+4ib_c\lambda_cP_{0,0}^{-}Q^3\Lambda Q\right)
			-\left(\et,\frac{\beta}{4}\lambda_c|y|^2\Lambda Q
			+3\lambda_cQ^2\Lambda Q\right)
			+O\left(\lambda_c^2\|\et\|_{L^2}\right).
		\end{align}
		Then based on \eqref{eq:P}, integration by parts yields
		\begin{align*}
			0=&\left(y\p_y\et,-i\p_sP_c-\p_y^2P_c+P_c
			-|P_c|^4P_c-\lambda_c|P_c|^2P_c
			-\theta_c\frac{|y|^2}{4}P_c+(\Psi_K)_c\right)\\
			=&-\left(y\et,-i\p_s\p_yP_c-\p_y^3P_c+\p_yP_c\right)\\
			&-\left(y\et,-2|P_c|^2P_c^2\p_y\overline{P_c}
			-3|P_c|^4\p_yP_c-\lambda_cP_c^2\p_y\overline{P_c}
			-2\lambda_c|P_c|^2\p_yP_c\right)\\
			&-\left(y\et,-\theta_c\frac{|y|^2}{4}\p_yP_c
			-\theta_c\frac{y}{2}P_c+\p_y(\Psi_K)_c\right)\\
			=&-\left(\et,-iy\p_s\p_yP_c-y\p_y^3P_c
			+y\p_yP_c\right)\\
			&-\left(\et,-2|P_c|^2P_c^2y\p_y\overline{P_c}
			-3|P_c|^4y\p_yP_c
			-\lambda_cP_c^2y\p_y\overline{P_c}
			-2\lambda_c|P_c|^2y\p_yP_c\right)\\
			&-\left(\et,-\theta_c\frac{|y|^2}{4}y\p_yP_c
			-\theta_c\frac{|y|^2}{2}P_c+y\p_y(\Psi_K)_c\right).
		\end{align*}
		By \eqref{eq:P}, \eqref{est:error}, and \eqref{appsolution:order3/2}, expanding the equation above up to order $O(\lambda_c^2)$ yields
		\begin{align}\label{P_c 1}
			&\left(\et,-y\p_y^3P_c+y\p_yP_c
			-iy\p_s\p_yP_c\right)\\\nonumber
			=&\left(\et,5Q^4y\p_yQ
			+20\lambda_cP_{0,0}^{+}Q^3y\p_yQ
			+5\lambda_cQ^4y\p_yP_{0,0}^{+}
			+3\lambda_cQ^2y\p_yQ\right)\\\nonumber
			&+\left(\et,4ib_c\lambda_cP_{0,0}^{-}Q^3y\p_yQ
			+ib_c\lambda_cQ^4y\p_yP_{0,0}^{-}\right)\\\nonumber
			&+\left(\et,\frac{\beta}{4}\lambda_c|y|^2y\p_yQ
			+\frac{\beta}{2}\lambda_c|y|^2Q\right)
			+O\left(\lambda_c^2\|\et\|_{L^2}\right),
		\end{align}
		and
		\begin{align}\label{P_c 2}
			&\left(\et,-\p_y^2P_c+P_c-i\p_sP_c\right)\\\nonumber
			=&\left(\et,Q^5+5\lambda_cP_{0,0}^{+}Q^4
			+\lambda_cQ^3+ib_c\lambda_cP_{0,0}^{-}Q^4
			+\frac{\beta}{4}\lambda_c|y|^2Q\right)
			+O\left(\lambda_c^2\|\et\|_{L^2}\right).
		\end{align}
		Hence combining \eqref{P_c 1} and \eqref{P_c 2} yields
		\begin{align*}
			&\left(\et,-\p_y^2\Lambda P_c+\Lambda P_c
			-i\p_s\Lambda P_c\right)\\
			=&\left(\et,-y\p_y^3P_c+y\p_yP_c
			-iy\p_s\p_yP_c-\frac{5}{2}\p_y^2P_c
			+\frac{1}{2}P_c-\frac{i}{2}\p_sP_c\right)\\
			=&\left(\et,5Q^4\Lambda Q
			+5\lambda_cQ^4\Lambda P_{0,0}^{+}
			+20\lambda_cP_{0,0}^{+}Q^3\Lambda Q
			+\frac{\beta}{4}\lambda_c|y|^2\Lambda Q
			+3\lambda_cQ^2\Lambda Q\right)\\
			&+\left(\et,ib_c\lambda_cQ^4\Lambda P_{0,0}^{-}
			+2ib_c\lambda_cP_{0,0}^{-}Q^4
			+4ib_c\lambda_cP_{0,0}^{-}Q^3y\p_yQ\right)\\
			&+\left(\et,-2P_c+\beta\lambda_c|y|^2Q
			+\lambda_cQ^3+2i\p_sP_c\right)
			+O\left(\lambda_c^2\|\et\|_{L^2}\right).
		\end{align*}
		Comparing with \eqref{M(LambdaPc):equation}, we obtain
		\begin{equation}\label{M(LambdaPc):estimate}
			\left(\et,\MMM(\Lambda P_c)-i\p_s\Lambda P_c\right)=\left(\et,-2P_c+\beta\lambda_c|y|^2Q
			+\lambda_cQ^3+2i(\lambda_c)_sP_{0,0}^{+}\right)
			+O\left(\lambda_c^2\|\et\|_{L^2}\right).
		\end{equation}
		We then choose functions $R_0,R_1$ satisfying
		\begin{align}
			L_+R_0
			&=-\frac{\beta}{4}|y|^2Q-Q^3,
			\label{E0:equation}\\
			L_-R_1
			&=\frac{4}{3}C_\lambda^{\frac{3}{2}}P_{0,0}^{+}
			-\frac{2}{3}C_\lambda^{\frac{3}{2}}R_0.
			\label{E1:equation}
		\end{align}
		The first equation is solvable from \eqref{eq:Lp} since its right-hand side is orthogonal to $\p_yQ$ by parity. The second equation is also solvable from \eqref{eq:Ln} since its right-hand side is orthogonal to $Q$. Indeed, by \eqref{fact:algebra}, \eqref{P00+-:equation}, and \eqref{E0:equation}, we compute:
		\begin{equation}\label{E_0,Q}
			\left(\frac{4}{3}C_\lambda^{\frac{3}{2}}P_{0,0}^{+}
			-\frac{2}{3}C_\lambda^{\frac{3}{2}}R_0,Q\right)=\frac{1}{3}C_\lambda^{\frac{3}{2}}
			(R_0,L_+\Lambda Q)=-\frac{1}{3}C_\lambda^{\frac{3}{2}}
			\left(\frac{\beta}{4}|y|^2Q+Q^3,\Lambda Q\right)
			=0.
		\end{equation}
		Therefore, combining \eqref{relation3:computation}, \eqref{M(LambdaPc):estimate}, \eqref{E0:equation}, and \eqref{E1:equation} yields \eqref{E:equality}.
		
		Next, to prove \eqref{F:equality}, by the definition
		of $\MMM$, we have
		\begin{align*}
			\MMM(i|y|^2P_c)
			=&-\p_y^2(i|y|^2P_c)+i|y|^2P_c
			-iQ^4(|y|^2Q+\lambda_c|y|^2P_{0,0}^{+})-4i\lambda_cQ^3P_{0,0}^{+}|y|^2Q\\
			& -i\lambda_cQ^2|y|^2Q
			-i\frac{\beta}{4}\lambda_c|y|^4Q +O\left(\lambda_c^{\frac{3}{2}}e^{-c|y|}\right).
		\end{align*}
		By \eqref{P_c 2}, direct computation yields
		\begin{equation*}
			\left(\et,\MMM(i(|y|^2P_c+\lambda_cR_2))
			-i\p_s(i(|y|^2P_c+\lambda_cR_2))\right)
			=\left(\et,-4i\Lambda P_c+i\lambda_cL_-R_2\right)
			+O\left(\lambda_c^{\frac{3}{2}}\|\et\|_{L^2}\right).
		\end{equation*}
		Similarly, we choose a function $R_2$ satisfying
		\begin{equation*}
			L_-R_2=-4R_0.
		\end{equation*}
		This is solvable from \eqref{eq:Ln} since by
		\eqref{E_0,Q} its right-hand side is orthogonal to $Q$.
		This concludes the proof of \eqref{F:equality}.
		
		\textbf{Control of $(\eps_1,Q)$.} By the mass conservation law, the critical mass assumption, and \eqref{epset:def}, we obtain 
		\begin{equation*}
			\text{Re}(\et,\overline{w_c})=\text{Re}(\eps,\overline{v_c})=-\frac{1}{2}\|\eps\|_{L^2}^2=O\left(|t|^{\frac{7}{3}}\sqrt{N(t)}\right).
		\end{equation*}
		Hence by \eqref{appsolution:order3/2}, we have
		\begin{equation}\label{et,Pc}
			\text{Re}(\et,\overline{P_c})
			=\text{Re}(\et,\overline{w_c})
			+O\left(\lambda_c^4\|\eps\|_{L^2}\right)
			=O\left(|t|^{\frac{7}{3}}\sqrt{N(t)}\right),
		\end{equation}
		from which
		\begin{align}\label{even:1}
			(\eps_1,Q)&=\text{Re}(\eps,\overline{Q})=\text{Re}(\et,\overline{Q})+\text{Re}(\eps-\et,\overline{Q})\\\nonumber
			&=\text{Re}(\et,\overline{P_c})+\text{Re}(\et,\overline{Q-P_c})+\text{Re}(\eps-\et,\overline{Q})\\\nonumber
			&=O\left(|t|^{\frac{4}{3}}\sqrt{N(t)}\right).
		\end{align}
		
		\textbf{Control of $(\eps_2,\Lambda Q)$ and $(\eps_1,|y|^2Q)$.} By \eqref{epstilde:equationorder3/2} and \eqref{E:equality}, we have
		\begin{align*}
			&\frac{d}{ds}\left[\text{Im}\left(\et,\overline{\Lambda P_c+\lambda_cR_0+i\lambda_c^\frac{3}{2}R_1}\right)\right]\\
			=&-\text{Re}\left(\et,\overline{\MMM(\Lambda P_c+\lambda_cR_0+i\lambda_c^\frac{3}{2}R_1)-i\p_s(\Lambda P_c+\lambda_cR_0+i\lambda_c^\frac{3}{2}R_1)}\right)+O\left(\lambda_{c}^2\|\et\|_{L^2}\right)\\
			=&-\text{Re}\left(\et,\overline{-2P_c+\frac{3\beta}{4}\lambda_c|y|^2Q}\right)+O\left(\lambda_c^2\|\et\|_{L^2}\right)\\
			=&2\text{Re}\left(\et,\overline{P_c}\right)-\frac{3\beta}{4}\lambda_c\text{Re}\left(\et,\overline{|y|^2P_c}\right)+O\left(\lambda_c^2\|\et\|_{L^2}\right).
		\end{align*}
		Similarly, by \eqref{epstilde:equationorder3/2} and \eqref{F:equality}, we have
		\begin{align*}
			\frac{d}{ds}\left[\text{Re}\left(\et,\overline{|y|^2 P_c+\lambda_cR_2}\right)\right]
			=&\text{Re}\left(\et,\overline{\MMM(i(|y|^2P_c+\lambda_cR_2))
				-i\partial_s(i(|y|^2P_c+\lambda_cR_2))}\right)
			\nonumber\\
			&+O\left(\lambda_c^{\frac{3}{2}}\|\et\|_{L^2}\right)\\
			=&-4\text{Im}\left(\et,\overline{\Lambda P_c+\lambda_c R_0}\right)+O\left(\lambda_c^\frac{3}{2}\|\et\|_{L^2}\right).
		\end{align*}
		To estimate the two scalar products together, we define
		\begin{equation*}
			\mathcal A=\text{Im}(\et,\overline{\Lambda P_c+\lambda_c R_0+
				i\lambda_c^{\frac{3}{2}}R_1}),\quad
			\mathcal B=\text{Re}(\et,\overline{|y|^2P_c+\lambda_c R_2}),
		\end{equation*}
		Therefore, we obtain
		\begin{equation*}
			\mathcal A_s=-\tfrac{3\beta}{4}\lambda_c \mathcal B+r_1,
			\quad \mathcal B_s=-4\mathcal A+r_2,
		\end{equation*}
		where, by \eqref{sec6:tested-remainder}, \eqref{F:equality}, and \eqref{et,Pc}, we have
		\begin{equation*}
			\begin{aligned}
				|r_1|&\lesssim\lambda_c^{\frac{7}{2}}\sqrt{N(t(s))}
				\lesssim s^{-7}\sqrt{N(t(s))},\\
				|r_2|&\lesssim\lambda_c^{\frac{3}{2}}\|\et\|_{L^2}
				\lesssim\lambda_c^3\sqrt{N(t(s))}
				\lesssim s^{-6}\sqrt{N(t(s))}.
			\end{aligned}
		\end{equation*}
		Then by Lemma \ref{lem:terminal-scale-law} applied to $u_c$, we obtain
		\begin{equation*}
			\lambda_c(s)=\frac{2}{\beta s^2}+O(s^{-3}).
		\end{equation*}
		Therefore, we have
		\begin{equation*}
			\frac{d}{ds}
			\begin{pmatrix}
				\mathcal B\\
				s\mathcal A
			\end{pmatrix}
			=
			\frac{1}{s}
			\begin{pmatrix}
				0&-4\\
				-\frac{3}{2}&1
			\end{pmatrix}
			\begin{pmatrix}
				\mathcal B\\
				s\mathcal A
			\end{pmatrix}
			+O\left(s^{-2}|\mathcal B|
			+s^{-6}\sqrt{N(t(s))}\right).
		\end{equation*}
		We observe that the coefficient matrix has eigenvalues $3$ and $-2$, with integrating factors $s^{-3}$ and $s^2$,
		respectively. By \eqref{estu2tilde}, we have $|\mathcal B|+s|\mathcal A|=O(s^{-3})$. Therefore, explicit integration yields
		\begin{equation*}
			|\mathcal B(s)|+s|\mathcal A(s)|
			\lesssim
			\frac{1}{s^2}\int_s^\infty|\mathcal B(\tau)|\,d\tau
			+s^{-5}\sqrt{N(t(s))}.
		\end{equation*}
		Then by the definition of $N(t)$ in\eqref{N:def}, we have
		\begin{equation*}
			|\mathcal B(s)| \lesssim\|\et\|_{L^2} \lesssim s^{-3}\sqrt{N(t(s))}.
		\end{equation*}
		Injecting this estimate into the inequality above, we obtain
		\begin{equation*}
			|\mathcal B(s)|+s|\mathcal A(s)|
			\lesssim s^{-4}\sqrt{N(t(s))}.
		\end{equation*}
		which, by iteration, yields
		\begin{equation*}
			|\mathcal B(s)|+s|\mathcal A(s)|
			\lesssim s^{-5}\sqrt{N(t(s))}.
		\end{equation*}
		Hence
		\begin{equation*}
			\left|\text{Im}(\et,\overline{\Lambda Q})\right|
			\lesssim |\mathcal A(s)|
			+\left|\text{Im}\left(\et,
			\overline{\lambda_cR_0+i\lambda_c^{\frac{3}{2}}R_1}
			\right)\right|+\left|\text{Im}\left(\et,
			\overline{\Lambda(Q-P_c)}\right)\right|\lesssim |t|^{\frac{5}{3}}\sqrt{N(t)},
		\end{equation*}
		and
		\begin{equation*}
			\left|\text{Re}(\et,\overline{|y|^2Q})\right|
			\lesssim |\mathcal B(s)|
			+\left|\text{Re}(\et,\overline{\lambda_cR_2})\right|
			+\left|\text{Re}\left(\et,
			\overline{|y|^2(P_c-Q)}\right)\right|\lesssim |t|^{\frac{5}{3}}\sqrt{N(t)},
		\end{equation*}
		from which
		\begin{align}\label{even:2}
			|(\eps_2,\Lambda Q)|
			&=\left|\text{Im}(\et,\overline{\Lambda Q})
			+\text{Im}(\eps-\et,\overline{\Lambda Q})\right|
			\lesssim |t|^{\frac{4}{3}}\sqrt{N(t)},\\
			\label{even:3}
			|(\eps_1,|y|^2Q)|
			&=\left|\text{Re}(\et,\overline{|y|^2Q})
			+\text{Re}(\eps-\et,\overline{|y|^2Q})\right|
			\lesssim |t|^{\frac{4}{3}}\sqrt{N(t)}.
		\end{align}
		\textbf{Control of $(\eps_2,\rho)$}. We observe that $\rho$ is the unique even solution to $L_+\rho=|y|^2Q$. Then by \eqref{appsolution:order3/2} and \eqref{epstilde:equationorder3/2}, we have
		\begin{align*}
			\frac{d}{ds}\left[\text{Im}\left(\et,\overline{\rho}\right)\right]
			=&-\text{Re}\left(\et,\overline{\MMM(\rho)}\right)+O\left(\lambda_c^2\|\et\|_{L^2}\right)\\
			=&-\text{Re}\left(\et,\overline{|y|^2P_c}\right)+O\left(\lambda_c\|\et\|_{L^2}\right)\\
			=&O\left(|t|^{\frac{5}{3}}\sqrt{N(t(s))}\right),
		\end{align*}
		which, upon integration from $s$ to infinity with $N(t(s))$ nonincreasing, yields 
		\begin{align*}
			\text{Im}\left(\et,\overline{\rho}\right)=O\left(|t|^{\frac{4}{3}}\sqrt{N(t)}\right).
		\end{align*}
		Hence
		\begin{equation}\label{even:4}
			|(\eps_2,\rho)|\lesssim |(\et_2,\rho)|+|(\eps_2-\et_2,\rho)|\lesssim |t|^{\frac{4}{3}}\sqrt{N(t)}.
		\end{equation}
		
		Finally, combining \eqref{even:1}-\eqref{even:4} yields 
		\begin{equation*}
			|(\eps_1,Q)|^2+|(\eps_2,\Lambda Q)|^2+|(\eps_1,|y|^2Q)|^2+|(\eps_2,\rho)|^2\lesssim |t|^{\frac{8}{3}} N(t),
		\end{equation*}
		which implies \eqref{scal:est}.
	\end{proof}
	Now based on Proposition \ref{the estimate of N} and \ref{control of the scalar products}, we complete the proof of Theorem \ref{uniqueness}.
	\begin{proof}[Proof of Theorem \ref{uniqueness}]
		By \eqref{N:est} and \eqref{scal:est}, for $t$ close enough to $0^-$, we have 
		\begin{equation*}
			N(t)\lesssim N(t)\sup_{t<\tau<0}
			\left(\lambda_c(\tau)+\frac1{\lambda_c(\tau)}
			\int_\tau^0\lambda_c^{\frac{1}{2}}(\xi)\,d\xi\right)
			\lesssim |t|^{\frac{2}{3}}N(t),
		\end{equation*}
		which implies $N(t)=0$ for $t$ small enough. Then by the definition of $N(t)$ in \eqref{N:def}, we conclude that $u=u_c$. This proves the uniqueness.
	\end{proof}

\end{document}